\documentclass[11pt,a4paper]{article}

\usepackage[utf8]{inputenc}
\usepackage[T1]{fontenc}
\usepackage{lmodern}
\usepackage[margin=2.5cm]{geometry}
\usepackage{amsmath,amssymb,amsthm,mathtools}
\usepackage{enumitem}

\usepackage{array}
\usepackage{longtable}
\usepackage{booktabs}
\usepackage{graphicx}

\usepackage{tikz}
\usetikzlibrary{arrows.meta,positioning}
\usepackage{xcolor}
\usepackage{cite}
\usepackage[colorlinks=true,linkcolor=blue!50!black,citecolor=blue!50!black,urlcolor=blue!50!black]{hyperref}

\theoremstyle{plain}
\newtheorem{theo}{Theorem}[section]
\newtheorem{prop}[theo]{Proposition}
\newtheorem{lem}[theo]{Lemma}
\newtheorem{cor}[theo]{Corollary}
\theoremstyle{definition}
\newtheorem{defi}[theo]{Definition}
\theoremstyle{remark}
\newtheorem{rmk}[theo]{Remark}

\newcommand{\RR}{\mathbb{R}}
\newcommand{\EE}{\mathbb{E}}
\newcommand{\PP}{\mathbb{P}}
\newcommand{\QQ}{\mathbb{Q}}
\newcommand{\LL}{\mathbb{L}}
\newcommand{\one}{\mathbf{1}}
\newcommand{\Cov}{\operatorname{Cov}}
\newcommand{\Span}{\operatorname{Span}}
\newcommand{\osc}{\operatorname{osc}}
\newcommand{\bfx}{\mathbf{x}}

\newcommand{\Xa}{\mathcal{X}}% historical process
\newcommand{\Ga}{\mathcal{G}}% potential on path space
\newcommand{\Pa}{\mathcal{P}}% normalized path-space semigroups
\newcommand{\Ma}{\mathcal{M}}% path-space Markov transitions
\newcommand{\Ta}{\mathcal{T}}% filtration of the particles
\newcommand{\Aa}{\mathcal{A}}% filtration of the genealogical tree
\newcommand{\WW}{\mathbb{W}}% lagged estimators
\newcommand{\Qa}{\mathcal{Q}}
\newcommand{\Ba}{\mathcal{B}}% Boltzmann--Gibbs transformation
\newcommand{\Ch}{\mathcal{C}}% stationary covariances of the h-process
\newcommand{\andd}{\quad\mbox{\rm and}\quad}
\newcommand{\with}{\quad\mbox{\rm with}\quad}
\newcommand{\imp}{\quad\Longrightarrow\quad}

\title{Estimating the excited states of positive integral operators with Feynman--Kac particle models}
\author{Michel Caffarel\thanks{Laboratoire de Chimie et Physique Quantiques, CNRS and Universit\'e de Toulouse, France.}
\and Pierre Del~Moral\thanks{INRIA Bordeaux Sud-Ouest, France.} \and Mathieu Gerber\thanks{School of Mathematics, University of Bristol, UK.}}
\date{}

\begin{document}
\maketitle

\begin{abstract}
We estimate the excited eigenpairs of a Feynman--Kac operator $Q=GM$, where $G$ is a positive potential and $M$ a Markov kernel
reversible with respect to an unknown measure, from evaluations of $G$ and simulations of $M$ only. The Doob $h$-transform of $Q$
with respect to its ground state turns the excited spectrum into that of a reversible Markov kernel, which a Galerkin method
recovers from the time-lagged covariances of the associated stationary process. These covariances are approximated by those of
the conditional trajectories of Feynman--Kac path measures, and estimated with genealogical tree and lagged particle models.
Under a uniform positivity condition, which can be relaxed to Lyapunov and local minorization conditions, we give non-asymptotic bounds on the Galerkin error, on the boundary bias, which decays at
the rate given by the spectral gap, and on the particle error, which grows only linearly with the depth of the ancestral lines.
With lagged estimators on path space, all the eigenpairs can be estimated with a fixed, possibly very small, number of particles.
Numerical comparisons with Monte Carlo Galerkin and fixed-node methods illustrate the analysis.
\end{abstract}

\medskip
\noindent{\bf Keywords:} {\it Feynman--Kac formulae, 
spectral gap, excited states, Doob $h$-transform, generalized eigenvalue
problem, Galerkin method, interacting particle systems, McKean
interpretations, maximal coupling, genealogical trees, lagged estimators,
quasi-stationary distributions, concentration inequalities, diffusion Monte Carlo.}

\medskip
\noindent{\bf Mathematics Subject Classification (2020):} {\it Primary 65C35,
47D08; Secondary 65C05, 47A75, 60J10, 82C22.}

\tableofcontents

\section{Introduction}\label{sec:intro}

\subsection{Background and objective}\label{sec:intro-setup}

Let $(E,\mathcal{E})$ be a measurable space, and let $\mu$ be a $\sigma$-finite measure on $E$.
We consider a measurable potential function $G:E\to(0,\infty)$ and a Markov transition $M(x,dy)=p(x,y)\,\mu(dy)$ on $E$,
with a symmetric density $p$.
Thus $M$ is reversible with respect to $\mu$.
This article is concerned with the Feynman--Kac operator $Q$ and its {\em symmetrized form} $Q_s$ defined by
$$
\begin{array}{rcl}
Q(x,dy)&:=&G(x)\,M(x,dy),\\[0.3em]
Q_s(x,dy)&:=&G(x)^{1/2}\,M(x,dy)\,G(y)^{1/2}=G(x)^{-1/2}\,Q(x,dy)\,G(y)^{1/2}.
\end{array}
$$
Equivalently, we have
$$
Q_s(x,dy)=q_s(x,y)\,\mu(dy)\with q_s(x,y):=G(x)^{1/2}\,p(x,y)\,G(y)^{1/2}.
$$
The kernel $q_s$ is symmetric, so that $Q_s$ is self-adjoint in $\LL_2(\mu)$.
The operator $Q$ is self-adjoint in $\LL_2(\mu_G)$, with the measure $\mu_G(dx):=G(x)^{-1}\,\mu(dx)$.
The unitary map $f\mapsto G^{-1/2}f$ from $\LL_2(\mu_G)$ onto $\LL_2(\mu)$ conjugates $Q$ to $Q_s$.
The symmetrized form $Q_s$ is convenient for the spectral analysis.
The operator $Q$ defines the path measures and their particle approximations (Section~\ref{sec:paths}).

We further assume that $Q_s$ is a compact operator and that $q_s>0$ on $E\times E$.
In this context, $\LL_2(\mu)$ has an orthonormal family $(\psi_k)_{k\geq1}$ of eigenfunctions of $Q_s$, with real eigenvalues $(\lambda_k)_{k\geq1}$.
By Jentzsch's theorem \cite{Jentzsch-1912}, the largest eigenvalue $\lambda_1$ is positive and simple,
and its eigenfunction $\psi_1$ can be chosen positive (see Theorem~\ref{theo:ground} below).
By the above conjugation, the functions
$$
h_k:=G^{1/2}\,\psi_k\with k\geq1
$$
form an orthonormal family of eigenfunctions of $Q$ in $\LL_2(\mu_G)$, with the same eigenvalues $\lambda_k$, and $h_1>0$.
Following the terminology of quantum mechanics, we call $h_1$ (resp.\ $\psi_1$) the {\em ground state} of $Q$ (resp.\ of $Q_s$).
The eigenfunctions $h_k$ (resp.\ $\psi_k$), $k\geq2$, are called the {\em excited states}.

The objective of this article is the estimation, with non-asymptotic error bounds, of the eigenvalues $\lambda_k$ and of the eigenfunctions $h_k$ of $Q$.
Equivalently, we estimate the eigenfunctions $\psi_k=G^{-1/2}h_k$ of $Q_s$.
We are mainly interested in the excited states, that is in $k\geq2$.

We assume that the potential function $G$ can be evaluated pointwise, and that the Markov transition $M$ can be simulated.
In other words, for any $x\in E$ we can draw a random variable with law $M(x,\cdot)$.
However, we do {\em not} assume that the measure $\mu$ is known.
In this context, the deterministic methods of numerical linear algebra for integral operators are not available.
For instance, the Galerkin or Nystr\"om methods \cite{Atkinson-1997,Nystrom-1930} require integrals with respect to $\mu$ or quadrature rules for $\mu$.
Thus one needs to resort to probabilistic techniques.

\subsection{A motivating example}\label{sec:intro-example}

The main motivation for the present article comes from quantum physics and chemistry.
Consider a Schr\"odinger operator $\mathcal H=-\frac12\Delta+V$ with energies $e_1<e_2\leq e_3\leq\ldots$. 
Here, the index of the energy levels starts at $1$, so that $e_1$ denotes the ground-state energy.
In the physics literature, it is usually denoted by $e_0$.

For a time step $\Delta t>0$, the imaginary time propagator $e^{-\Delta t\,\mathcal H}$ has the same eigenfunctions as $\mathcal H$
and the eigenvalues $e^{-\Delta t e_k}$.
Thus $\psi_1$ is the physical ground state, the functions $\psi_k$ are the excited states, and the energy gap is encoded in
$$
\lambda_{2|1}=e^{-\Delta t(e_2-e_1)}.
$$
After a symmetric Trotter (or Strang) splitting, $e^{-\Delta t\,\mathcal H}$ is approximated by
$$
Q_s:=e^{-\Delta t V/2}P_{\Delta t}\,e^{-\Delta t V/2},
$$
where $P_{\Delta t}$ is the heat semigroup at time $\Delta t$.
This operator is of the form of Section~\ref{sec:intro-setup}, with $G=e^{-\Delta t V}$ and the diffusion move $M=P_{\Delta t}$.
This move is easily simulated.
It is reversible with respect to the Lebesgue measure, or to the Riemannian volume measure $\mu$ on a compact manifold.
The kernel is given by
$$
q_s(x,y)=e^{-\Delta t V(x)/2}\,p_{\Delta t}(x,y)\,e^{-\Delta t V(y)/2},
$$
where $p_{\Delta t}$ is the heat kernel.
Its eigenpairs approximate those of $e^{-\Delta t\,\mathcal H}$ as $\Delta t\rightarrow0$.
On $\RR^d$, the heat kernel is bounded.
Thus $Q_s$ is a Hilbert--Schmidt operator on $\LL_2(\RR^d)$ as soon as $\int e^{-\Delta t V(x)}\,dx<\infty$, for instance for the harmonic oscillator.
This example fits the set-up of Section~\ref{sec:intro-setup}, with $\mu(E)=\infty$.
It does not satisfy the uniform condition (\ref{eq:H}) used in our analysis, but it is covered by the Lyapunov conditions of the
companion articles \cite{DGJ-Lyapunov-2026,DGJ-lagged-2026} (Section~\ref{sec:intro-relax}).
The Feynman--Kac operator
$$
Q(x,dy)=G(x)M(x,dy)=e^{-\Delta t V(x)}P_{\Delta t}(x,dy)
$$
is the corresponding asymmetric Trotter splitting, and it has the same eigenvalues as $Q_s$.
This is the setting of diffusion Monte Carlo \cite{ACK-2000,CDMM-2024,Hetherington-1984,Sorella-1998},
where the symmetric splitting $Q_s$ is the usual short-time approximation of $e^{-\Delta t\,\mathcal H}$.
Under suitable regularity assumptions, it has a local error of order $O(\Delta t^3)$.
Higher-order approximations can be constructed systematically with the Baker--Campbell--Hausdorff expansion~\cite{Hall2015,Blanes2024},
for instance the fourth-order diffusion Monte Carlo schemes of~\cite{Forbert-Chin-2001}.
They involve more elaborate factorizations than $Q_s$, and we do not consider them here.

Another example is a Markov chain with a reversible transition $M$, killed with probability $1-G$ at each step.
In this case, the top eigenpair describes its quasi-stationary distribution and its survival rate.
The excited states describe the relaxation towards this distribution (Section~\ref{sec:fixed-point}).

\subsection{Monte Carlo Galerkin methods and their limitations}\label{sec:intro-mc-galerkin}
The Galerkin, or Rayleigh--Ritz, method approximates the eigenpairs of the self-adjoint operator $Q_s$
by those of its compression to the span of $r$ test functions $f_1,\ldots,f_r$.
These are the solutions of the generalized eigenvalue problem built on the $r\times r$ matrices with the entries
$\langle f_i,Q_s(f_j)\rangle_\mu$ and $\langle f_i,f_j\rangle_\mu$ (see Section~\ref{sec:galerkin}).
In our setting, these matrix elements cannot be computed.
However, when $\mu(E)<\infty$ and the Markov kernel $M$ is ergodic, they can be estimated by Monte Carlo.
This is what we call the {\em Monte Carlo Galerkin method}. 

The probability measure $\nu:=\mu/\mu(E)$ is reversible for the Markov kernel $M$.
Let $(X_t)_{t\geq0}$ be the stationary Markov chain with transition $M$ and initial law $\nu$.
For any bounded test functions $f_i,f_j$ we have
$$
\begin{array}{rcl}
\langle f_i,Q_s(f_j)\rangle_\mu&=&\mu(E)\,\EE\left(G(X_0)^{1/2}f_i(X_0)\,G(X_1)^{1/2}f_j(X_1)\right)\\[0.3em]
\langle f_i,f_j\rangle_\mu&=&\mu(E)\,\EE\left(f_i(X_0)\,f_j(X_0)\right).
\end{array}
$$
Since the chain is ergodic, the distribution $\nu$ can be sampled by running it.
The unknown constant $\mu(E)$ cancels in the Galerkin generalized eigenvalue problem for $Q_s$.
Thus this problem can be solved by simulating $M$ and evaluating $G$ only, without evaluating $p$ or integrating against $\mu$.
This yields estimates of all the eigenvalues $\lambda_k$, including $\lambda_1$.
It also yields estimates of the eigenfunctions $\psi_k$ themselves, as linear combinations of the test functions.
This approach belongs to the class of linear variational methods of quantum Monte Carlo
\cite{Melik-Alaverdian-Nightingale-2000,Nightingale-Melik-Alaverdian-2001}.
In these methods, the matrix elements of a generalized eigenvalue problem on a fixed set of basis functions are estimated by Monte Carlo.
When $p$ can be evaluated, a Monte Carlo version of the Nystr\"om method can be built in the same way from samples of $\nu$
\cite{Koltchinskii-Gine-2000}.

Four limitations of the Monte Carlo Galerkin method motivate the present article.

\medskip
\noindent{\em (L1) Time lags require importance weights.}
As for any Rayleigh--Ritz method, the bias of the Monte Carlo Galerkin method is governed by the angles between the eigenfunctions
and the span of the test functions.
This bias can be reduced, and the separation of the eigenvalues improved, by applying the method to an iterate $Q_s^\tau$ of $Q_s$.
In the diffusion Monte Carlo example of Section~\ref{sec:intro-example}, $Q_s^\tau$ approximates $e^{-t\mathcal H}$ with the imaginary time lag $t=\tau\Delta t$.
In the physics literature, the time step is often denoted by $\tau$ and the number of iterates by $n$ (the Trotter number), so that $t=n\tau$.
We keep the integer $\tau$ for the lag, since our results apply to general integral operators $Q$, without any underlying time step.
The Rayleigh--Ritz bounds of Section~\ref{sec:galerkin-errors} are stated for the iterates of the $h$-process,
but they have direct analogues for $Q_s^\tau$ (Remark~\ref{rmk:tradeoff}).
However, the same computation as above gives
$$
\begin{array}{l}
\displaystyle\langle f_i,Q_s^\tau(f_j)\rangle_\mu\\[0.4em]
\displaystyle\qquad=\mu(E)\,\EE\Big(G(X_0)^{1/2}f_i(X_0)\,Z_\tau(X)\,G(X_\tau)^{1/2}f_j(X_\tau)\Big)
\with Z_\tau(X):=\prod_{1\leq l<\tau}G(X_l).
\end{array}
$$
The importance weights $Z_\tau(X)$ degenerate along the paths.
Thus the statistical noise of such weighted estimators grows exponentially with the lag $\tau$, unless $G$ is constant
\cite{Melik-Alaverdian-Nightingale-2000}.
This degeneracy is well known in nonlinear filtering, where it motivated the interacting particle methods \cite{DM-1996,DM-1998,DM-Salut-1995}.
In practice, only very small lags can be used.

\medskip
\noindent{\em (L2) The ground state must be approximated.}
The method is applied to $Q_s$ itself.
Thus the span of the test functions must approximate the ground state $\psi_1$ as well as the excited states.
The Rayleigh--Ritz vectors are orthogonal to the estimated ground state.
Thus the error on the ground state propagates to the excited states.
In many applications, as in diffusion Monte Carlo, $\psi_1$ is the hardest part to approximate.
This issue gets worse with the lag.
Indeed, all the matrix elements $\langle f_i,Q_s^\tau(f_j)\rangle_\mu$ are dominated by the term
$\lambda_1^\tau\,\langle f_i,\psi_1\rangle_\mu\langle \psi_1,f_j\rangle_\mu$.
The excited states thus have to be extracted from the differences
$$
\langle f_i,Q_s^\tau(f_j)\rangle_\mu-\lambda_1^\tau\,\langle f_i,\psi_1\rangle_\mu\langle \psi_1,f_j\rangle_\mu,
$$
which are small compared with this dominant term.

\medskip
\noindent{\em (L3) The sampling measure is not adapted to the excited states.}
The method samples the reversible measure $\mu/\mu(E)$ of $M$.
This measure may put few samples where the eigenfunctions are not negligible.
This happens for instance when $\psi_1$ is concentrated and $G$ is small on most of the state space.

\medskip
\noindent{\em (L4) The method cannot be extended to reversible measures of infinite mass.}
The method relies on the stationary chain with transition $M$ and initial law $\nu=\mu/\mu(E)$, which only exists when $\mu(E)<\infty$.
When $\mu(E)=\infty$, the chain with transition $M$ has no invariant probability measure.
In this case, the time averages along its trajectories do not estimate the matrix elements
$\langle f_i,Q_s(f_j)\rangle_\mu$ and $\langle f_i,f_j\rangle_\mu$, even up to a common constant.

\medskip
These limitations are not those of the Rayleigh--Ritz method itself.
They come from the operator to which it is applied, and from the way its matrix elements are sampled.
The approach of this article keeps the Rayleigh--Ritz method, but applies it to a Markov kernel, the Doob $h$-transform of $Q$, instead of $Q_s$ itself.
It also replaces the stationary chain with transition $M$ by the conditional trajectories of Feynman--Kac path measures.
In the language of quantum Monte Carlo used in physics, these are the diffusion Monte Carlo walkers and their genealogies.
When $G$ is constant and $\mu(E)<\infty$, the ground state $\psi_1$ is constant, $M_h=M$, and the two methods essentially coincide.
Thus our approach can be seen as the natural extension of the Monte Carlo Galerkin method to non-constant potentials.
Unlike the Monte Carlo Galerkin method, the Rayleigh--Ritz step of our approach does not estimate $\lambda_1$:
the top eigenvalue of $M_h$ is $1$, and the method estimates the ratios $\lambda_{k|1}=\lambda_k/\lambda_1$ and the functions $h_{k|1}$.
The top eigenvalue $\lambda_1$ itself is estimated by the usual Feynman--Kac particle estimates of Section~\ref{sub:Q1}.
Our approach is not better than the Monte Carlo Galerkin method in all situations.
Compared with this method, it introduces two additional sources of error, namely a boundary bias and the interactions between the particles (Section~\ref{sec:intro-bounds}).
It only pays off when one of the limitations (L1)--(L4) is active.

\subsection{Methodology and main contributions}\label{sec:intro-contrib}

In this work, we introduce an alternative probabilistic approach, which overcomes the limitations (L1)--(L4) of the Monte Carlo Galerkin method.

\subsubsection{From the Galerkin method to the $h$-process}\label{sec:intro-approach}

The starting point of our approach is the following well-known fact \cite[Section~7.6]{DM-book-2013}, \cite{Doob-1957}.
Consider the Doob $h_1$-transform of $Q$ with respect to its ground state, defined by
$$
M_h(x,dy):=\frac{1}{\lambda_1\,h_1(x)}~Q(x,dy)\,h_1(y).
$$
The kernel $M_h$ is a reversible Markov kernel, with invariant distribution $\pi$ (Section~\ref{sec:hprocess}).
Its eigenvalues and eigenfunctions are given by the ratios
$$
\lambda_{k|1}:=\lambda_k/\lambda_1\andd h_{k|1}:=h_k/h_1=\psi_k/\psi_1.
$$
Hence, in principle, they can be estimated with the Monte Carlo Galerkin method of Section~\ref{sec:intro-mc-galerkin},
with $Q_s$ replaced by $M_h$ and $G$ replaced by $\one$.
This would overcome the four limitations above.
\begin{itemize}
\item[(L1)] Since $M_h$ is a Markov kernel, the lag-$\tau$ matrix elements are plain time-lagged covariances
$\Cov_\pi(f(X^h_0),g(X^h_\tau))$ of the stationary $h$-process, without any weights.
\item[(L2)] The top eigenpair of $M_h$ is the trivial eigenpair $(1,\one)$.
It is removed exactly by centering the test functions.
Thus the test functions only need to approximate the ratios $h_{k|1}$, and not the ground state itself.
In many applications, these ratios are much simpler to approximate than the eigenfunctions themselves.
For instance, in diffusion Monte Carlo, they are usually smooth and slowly varying functions which carry the nodal structure of the excited states.
The decay and the localization are carried by the ground state.
For the same reason, the dominant term $\lambda_1^\tau\langle f_i,\psi_1\rangle_\mu\langle \psi_1,f_j\rangle_\mu$ of (L2) is removed.
The estimation of the eigenfunctions $h_k=h_1h_{k|1}$ still requires an approximation of $h_1$.
However, the estimated ratios do not depend on the estimated ground state.
\item[(L3)] The $h$-process samples its invariant measure
$$
\pi(dx)=h_1(x)^2\,\mu_G(dx)=\psi_1(x)^2\,\mu(dx).
$$
This measure puts more weight on the regions of $E$ where the ground state is large.
\item[(L4)] The approach only requires the invariant measure $\pi$ of the $h$-process to be a probability measure.
This is weaker than the condition $\mu(E)<\infty$.
Since $\psi_1\in\LL_2(\mu)$, this always holds in the set-up of Section~\ref{sec:intro-setup}, even when $\mu(E)=\infty$.
In the motivating example of Section~\ref{sec:intro-example} on $\RR^d$, the $h$-process is positive recurrent, unlike the chain with transition $M$.
\end{itemize}

However, this approach cannot be implemented directly.
The kernel $M_h$ depends on the unknown first eigenpair $(\lambda_1,h_1)$ of $Q$, and thus it cannot be sampled from.
To bypass this problem, we show that the time-lagged covariances of the $h$-process can be approximated by those of the conditional
trajectories of the Feynman--Kac path measures associated with $(G,M)$.
These path measures can in turn be estimated by particle Monte Carlo algorithms.
In this article, we focus on genealogical tree and lagged particle methods.
We prove that the variance of the genealogical tree estimators grows only linearly with the depth of the ancestral lines, and thus with the lag.
We also prove that the asymptotic bias of the lagged estimators, with a fixed number of particles, does not depend on the lag.

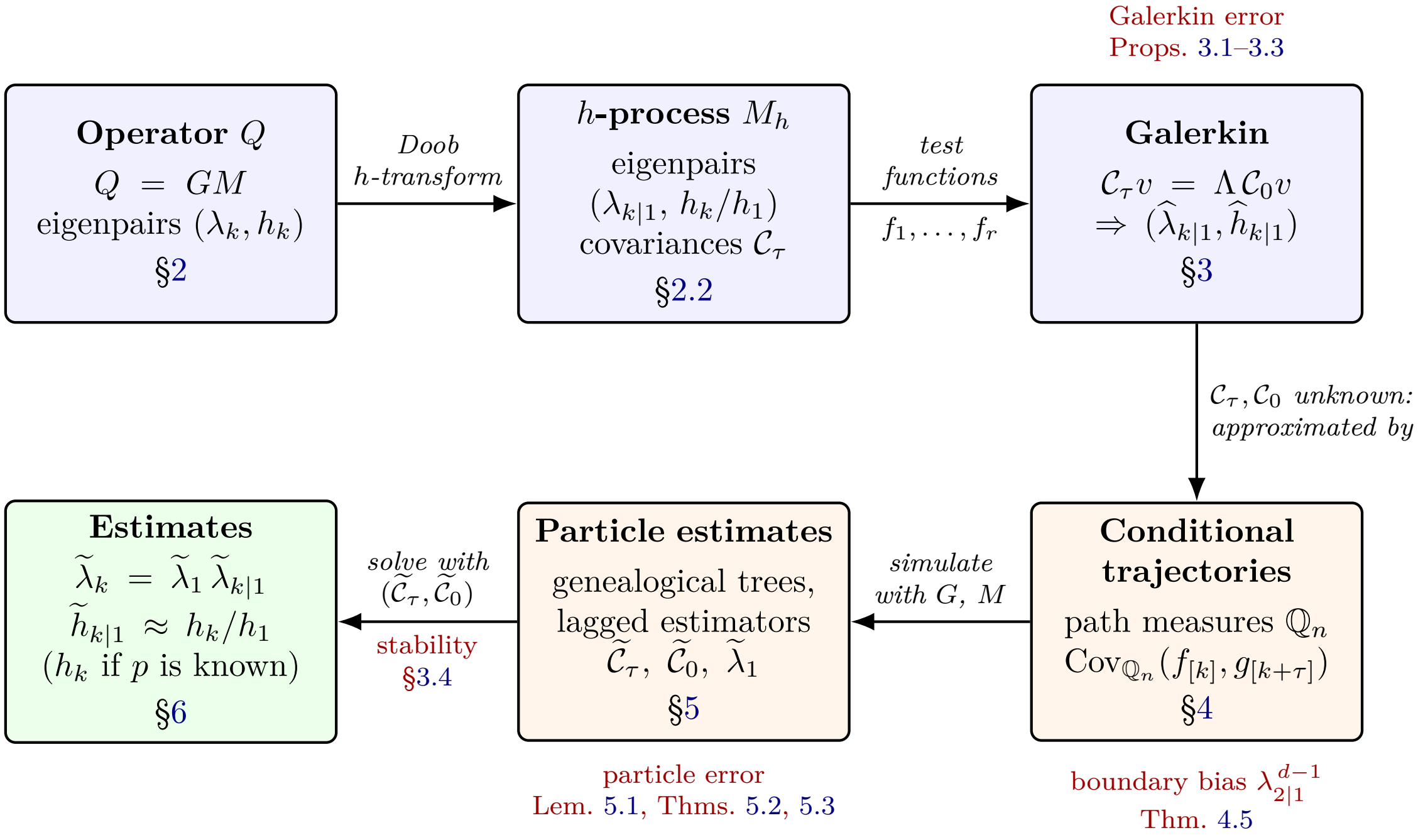
\begin{figure}
\centering
\begin{tikzpicture}[
  box/.style={draw, rounded corners=3pt, thick, align=center, text width=3.2cm,
              minimum height=2.5cm, inner sep=4pt, font=\small},
  det/.style={box, fill=blue!6},
  sim/.style={box, fill=orange!8},
  res/.style={box, fill=green!8},
  arr/.style={-{Latex[length=2.5mm]}, thick},
  lab/.style={font=\scriptsize\itshape, align=center},
  err/.style={font=\scriptsize, text=red!60!black, align=center}
]
\node[det] (Q_s) at (0,0) {{\bf Operator $Q$}\\[3pt]
  $Q=GM$\\ eigenpairs $(\lambda_k,h_k)$\\[2pt] \S\ref{sec:setting}};
\node[det] (H) at (5.4,0) {{\bf $h$-process $M_h$}\\[3pt]
  eigenpairs\\ $(\lambda_{k|1},\,h_k/h_1)$\\ covariances $\Ch_\tau$\\[2pt] \S\ref{sec:hprocess}};
\node[det] (R) at (10.8,0) {{\bf Galerkin}\\[3pt]
  $\Ch_\tau v=\Lambda\,\Ch_0v$\\ $\Rightarrow(\widehat\lambda_{k|1},\widehat h_{k|1})$\\[2pt] \S\ref{sec:galerkin}};
\node[sim] (P) at (10.8,-4.4) {{\bf Conditional}\\{\bf trajectories}\\[3pt]
  path measures $\QQ_n$\\ $\Cov_{\QQ_n}(f_{[k]},g_{[k+\tau]})$\\[2pt] \S\ref{sec:paths}};
\node[sim] (N) at (5.4,-4.4) {{\bf Particle estimates}\\[3pt]
  genealogical trees,\\ lagged estimators\\ $\widetilde\Ch_\tau,\ \widetilde\Ch_0,\ \widetilde\lambda_1$\\[2pt] \S\ref{sec:particle-models}};
\node[res] (O) at (0,-4.4) {{\bf Estimates}\\[3pt]
  $\widetilde\lambda_k=\widetilde\lambda_1\,\widetilde\lambda_{k|1}$\\ $\widetilde h_{k|1}\approx h_k/h_1$\\ ($h_k$ if $p$ is known)\\[2pt] \S\ref{sec:particles}};
\draw[arr] (Q_s) -- node[lab, above]{Doob\\$h$-transform} (H);
\draw[arr] (H) -- node[lab, above]{test\\functions} node[lab, below]{$f_1,\ldots,f_r$} (R);
\draw[arr] (R) -- node[lab, right]{$\Ch_\tau,\Ch_0$ unknown:\\ approximated by} (P);
\draw[arr] (P) -- node[lab, above]{simulate\\with $G$, $M$} (N);
\draw[arr] (N) -- node[lab, above]{solve with\\$(\widetilde\Ch_\tau,\widetilde\Ch_0)$} node[err, below]{stability\\\S\ref{sec:stability}} (O);
\node[err, above=1mm of R.north] {Galerkin error\\Props.~\ref{prop:galerkin}--\ref{prop:galerkin-higher}};
\node[err, below=1mm of P.south] {boundary bias $\lambda_{2|1}^{\,d-1}$\\Thm.~\ref{theo:two-time}};
\node[err, below=1mm of N.south] {particle error\\Lem.~\ref{lem:concentration}, Thms.~\ref{theo:lagged}, \ref{theo:lagged-fluct}};
\end{tikzpicture}
\caption{The methodology. Top row (blue): exact constructions, which involve
the unknown $\lambda_1$ and $h_1$. Bottom row (orange): the quantities which are simulated,
using only evaluations of $G$ and simulations of $M$. Each step introduces one of
the three sources of error analysed in this article (in red).}
\label{fig:approach}
\end{figure}

The Galerkin method applied to these particle approximations of the time-lagged covariances yields
estimates of the rescaled eigenvalues $\lambda_{k|1}$ and eigenfunctions $h_{k|1}$.
The same particle approximations also provide an estimate of $\lambda_1$, and of $h_1$ when the density $p$ can be evaluated.
This allows us to convert the estimated spectral decomposition of $M_h$ into an estimate of the spectral decomposition of $Q$.
The resulting approach is summarized in Figure~\ref{fig:approach}.

\subsubsection{Error bounds under a uniform positivity condition}\label{sec:intro-bounds}

The proposed approximations of the eigenpairs of $Q$ involve three interacting sources of error.
The first one is the finite-dimensional Galerkin approximation.
The second one is the approximation of the time-lagged covariances of the $h$-process by those of the conditional trajectories.
The third one is the particle approximation of the conditional trajectories.
In this work, we provide quantitative estimates for these errors and their propagation to the excited eigenvalues and eigenfunctions.

To treat these three errors under common and simple assumptions, we impose the following strong condition throughout this work.
There exist constants $0<q_-\leq q_+$ such that
\begin{equation}\label{eq:H}
0<q_-\leq q_s(x,y)=q_s(y,x)\leq q_+<\infty
\with q_\star:=q_+/q_-.
\tag{H}
\end{equation}
Condition (\ref{eq:H}) implies that $G$ is bounded above and below by positive constants, with
\begin{equation}\label{eq:gstar}
g_\star:=\frac{\sup G}{\inf G}\leq q_\star^2 .
\end{equation}
Conversely, (\ref{eq:H}) holds as soon as $G$ and $p$ are bounded above and below by positive constants, with $q_\star\leq g_\star\,\sup p/\inf p$.
Some results also require $Q_s$ to be a nonnegative operator, that is
\begin{equation}\label{eq:Hplus}
\langle f,Q_s(f)\rangle_\mu\geq 0\quad\mbox{\rm for any $f\in\LL_2(\mu)$}.
\tag{H$_+$}
\end{equation}
Condition (\ref{eq:Hplus}) holds for instance when $Q_s=R^2$ for some symmetric kernel $R$.
It can always be enforced by replacing $Q_s$ by $Q_s^2$, that is by working with pairs of time steps.
Indeed, we have $Q^2=G^{1/2}Q_s^2G^{-1/2}$.
Thus the path measures associated with $Q_s^2$ are the marginals at even times of those associated with $Q_s$.
Assumption (\ref{eq:H}) is strong, but it greatly facilitates the theoretical analysis.
It implies the compactness of $Q_s$, uniform bounds on the ground state and on $G$,
and uniform contraction estimates for all the Markov transitions involved.
The corresponding constants only depend on $q_\star$.
We emphasize that (\ref{eq:H}) is a \emph{technical condition, which is not required by the method itself}.
It allows us to \emph{focus on the methodology and on the interplay between the three sources of error},
with simple proofs and explicit constants, rather than on the refined analysis of each of them.
This refined analysis is carried out in the companion articles \cite{DGJ-Lyapunov-2026,DGJ-lagged-2026},
\emph{under Lyapunov and local minorization conditions which cover Schr\"odinger operators with unbounded potentials on $\RR^d$}
(Section~\ref{sec:intro-relax}).

Under the above conditions, our main theoretical results are the following.
\begin{itemize}
\item A non-asymptotic estimate of the bias of the covariances of the conditional trajectories
with respect to the stationary covariances of the $h$-process (Theorem~\ref{theo:two-time}).
It holds at the rate of the spectral gap, uniformly in the lag.
The initial bias is proportional to the total variation distance between the initial distribution and the fixed point of the flow.
\item An extension of the lagged Feynman--Kac estimators to path space.
The windows of the ancestral lines form a uniformly ergodic Markov chain.
With a fixed, possibly very small, number of particles, the asymptotic bias on the covariances does not depend on the lag.
It decays geometrically with the distances to the ends of the windows, and the initial part is divided by the number of particles.
We also provide fluctuation estimates and exponential concentration inequalities
(Theorems~\ref{theo:lagged} and~\ref{theo:lagged-fluct}, Propositions~\ref{prop:lagged-concentration}, \ref{prop:lagged-ratios} and~\ref{prop:lagged-ratio-functions}).
\item Confidence bounds for the genealogical tree estimators, with a logarithmic dependence on the confidence level
(Lemma~\ref{lem:concentration}, Theorem~\ref{theo:second}, Corollary~\ref{cor:ratios-particles}, and Propositions~\ref{prop:eigenfunctions-particles} and~\ref{prop:higher-functions}).
\item Error bounds for the estimators of the first eigenpair $(\lambda_1,h_1)$ of $Q$.
The ground state is estimated when the density $p$ can be evaluated (Propositions~\ref{cor:lagged-lambda1-fluct} and~\ref{prop:ground-state}).
\end{itemize}
The Galerkin estimates of Section~\ref{sec:galerkin} are classical.
We state them in the form needed to combine the three sources of error.

\subsubsection{Lyapunov conditions and local minorization}\label{sec:intro-relax}

Assumption (\ref{eq:H}) implies that $\mu(E)<\infty$, since $G$ is bounded and we have
$$
G^{1/2}=Q_s(G^{-1/2})\geq q_-\,\mu(G^{-1/2}).
$$
It also implies that $G$ and the ground states $\psi_1$ and $h_1$ are bounded below by positive constants.
Thus it excludes the motivating example of Section~\ref{sec:intro-example} on $\RR^d$, as well as processes killed at the boundary of a domain.
This assumption is only used to simplify the analysis, and it can be relaxed in several directions.

Firstly, the Galerkin estimates of Section~\ref{sec:galerkin} are deterministic.
They only use (\ref{eq:H}) through its consequences on the spectrum of $Q$.
Hence they hold for any compact self-adjoint nonnegative operator whose top eigenvalue is simple, with a positive eigenfunction.
In particular, they hold in the set-up of Section~\ref{sec:intro-setup} with $\mu(E)=\infty$,
for instance for the imaginary time propagator of the harmonic oscillator.

Secondly, (\ref{eq:H}) may only hold for an iterate $Q_s^{n_0}$ of $Q_s$.
This is the case on a finite state space as soon as $Q_s$ is irreducible with a positive diagonal.
The deterministic results then apply to $Q_s^{n_0}$, which has the same eigenfunctions as $Q_s$ and the eigenvalues $\lambda_k^{n_0}$.
The particle models can then be run with a selection every $n_0$ steps, using the products of $G$ over these blocks.

Thirdly, the stability of Feynman--Kac semigroups on non-compact state spaces, with unbounded potentials,
can be analysed with Lyapunov techniques \cite{ADMO-2023,DM-Horton-Jasra-2023}.
In the companion article \cite{DGJ-Lyapunov-2026}, uniform-in-time $\LL_m$-estimates at the rate $N^{-1/2}$ are obtained for the particle measures
and for the genealogical trees of a given depth, under Lyapunov conditions and a lower bound on the ground state in terms of the Lyapunov function.
Under the same conditions, the lagged estimators of this article are analysed in \cite{DGJ-lagged-2026}, including the boundary bias
with respect to the stationary $h$-process.
These results apply to coupled harmonic oscillators, and to quartic and double-well potentials with a guiding function.
These conditions require neither $\mu(E)<\infty$, nor uniform lower bounds on $G$ or $h_1$.
Combined with the deterministic Galerkin estimates of Section~\ref{sec:galerkin}, these results provide error bounds for the proposed method in this setting.
We use (\ref{eq:H}) in order to keep the presentation of the method and of the three sources of error as simple as possible, with explicit constants.

\subsection{Relation to existing work}\label{sec:intro-relation}

The present work extends to the subdominant part of the spectrum the probabilistic framework used by diffusion Monte Carlo to estimate $(\lambda_1,h_1)$.
It can be viewed as a continuation of \cite{DM-Miclo-2003}.
That article developed particle approximations of Lyapunov exponents of Feynman--Kac semigroups and of principal eigenvalues of Schr\"odinger operators.
Here we investigate how the remaining spectral information can be recovered from the time-lagged covariances of the conditional trajectories
associated with the same Feynman--Kac models.

In quantum Monte Carlo, excited states are often computed with signed walkers, fixed-node approximations,
or constraints which separate the different eigenstates, for instance by symmetry.
These approaches raise both algorithmic and mathematical difficulties.
They are discussed in the companion review \cite{CDG-review}, written for physicists.
This review also presents the Feynman--Kac particle methodologies, such as genealogical tree, backward and particle Gibbs samplers,
and the different selection schemes.

The use of Monte Carlo estimates of imaginary-time correlation functions to extract physical information
has a long history in physics and has led to a variety of methodological developments.
These include forward-walking and descendant-weighting techniques \cite{CaffarelClaverie1988,Casulleras-Boronat-1995,Liu-Kalos-Chester-1974,Runge1992,CalandraSorella1998,WarrenHinde2006},
Lanczos-based quantum Monte Carlo methods \cite{CaffarelGadeaCeperley1991,BluntAlaviBooth2015},
analytic continuation techniques, including maximum-entropy methods \cite{Gubernatis1991,Caffarel-Ceperley-1992,Jarrell-Gubernatis-1996,Sandvik1998,ShaoSandvik2023,SilverSiviaGubernatis1990},
and reptation quantum Monte Carlo \cite{Baroni-Moroni-1999}.
While much of this literature has focused on ground-state properties or dynamical response functions,
imaginary-time correlation functions have also been used to investigate excited-state properties
(see, e.g., \cite{ThirumalaiBerne1983,Alhassid2024,SchuttlerScalapino1986,Bernu-Ceperley-Lester-1990}).
Of particular relevance to the present work is the correlation-function approach developed by Ceperley and Bernu
\cite{Bernu-Ceperley-Lester-1990,Ceperley-Bernu-1988}, which is closely related to the Monte Carlo Galerkin method analyzed in this work.
Related generalized eigenvalue approaches have also been developed in lattice field theory \cite{Blossier-et-al-2009,Luscher-Wolff-1990}.

In this family, the linear variational methods recalled in Section~\ref{sec:intro-mc-galerkin} correspond to the lag one, or to weighted lags.
The variational approach to slow processes in molecular dynamics \cite{Noe-Nuske-2013} leads to the same type of generalized eigenvalue problem,
for reversible Markov processes which can be simulated directly.
Its approximation and statistical errors, including the influence of the time lag, are analysed in \cite{Webber-et-al-2021}.
The present work does not introduce the idea of extracting spectral information from time correlations,
nor the generalized eigenvalue formulation itself.
Its contribution is the analysis of these constructions when the underlying Markov process is only available
through conditional Feynman--Kac trajectories and their particle approximations.

Quantitative, and often uniform in time, estimates are available for the principal eigenvalue and the ground state
\cite{CDMM-2024,DM-book-2013,DM-Miclo-2003,Rousset-2006}.
They are also available for path-space functionals of the genealogical tree models \cite{DM-book-2013,DM-Doucet-Singh-2010,DM-Miclo-2001}.
However, these works address neither the excited states, nor the covariance functionals of the conditional trajectories on which the correlation methods rely.
To the best of our knowledge, the present article provides the first quantitative analysis of correlation-based estimators of excited states
computed with genealogical or lagged Feynman--Kac particle methods.

On the theoretical side, the limitation (L1) of the Monte Carlo Galerkin method is the classical degeneracy of importance weights \cite{DM-1996,DM-1998,DM-Salut-1995}.
The limitation (L2) is a Galerkin bias, which is deterministic and quantified by the estimates of Section~\ref{sec:galerkin}.
Our error bounds are upper bounds, and we do not compare the constants of the two methods.
On the numerical side, the comparisons of Section~\ref{sec:num-mcg} are carried out on one-dimensional lattice models, with the same test functions and the same budget.
They illustrate the limitation (L2), which is also observed on the two-dimensional double wells of Section~\ref{sec:num-fn}.
These toy models illustrate the mechanisms at play.
However, they do not allow us to compare the proposed estimators with the most accurate methods of quantum chemistry for excited states,
such as the correlation function Monte Carlo method with optimized trial functions, or fixed-node approximations for realistic systems.
Such comparisons are left for future work.

\subsection{Organization of the article}

Sections~\ref{sec:setting}--\ref{sec:paths} are deterministic.
Section~\ref{sec:setting} presents the spectral decomposition of $Q$, the $h$-process and its time-lagged covariances.
Section~\ref{sec:galerkin} presents the Galerkin estimators built on these covariances, and their stability with respect to perturbations.
Section~\ref{sec:paths} introduces the Feynman--Kac path measures and bounds the boundary bias of their covariances.
Section~\ref{sec:particle-models} describes the particle models, the genealogical tree models and the lagged estimators, with their error bounds.
Section~\ref{sec:particles} gives the non-asymptotic error bounds of the particle estimators of the spectral decomposition of $Q$.
We successively consider the first eigenpair of $Q$, the eigenpairs of $M_h$ and the higher eigenpairs of $Q$.
Section~\ref{sec:numerics} gives four numerical illustrations on toy models.
The main notation is listed in Appendix~\ref{p-notation}, and the proofs are collected in Appendix~\ref{app:proofs}.

\subsection{Notation}\label{sec:notation-general}

We use $n$ for the time horizon, $k,l,p,s$ for intermediate times, $\tau$ for a time lag, $\ell$ for the length of the time windows,
$N$ for the number of particles and $r$ for the number of test functions.

As in \cite{DGJ-Lyapunov-2026,DGJ-lagged-2026}, $c,c',c_1,c_2,\ldots$ denote finite positive constants whose values may change from line to line.
They only depend on the model, that is on the measure $\mu$, on the potential $G$ and on the transition $M$.
In particular, they may depend on $q_\pm$, $\sup G$, $\inf G$, $\lambda_1$ and $\lambda_{2|1}$.
They do not depend on the time parameters $n,k,l,p,\tau,d$, on the length $\ell$ of the time windows, on the number $N$ of particles,
on the initial distribution $\eta_0$, on the test functions, nor on their number $r$.
For a parameter $a$, such as the order $p$ of the $\LL_p$-estimates, $c_a$ denotes such a constant which also depends on $a$.
Numerical indices, as in $c_1,c_2$, are mere labels, valid only within a given proof or chain of inequalities.
The constants which carry a name, such as $q_\star$, $g_\star$, $h_\star$, $c_{\ell,N}$ and $\bar c_{\ell,N}$, are fixed where they are introduced.
Explicit values of all the constants can be read off from the proofs.

For any signed measure $\nu$ on $E$ and any measurable function $f\colon E\to\RR$, we set
$$
\nu(f)\coloneqq\int_{ E}f(x)\,\nu(dx)
$$
whenever the integral is well defined.
When $f=1_A$ is the indicator function of some set $A\in\mathcal{E}$, we write $\nu(A)$ instead of $\nu(1_A)$.
We also write $\nu(\one)$ instead of $\nu( E)$.
We set
$$
\Vert f\Vert_\infty:=\sup_{x\in E}|f(x)|\andd \mbox{\rm osc}(f):=\sup_{x,y\in E}|f(x)-f(y)|,
$$
and we denote by $B_1(E)$ the set of measurable functions $f:E\to\RR$ with $\Vert f\Vert_\infty\leq1$.
The total variation distance between probability measures $\mu_1,\mu_2$ on $E$ is defined by
\begin{eqnarray*}
\Vert\mu_1-\mu_2\Vert_{\rm tv}&:=&\sup_{A\in \mathcal{E}}|\mu_1(A)-\mu_2(A)|=\sup{\left\{|\mu_1(f)-\mu_2(f)|~:~\osc(f)\leq 1 \right\}}\\
&=&\frac{1}{2}\sup{\left\{|\mu_1(f)-\mu_2(f)|~:~f\in B_1(E) \right\}}.
\end{eqnarray*}
For a measure $\nu$ on $E$ and a nonnegative measurable function $h$ such that $0<\nu(h)<\infty$, we set
$$
(h\,\nu)(dx):=h(x)\,\nu(dx)\andd \Ba_h(\nu):=\frac{h\,\nu}{\nu(h)} .
$$
The map $\nu\mapsto\Ba_h(\nu)$ is called the Boltzmann--Gibbs (or Bayes) transformation associated with $h$.
Let $S$ be any measurable space, such as $E$ or the path spaces $E_n$ of Section~\ref{sec:paths}.
For $N\geq1$ and $x=(x^1,\ldots,x^N)\in S^N$, the empirical measure of the $N$ points $x^1,\ldots,x^N$ is defined by
$$
m(x):=\frac1N\sum_{1\leq i\leq N}\delta_{x^i}.
$$
For any bounded, and possibly unnormalized, integral operator $R(x,dy)$ on $E$, we set
\begin{equation}\label{int-op-def}
R(f)(x)\coloneqq\int R(x,d y)\,f(y)
\andd
(\nu R)(f)\coloneqq\nu(R(f)).
\end{equation}
We use the same notation $B_1(S)$ on any measurable space $S$, such as the path spaces $E_n:=E^{n+1}$ of Section~\ref{sec:paths}.
We also write $\one$ for the unit function.
For a positive measure $\nu$ on $E$ and $p\geq1$, we denote by $\LL_p(\nu)$ the usual Lebesgue spaces, with the norms $\Vert f\Vert_{p,\nu}:=\nu(|f|^p)^{1/p}$.
The inner product and the norm of $\LL_2(\nu)$ are denoted by
$$
\langle f,g\rangle_\nu:=\nu(fg)\andd\Vert f\Vert_{2,\nu}:=\nu(f^2)^{1/2}.
$$
In this article, these notations are used with $\nu=\mu$, $\nu=\mu_G$ and $\nu=\pi$.
For a probability measure $\mathbb{P}$ on a measurable space and $F_1,F_2\in\LL_2(\mathbb{P})$, we set
\begin{equation}\label{eq:Cov-functions}
\Cov_{\mathbb{P}}\left(F_1,F_2\right):=\mathbb{P}\left(F_1\,F_2\right)-\mathbb{P}\left(F_1\right)\mathbb{P}\left(F_2\right).
\end{equation}
We write $\Vert R\Vert_{2,\mu}$ for the operator norm of a bounded operator $R$ on $\LL_2(\mu)$.
For matrices, $\Vert\cdot\Vert$ without subscript denotes the operator norm associated with the Euclidean norm.

Let $\nu$ be a probability measure, and let $\varphi,\psi\in\LL_2(\nu)$ be nonzero functions.
The acute angle $\angle_\nu(\varphi,\psi)$ between the lines spanned by $\varphi$ and $\psi$ in $\LL_2(\nu)$ is defined by
$$
\cos\angle_\nu(\varphi,\psi):=\frac{|\langle\varphi,\psi\rangle_\nu|}{\Vert\varphi\Vert_{2,\nu}\,\Vert\psi\Vert_{2,\nu}}\in[0,1]
\andd
\sin\angle_\nu(\varphi,\psi):=\left(1-\cos^2\angle_\nu(\varphi,\psi)\right)^{1/2}.
$$
These quantities depend neither on the signs, nor on the normalizations, of $\varphi$ and $\psi$.
For unit vectors, $\sin\angle_\nu(\varphi,\psi)$ is the distance from $\varphi$ to the line spanned by $\psi$, that is
$$
\sin\angle_\nu(\varphi,\psi)=\min_{c\in\RR}\Vert\varphi-c\,\psi\Vert_{2,\nu}.
$$
Since the sign of an eigenfunction is arbitrary, we also use the distance between $\varphi$ and $\psi$ up to a sign.
For unit vectors, we have $\Vert\varphi\mp\psi\Vert_{2,\nu}^2=2\mp2\langle\varphi,\psi\rangle_\nu$, so that
$$
\min\left(\Vert\varphi-\psi\Vert_{2,\nu}^2,\Vert\varphi+\psi\Vert_{2,\nu}^2\right)=2\,(1-\cos\angle_\nu(\varphi,\psi))\leq2\sin^2\angle_\nu(\varphi,\psi).
$$
The angles are the geodesic distances on the projective space of $\LL_2(\nu)$.
Thus they satisfy the triangle inequality, and so do their sines.
Indeed, for $x,y\in[0,\pi/2]$ we have
$$
\sin(x+y)\leq\sin x+\sin y\quad\mbox{\rm when $x+y\leq\pi/2$, and}\quad
\sin x+\sin y\geq\sin x+\cos x\geq1\quad\mbox{\rm otherwise}.
$$

\section{Spectral structure and the $h$-process}\label{sec:setting}

\subsection{Spectral decomposition}

Under (\ref{eq:H}), $Q_s$ is a Hilbert--Schmidt operator on $\LL_2(\mu)$.
Thus $Q_s$ is a compact self-adjoint operator.
By the spectral theorem \cite{Reed-Simon}, $\LL_2(\mu)$ is the orthogonal sum of $\ker Q_s$ and of the eigenspaces
associated with the non-null eigenvalues of $Q_s$.
These eigenvalues are real, of finite multiplicity, and they can only accumulate at $0$.

By the Cauchy--Schwarz inequality, for any $f\in\LL_2(\mu)$ and $x\in E$ we have
\begin{equation}\label{eq:smoothing}
|Q_s(f)(x)|\leq q_+\int| f(y)|\,\mu(dy)\leq q^+_{\mu}~\Vert f\Vert_{2,\mu}\with  q^+_{\mu}:=q_+\,\mu(E)^{1/2}.
\end{equation}
In other words, one application of $Q_s$ turns an $\LL_2(\mu)$-bound into a uniform bound.

We fix an orthonormal family $(\psi_k)_{k\geq1}$ of eigenfunctions of $Q_s$ in $\LL_2(\mu)$,
with non-null eigenvalues $(\lambda_k)_{k\geq1}$ repeated according to their multiplicities.
This family is an orthonormal basis of $(\ker Q_s)^\perp$.
For any $f\in\LL_2(\mu)$ and $n\geq1$ we have
\begin{equation}\label{eq:spectral-Q}
Q_s^n(f)=\sum_{k\geq1}\lambda_k^n\,\langle \psi_k,f\rangle_\mu\,\psi_k
\imp
Q_s(x,dy)=\sum_{k\geq1}\lambda_k\,\psi_k(x)\,\psi_k(y)\,\mu(dy).
\end{equation}
The last identity is understood in the sense of operators on $\LL_2(\mu)$, or in $\LL_2(\mu\otimes\mu)$ for the kernel $q_s$.
By Theorem~\ref{theo:ground} below, the largest eigenvalue is simple, with a positive eigenfunction.
We index the family $(\psi_k)_{k\geq1}$ so that $\lambda_1>\lambda_2\geq\lambda_3\geq\ldots>0$.
Since $Q_s$ is self-adjoint, we also have
$$
\lambda_1=\sup_{\Vert f\Vert_{2,\mu}=1}\langle f,Q_s(f)\rangle_\mu .
$$

\begin{theo}\label{theo:ground}
$ $

\begin{enumerate}[label=(\roman*)]
\item $\lambda_1>0$ is an eigenvalue of $Q_s$. It is simple, and its
eigenspace is spanned by a function $\psi_1$ with $\Vert \psi_1\Vert_{2,\mu}=1$ which can be
chosen such that, for any $x\in E$,
\begin{equation}\label{eq:h1-bounds}
\frac{q_-\,\mu(\psi_1)}{\lambda_1}\leq \psi_1(x)=\frac{1}{\lambda_1}\,Q_s(\psi_1)(x)\leq\frac{q_+\,\mu(\psi_1)}{\lambda_1}.
\end{equation}
\item Any other eigenvalue $\lambda$ of $Q_s$ satisfies $|\lambda|<\lambda_1$.
Consequently
$$
\lambda_{2|1}:=\frac{1}{\lambda_1}\,\sup\left\{|\lambda|~:~\lambda\in\sigma(Q_s)-\{\lambda_1\}\right\}<1.
$$
Under (\ref{eq:Hplus}), $\lambda_{2|1}=\lambda_2/\lambda_1$, where $\lambda_2\geq 0$
is the largest element of $\sigma(Q_s)-\{\lambda_1\}$; more generally, we write
$\lambda_{k|1}:=\lambda_k/\lambda_1$ for the eigenvalues of (\ref{eq:spectral-Q}).
\item For any $f\in\LL_2(\mu)$ and $n\geq 0$,
$$
\left\Vert Q_s^n(f)-\lambda_1^n\langle \psi_1,f\rangle_\mu \psi_1\right\Vert_{2,\mu}\leq(\lambda_{2|1}\lambda_1)^n\,\Vert f-\langle \psi_1,f\rangle_\mu \psi_1\Vert_{2,\mu}\leq(\lambda_{2|1}\lambda_1)^n\,\Vert f\Vert_{2,\mu} .
$$
\item For any
$f\in\LL_2(\mu)$ and $n\geq 1$,
$$
\left\Vert\lambda_1^{-n}Q_s^n(f)-\langle \psi_1,f\rangle_\mu\,\psi_1\right\Vert_\infty\leq
\frac{q^+_{\mu}}{\lambda_1}~\lambda_{2|1}^{n-1}\,\Vert f\Vert_{2,\mu} .
$$
\end{enumerate}
\end{theo}

Theorem~\ref{theo:ground} is classical.
Items (i) and (ii) are Jentzsch's theorem for integral operators with positive kernels \cite{Jentzsch-1912}.
This is a continuous version of the Perron--Frobenius theorem, and a special case of the Krein--Rutman theorem
\cite{Krein--Rutman-1948}; see for instance \cite[Section~XIII.12]{Reed-Simon-IV} and \cite{Schaefer-1974}.
The bounds (\ref{eq:h1-bounds}) follow from $\psi_1=\lambda_1^{-1}Q_s(\psi_1)$ and (\ref{eq:H}).
Item (iii) is the geometric convergence of the power method.
By (\ref{eq:spectral-Q}) and (ii) we have
$$
\left\Vert Q_s^n(f)-\lambda_1^n\langle \psi_1,f\rangle_\mu \psi_1\right\Vert_{2,\mu}^2=\sum_{k\geq2}\lambda_k^{2n}\langle \psi_k,f\rangle_\mu^2
\leq(\lambda_{2|1}\lambda_1)^{2n}\,\Vert f-\langle \psi_1,f\rangle_\mu \psi_1\Vert_{2,\mu}^2 .
$$
Item (iv) follows from (iii) at the time $n-1$ and from (\ref{eq:smoothing}), since
$$
\lambda_1^{-n}Q_s^n(f)-\langle \psi_1,f\rangle_\mu\,\psi_1=\lambda_1^{-n}\,Q_s\left(Q_s^{n-1}(f)-\lambda_1^{n-1}\langle \psi_1,f\rangle_\mu\,\psi_1\right).
$$

By the conjugation of Section~\ref{sec:intro-setup}, the functions $h_k=G^{1/2}\psi_k$ form an orthonormal
family of eigenfunctions of $Q$ in $\LL_2(\mu_G)$, with $\mu_G=G^{-1}\mu$.
For any $f\in\LL_2(\mu_G)$ and $n\geq1$ we have
\begin{equation}\label{eq:spectral-QFK}
Q^n(f)=\sum_{k\geq1}\lambda_k^n\,\langle h_k,f\rangle_{\mu_G}\,h_k
\with
\langle h_k,f\rangle_{\mu_G}=\langle\psi_k,G^{-1/2}f\rangle_\mu .
\end{equation}
In particular, the ground state $h_1=G^{1/2}\psi_1$ of $Q$ is positive, and we have
$$
\Vert h_1\Vert_{2,\mu_G}=1\andd  Q(h_1)=\lambda_1\,h_1 .
$$
By (\ref{eq:h1-bounds}) and (\ref{eq:gstar}), $h_1$ is bounded above and below by positive constants.

\subsection{The $h$-process}\label{sec:hprocess}

We now show that the spectral decomposition of $Q$ can be recovered from the one of its $h$-transform,
given the pair $(\lambda_1,h_1)$.

\begin{defi}
The $h$-process is the Markov chain with transition kernel $M_h$ and invariant probability measure $\pi$ given by
$$
M_h(x,dy):=\frac{1}{\lambda_1\,h_1(x)}~Q(x,dy)\,h_1(y)
\andd
\pi(dx):=h_1(x)^2\,\mu_G(dx).
$$
\end{defi}
Since $h_1=G^{1/2}\psi_1$, we also have
$$
M_h(x,dy)=\frac{1}{\lambda_1\,\psi_1(x)}~Q_s(x,dy)\,\psi_1(y)\andd \pi(dx)=\psi_1(x)^2\,\mu(dx).
$$
Thus $M_h$ is also the Doob transform of the symmetrized form $Q_s$ with respect to its ground state.
The invariance of $\pi$ is proved in Proposition~\ref{prop:hprocess}.

For any $k\geq1$ we set
$$
h_{k|1}:=\frac{h_k}{h_1}=\frac{\psi_k}{\psi_1}.
$$
These functions are well defined since $h_1$ is bounded below, and we have $h_{1|1}=\one$.
For any $k,l\geq1$ we also have
$$
\pi(h_{k|1}h_{l|1})=\mu_G(h_kh_l)=\langle h_k,h_l\rangle_{\mu_G}.
$$
Thus the family $(h_{k|1})_{k\geq1}$ is orthonormal in $\LL_2(\pi)$.
Replacing $Q$ by its spectral decomposition in the definition of $M_h$, we obtain
$$
M_h^n(x,dy)=\sum_{k\geq1}\lambda_{k|1}^nh_{k|1}(x)\,h_{k|1}(y)\,\pi(dy).
$$
Equivalently, for any $f\in\LL_2(\pi)$ and $n\geq1$ we have
\begin{equation}\label{eq:spectral-Ph}
M_h^n(f)=\sum_{k\geq1}\lambda_{k|1}^n~\pi(h_{k|1}f)~h_{k|1}
\with
\pi(h_{k|1}f)=\langle h_k,h_1f\rangle_{\mu_G}=\langle \psi_k,\psi_1f\rangle_\mu.
\end{equation}
Indeed, for $n=1$ we have
$$
M_h(f)=\frac{Q(h_1f)}{\lambda_1h_1}
=\sum_{k\geq1}\lambda_{k|1}\,\langle h_k,h_1f\rangle_{\mu_G}\,\frac{h_k}{h_1}
=\sum_{k\geq1}\lambda_{k|1}\,\pi(h_{k|1}f)\,h_{k|1} .
$$
The formula for $n\geq1$ follows by iteration and orthonormality.

\begin{prop}\label{prop:hprocess}
$ $

\begin{enumerate}[label=(\roman*)]
\item $M_h$ is a Markov kernel, reversible with respect to the
measure $\pi$.
\item The map $U:f\in\LL_2(\pi)\mapsto h_1f\in\LL_2(\mu_G)$ is a unitary
isomorphism, and $M_h=\lambda_1^{-1}\,U^{-1}QU$ on $\LL_2(\pi)$. Thus $M_h$ is a compact self-adjoint operator on $\LL_2(\pi)$, with spectrum
$$
\sigma(M_h)=\{\lambda/\lambda_1:\lambda\in\sigma(Q)\}.
$$
\item For any $k\geq 1$ we have $M_h(h_{k|1})=\lambda_{k|1}\,h_{k|1}$. In addition, the eigenvalue $1$ is simple,
with eigenspace spanned by $h_{1|1}=\one$, and for any $k\geq 2$ we have
$$|\lambda_k|/\lambda_1\leq\lambda_{2|1}<1\quad\mbox{and} \quad \pi(h_{k|1})=0.$$
\end{enumerate}
\end{prop}

\begin{proof}
(i) Since $h_1$ is positive and bounded below, $M_h$ is a well-defined non-negative kernel.
We also have $M_h(\one)=Q(h_1)/(\lambda_1h_1)=\one$.
Since $\Vert h_1\Vert_{2,\mu_G}=1$, the measure $\pi$ is a probability measure.
Recall that
$$
G(x)^{-1}Q(x,dy)=M(x,dy)=p(x,y)\,\mu(dy).
$$
This implies that
$$
\pi(dx)M_h(x,dy)=\lambda_1^{-1}h_1(x)\,p(x,y)\,h_1(y)\,\mu(dx)\mu(dy).
$$
Reversibility follows from the symmetry of this measure.

(ii) We have $\Vert h_1f\Vert_{2,\mu_G}=\Vert f\Vert_{2,\pi}$.
The inverse map $g\mapsto g/h_1$ is well defined since $h_1$ is bounded below.
In addition, we have
$$
U^{-1}QU(f)=Q(h_1f)/h_1=\lambda_1M_h(f).
$$

(iii) The claims follow from (\ref{eq:spectral-Ph}) and Theorem~\ref{theo:ground}, since for $k\geq2$ we have
$$
\pi(h_{k|1})=\pi(h_{k|1}h_{1|1})=0.
$$
\end{proof}

\begin{rmk}
By Proposition~\ref{prop:hprocess}~(iii), the second eigenfunction of $Q$ factorizes as $h_2=h_1\,h_{2|1}$.
The function $h_{2|1}$ is the slowest mode of the $h$-process.
The orthogonality relation $\langle h_1,h_2\rangle_{\mu_G}=0$ forces $h_2$ to change sign.
It is equivalent to the centering relation $\pi(h_{2|1})=0$.
\end{rmk}

\subsection{Time-lagged covariances}\label{sec:h-correlations}

For $f\in\LL_2(\pi)$ we set $\overline f:=f-\pi(f)$.
We denote by $(X^h_t)_{t\geq 0}$ the stationary $h$-process, with $X^h_0\sim\pi$, and by $\EE_\pi$ the corresponding expectation.
For $f,g\in\LL_2(\pi)$ and $\tau\geq0$, the time-lagged covariances of the stationary $h$-process are defined by
\begin{equation}\label{eq:Ch-def}
\Ch_{\tau}(f,g):=\EE_\pi\left(f(X^h_0)\,g(X^h_\tau)\right)-\EE_\pi\left(f(X^h_0)\right)\EE_\pi\left(g(X^h_\tau)\right)
=\EE_\pi\left(f(X^h_0)\,g(X^h_\tau)\right)-\pi(f)\,\pi(g).
\end{equation}
All our estimators are based on these covariances.

\begin{prop}\label{prop:mixing}
For any $f,g\in\LL_2(\pi)$ and $\tau\geq 1$, the time-lagged covariances (\ref{eq:Ch-def}) are given by
$$
\Ch_{\tau}(f,g)
=\sum_{k\geq 2}\lambda_{k|1}^\tau
\langle h_1f,h_k\rangle_{\mu_G}\,\langle h_1g,h_k\rangle_{\mu_G}.
$$
In addition, we have $$\left|\Ch_{\tau}(f,g)\right|\leq\lambda_{2|1}^\tau\,\Vert\overline f\Vert_{2,\pi}\Vert\overline g\Vert_{2,\pi}.
$$
\end{prop}

The proof of Proposition~\ref{prop:mixing} is given in Appendix~\ref{app:mixing}.
Propositions~\ref{prop:hprocess} and~\ref{prop:mixing} are classical.
We have included their short proofs only to keep the article self-contained.
The conjugation of Proposition~\ref{prop:hprocess}~(ii) is Doob's $h$-transform \cite{Doob-1957},
also called the ground state transformation in mathematical physics.
In the Feynman--Kac framework, it is the $h$-process representation of \cite[Section~7.6]{DM-book-2013}.
Proposition~\ref{prop:mixing} is the spectral representation of the stationary time correlations of a reversible
Markov chain, written in terms of the eigenfunctions of $Q$; see for instance \cite{Kipnis-Varadhan-1986} and \cite[Chapter~12]{LPW-2009}.
In quantum Monte Carlo, it is the spectral representation of the imaginary time correlation functions
$$
\langle\psi_0|\hat A\,e^{-\tau\Delta t\,(H-E_0)}\hat B|\psi_0\rangle=\sum_n e^{-\tau\Delta t\,(E_n-E_0)}\langle\psi_0|\hat A|\psi_n\rangle\langle\psi_n|\hat B|\psi_0\rangle.
$$
The correlation function methods for excited states are based on this representation
\cite{Baroni-Moroni-1999,Caffarel-Ceperley-1992,Ceperley-Bernu-1988}.

\section{Galerkin estimators of excited states}\label{sec:galerkin}

In this section, we show how the time-lagged covariances of the $h$-process can be used to estimate
the eigenvalues $\lambda_{k|1}$ and the eigenfunctions $h_{k|1}$ of $M_h$.
This yields estimates of the eigenpairs of $Q$, since we have
$$
(\lambda_k,h_k)=(\lambda_1\lambda_{k|1},h_1h_{k|1}).
$$
Following Galerkin's method, these estimates are obtained from the generalized eigenpairs of two $r\times r$ matrices.
Their entries are the time-lagged covariances $\Ch_\tau(f_i,f_j)$ of the $h$-process, where $f_1,\ldots,f_r$ are $r$ test functions.

Throughout this section, we assume that (\ref{eq:Hplus}) holds, so that $\lambda_k\geq 0$ and $\lambda_{k|1}=\lambda_k/\lambda_1$ for all $k$.
For any non-zero eigenvalue $\lambda_k$, we consider an orthonormal family of eigenfunctions as in (\ref{eq:spectral-QFK}). Thus we have
$$
\Vert h_{k|1}\Vert_{2,\pi}=\Vert h_k\Vert_{2,\mu_G}=\Vert \psi_k\Vert_{2,\mu}=1.
$$
As explained in Section~\ref{sec:intro-relax}, these results are deterministic and do not use (\ref{eq:H}).

\subsection{Test spaces and covariance matrices}\label{sec:test-spaces}
Let $f_1,\ldots,f_r$ be functions in $\LL_2(\pi)$ such that the centered functions $\overline f_i=f_i-\pi(f_i)$ are linearly independent.
We set
$$
{\mathcal T}:=\Span(\overline f_1,\ldots,\overline f_r)\subset\one^\perp.
$$
We call $f_1,\ldots,f_r$ the {\em test functions} and ${\mathcal T}$ the {\em test space}.
As in a Galerkin approximation, the generalized eigenvalue problem below searches for the slow modes $h_{k|1}$, $k\geq2$, in ${\mathcal T}$.

For $\tau\geq0$ we denote by $\Ch_\tau$ the $r\times r$ matrix with the entries $\Ch_\tau(i,j)$.
We write $\Ch_\tau(i,j)$ instead of $\Ch_\tau(f_i,f_j)$.
By reversibility, the matrix $\Ch_\tau$ is symmetric.
The matrix $\Ch_0$ is the Gram matrix of the functions $\overline f_1,\ldots,\overline f_r$ in $\LL_2(\pi)$.
It is positive definite since these functions are linearly independent.
By Proposition~\ref{prop:mixing}, for $\tau\geq1$ we have
$$
\Ch_\tau(i,j)=\sum_{k\geq2}\lambda_{k|1}^\tau\,\langle h_1f_i,h_k\rangle_{\mu_G}\,\langle h_1f_j,h_k\rangle_{\mu_G}.
$$
The centering removes the ground state, and all the excited eigenpairs contribute to $\Ch_\tau$.

\subsection{Rayleigh--Ritz estimates of the eigenpairs}\label{sec:rayleigh-ritz}

For $\varphi\in\LL_2(\pi)$, with $\varphi\neq0$, the Rayleigh quotient of $M_h^\tau$ is defined by
$$
R^h_\tau(\varphi):=\frac{\langle\varphi,M_h^\tau(\varphi)\rangle_\pi}{\Vert\varphi\Vert_{2,\pi}^2}.
$$
For any $v\in\RR^r$ we have
$$
\varphi=\sum_{1\leq i\leq r}v_i\,\overline f_i\in {\mathcal T}
\imp
R^h_\tau(\varphi)=\frac{v'\Ch_\tau v}{v'\Ch_0v }.
$$
Thus the critical points of the Rayleigh quotient solve the generalized eigenvalue problem
\begin{equation}\label{generalized-eigenvales}
\Ch_{\tau}v=\Lambda\,\Ch_0v.
\end{equation}
This is the Rayleigh--Ritz method for the operator $M_h^\tau$ in the test space ${\mathcal T}$, in a basis which is not orthonormal.
Since $\Ch_0$ is positive definite and $M_h^\tau$ is nonnegative, (\ref{generalized-eigenvales}) has $r$ real solutions
$$
\widehat\Lambda_{2|1}\geq\widehat\Lambda_{3|1}\geq\ldots\geq\widehat\Lambda_{r+1|1}\geq0,
$$
counted with multiplicities.
The associated eigenvectors $\widehat v_1,\ldots,\widehat v_r$ are normalized so that $\widehat v_j'\Ch_0\widehat v_j=1$.
For $1\leq j\leq r$, the Galerkin approximations of $\lambda_{j+1|1}$ and $h_{j+1|1}$ are defined by
$$
\widehat\lambda_{j+1|1}:=\widehat\Lambda_{j+1|1}^{1/\tau}
\andd
\widehat h_{j+1|1}:=\sum_{1\leq i\leq r}\widehat v_j(i)\,\overline f_i\in{\mathcal T}.
$$
The functions $\widehat h_{j+1|1}$ are unit vectors of $\LL_2(\pi)$.

\subsection{Rayleigh--Ritz error bounds}\label{sec:galerkin-errors}

If the test space ${\mathcal T}$ contains the eigenfunctions $h_{2|1},\ldots,h_{k+1|1}$,
the Galerkin method is exact for the corresponding eigenpairs.
In general, its errors are controlled by the angle between these eigenfunctions and the test space.
We assume that $\lambda_{k+1}>0$ for all $1\leq k\leq r$, and we let $\Pi_{\mathcal T}$ be the orthogonal projection on ${\mathcal T}$ in $\LL_2(\pi)$.
For $1\leq k\leq r$, we consider the subspace
$$
H_k:=\mathrm{span}(h_{2|1},\ldots,h_{k+1|1}).
$$
The largest principal angle $\theta_{{\mathcal T},k}\in[0,\pi/2]$ between $H_k$ and the test space is defined by
$$
\sin\theta_{{\mathcal T},k}:=\sup\left\{\Vert h-\Pi_{\mathcal T}h\Vert_{2,\pi}~:~h\in H_k~\mbox{\rm and}~\Vert h\Vert_{2,\pi}=1\right\}.
$$
We write $\theta_{\mathcal T}$ instead of $\theta_{{\mathcal T},1}$.
This is the angle $\angle_\pi(h_{2|1},{\mathcal T})$, so that $\sin\theta_{\mathcal T}$ is the distance from $h_{2|1}$ to ${\mathcal T}$.
The lag $\tau$ and the test space ${\mathcal T}$ are fixed in this section.

\begin{prop}\label{prop:galerkin}
For any $1\leq k\leq r$:
\begin{enumerate}[label=(\roman*)]
\item $\widehat\lambda_{k+1|1}\leq\lambda_{k+1|1}$;
\item if $\theta_{{\mathcal T},k}<\pi/2$, then 
$$
\widehat\lambda_{k+1|1}\geq\lambda_{k+1|1}\,(\cos\theta_{{\mathcal T},k})^{2/\tau}>0,
$$
that is
$$
0\leq\log\big(\lambda_{k+1|1}/\widehat\lambda_{k+1|1}\big)\leq\frac{1}{\tau}\log\frac{1}{\cos^2\theta_{{\mathcal T},k}};
$$
\item if $\lambda_2$ is a simple eigenvalue, then $\widehat\lambda_{2|1}=\lambda_{2|1}$ if and only if $h_{2|1}\in{\mathcal T}$, and in this
case $\widehat h_{2|1}=\pm h_{2|1}$.
\end{enumerate}
\end{prop}

Items (i) and (ii) do not require the eigenvalues to be simple.
The control of the eigenfunctions requires in addition a spectral gap.
We first state a sharp estimate for the second eigenfunction.
We then estimate all the Ritz vectors $\widehat h_{j+1|1}$, with $1\leq j\leq r$.

\begin{prop}\label{prop:galerkin-eigenfunction}
Assume that $\lambda_2$ is a simple eigenvalue, so that $\lambda_{3|1}<\lambda_{2|1}$. Then
$$
\sin^2\angle_\pi\left(\widehat h_{2|1},h_{2|1}\right)\leq\frac{\lambda_{2|1}^\tau-\widehat\lambda_{2|1}^{\tau}}{\lambda_{2|1}^\tau-\lambda_{3|1}^\tau}
\leq\frac{\sin^2\theta_{\mathcal T}}{1-(\lambda_{3|1}/\lambda_{2|1})^\tau}.
$$
\end{prop}

For the higher eigenfunctions, the relevant gap separates the eigenvalue $\lambda_{j+1|1}^\tau$ of $M_h^\tau$
from the other generalized eigenvalues. For $1\leq j\leq r$ we set
$$
\delta_j:=\min_{1\leq i\leq r,\,i\neq j}\left|\lambda_{j+1|1}^\tau-\widehat\Lambda_{i+1|1}\right|
\andd
\delta^\star_j:=\min_{1\leq i\leq r,\,i\neq j}\left|\lambda_{j+1|1}^\tau-\lambda_{i+1|1}^\tau\right|.
$$
The coupling between the test space and its orthogonal complement is measured by
$$
\beta_\tau:=\Vert\Pi_{\mathcal T}M_h^\tau(I-\Pi_{\mathcal T})\Vert
\quad\mbox{\rm on}\quad
\LL_{2,0}(\pi):=\{\varphi\in\LL_2(\pi)~:~\pi(\varphi)=0\}.
$$

\begin{prop}\label{prop:galerkin-higher}
Let $1\leq j\leq r$ be such that $\lambda_{j+1}$ is a simple eigenvalue and $\delta_j>0$. Then
$$
\sin\angle_\pi\left(\widehat h_{j+1|1},h_{j+1|1}\right)\leq\left(1+\frac{\beta_\tau^2}{\delta_j^2}\right)^{1/2}\sin\angle_\pi\left(h_{j+1|1},{\mathcal T}\right),
$$
with $\beta_\tau\leq\lambda_{2|1}^\tau$, $\sin\angle_\pi(h_{j+1|1},{\mathcal T})\leq\sin\theta_{{\mathcal T},j}$ and 
$$
\delta_j\geq\delta^\star_j-\lambda_{2|1}^\tau\sin^2\theta_{{\mathcal T},r}.
$$
In particular, if
$\lambda_{2|1}^\tau\sin^2\theta_{{\mathcal T},r}\leq\delta^\star_j/2$, then
$$
\sin\angle_\pi\left(\widehat h_{j+1|1},h_{j+1|1}\right)\leq\left(1+\frac{4\,\lambda_{2|1}^{2\tau}}{(\delta^\star_j)^2}\right)^{1/2}\sin\theta_{{\mathcal T},j}.
$$
\end{prop}

The first estimate is the Rayleigh--Ritz bound of \cite[Theorem~4.6]{Saad-2011}, applied to $M_h^\tau$ in $\LL_{2,0}(\pi)$.
The second one only involves the spectrum of $M_h$ and the angles $\theta_{{\mathcal T},j}$.
Unlike Proposition~\ref{prop:galerkin-eigenfunction}, these estimates are linear, and not quadratic,
in the distance from the eigenfunction to the test space.
However, they hold for all the indices $j$.
They only require $\lambda_{j+1}$ to be separated from the $r$ largest excited eigenvalues.
When $h_{j+1|1}\in{\mathcal T}$, the bound is zero, so that $\widehat h_{j+1|1}=\pm h_{j+1|1}$.

Propositions~\ref{prop:galerkin}--\ref{prop:galerkin-higher} are classical Rayleigh--Ritz estimates for
nonnegative self-adjoint operators, applied to $M_h^\tau$ in $\one^\perp$;
see for instance \cite{Knyazev-1997}, \cite[Chapter~11]{Parlett-1998} and \cite[Chapter~4]{Saad-2011}.
For the sake of completeness, short proofs are given in Appendix~\ref{app:galerkin}.
The map $U$ of Proposition~\ref{prop:hprocess} is unitary.
Thus $\angle_\pi(\widehat h_{j+1|1},h_{j+1|1})$ is also the angle in $\LL_2(\mu_G)$ between $h_{j+1}$ and $\widehat h_{j+1}:=h_1\widehat h_{j+1|1}$.
With a suitable choice of signs, we have (see Section~\ref{sec:notation-general})
$$
\Vert\widehat h_{j+1}-h_{j+1}\Vert_{2,\mu_G}^2\leq2\sin^2\angle_\pi(\widehat h_{j+1|1},h_{j+1|1}).
$$

\begin{rmk}\label{rmk:tradeoff}
Propositions~\ref{prop:galerkin} and~\ref{prop:galerkin-eigenfunction} quantify the trade-off in the choice of the lag $\tau$.
On the one hand, the Galerkin bias on $\log\lambda_2$ decays like $\sin^2\theta_{\mathcal T}/\tau$.
The eigenfunction error also decreases as the spectral separation $(\lambda_{3|1}/\lambda_{2|1})^\tau$ improves.
On the other hand, by Proposition~\ref{prop:mixing}, the entries of $\Ch_\tau$ decay like $\lambda_{2|1}^\tau$,
and so does the signal $\widehat\Lambda_{2|1}$.
\end{rmk}

\subsection{Perturbation of the covariance matrices}\label{sec:stability}

In practice, the matrices $\Ch_0$ and $\Ch_\tau$ cannot be computed.
The particle methods of the next sections are designed to approximate them.
In this section, we replace $\Ch_0$ and $\Ch_\tau$ by some symmetric matrices $\widetilde\Ch_0$ and $\widetilde\Ch_\tau$.
We study how this alters the eigenvalue and eigenfunction estimates introduced above.
We set $\varrho:=\Vert\Ch_0^{-1}\Vert$, and we assume that, for some parameters $\kappa_0$ and $\kappa_\tau$, we have
$$
\Vert\widetilde\Ch_0-\Ch_0\Vert\leq\kappa_0<\varrho^{-1}\andd
\Vert\widetilde\Ch_\tau-\Ch_\tau\Vert\leq\kappa_\tau
$$
in operator norm.
Since $\varrho^{-1}$ is the smallest eigenvalue of $\Ch_0$, the first condition ensures that $\widetilde\Ch_0$ is positive definite.
We let $\widetilde\Lambda_{2|1}\geq\ldots\geq\widetilde\Lambda_{r+1|1}$ be the generalized eigenvalues of the pair $(\widetilde\Ch_\tau,\widetilde\Ch_0)$.
They are the solutions of
$$
\widetilde\Ch_\tau v=\widetilde\Lambda\,\widetilde\Ch_0v
$$
for some $v\neq0$.
As in Section~\ref{sec:rayleigh-ritz}, we set $\widetilde\lambda_{j+1|1}:=\widetilde\Lambda_{j+1|1}^{1/\tau}$ when $\widetilde\Lambda_{j+1|1}>0$.

\begin{prop}\label{prop:stability-eigenvalues}
For all $1\leq j\leq r$ simultaneously, we have
\begin{equation}\label{eq:stability-all}
|\widehat\Lambda_{j+1|1}-\widetilde\Lambda_{j+1|1}|\leq\bar\kappa:=
\frac{\varrho (\kappa_\tau+\widehat\Lambda_{2|1}\,\kappa_0)}{1-\kappa_0\varrho}.
\end{equation}
\end{prop}

The proof of Proposition~\ref{prop:stability-eigenvalues} is given in Appendix~\ref{app:stability}.
The estimate (\ref{eq:stability-all}) is a Weyl-type inequality for symmetric definite pencils \cite[Chapter~VI]{Stewart-Sun-1990}.
It does not require any gap between the generalized eigenvalues, and it holds with multiplicities.
The stability of the generalized eigenvectors requires in addition a gap between the corresponding
generalized eigenvalue and the other ones, as in the Davis--Kahan theory \cite[Chapter~V]{Stewart-Sun-1990}.

For $1\leq j\leq r$, we let $\widetilde v_j$ be a generalized eigenvector of the pair $(\widetilde\Ch_\tau,\widetilde\Ch_0)$
associated with $\widetilde\Lambda_{j+1|1}$.
The perturbed counterpart of the Galerkin approximation $\widehat h_{j+1|1}$ is defined by
$$
\widetilde h_{j+1|1}:=\sum_{1\leq i\leq r}\widetilde v_j(i)\,\overline f_i .
$$
In practice, $\widetilde v_j$ is normalized by $\widetilde v_j'\widetilde\Ch_0\widetilde v_j=1$, since $\Ch_0$ is unknown.
We measure the distance between $\widetilde h_{j+1|1}$ and $\widehat h_{j+1|1}$ with the angles $\angle_\pi$ of Section~\ref{sec:notation-general}.
These angles depend neither on the signs nor on the normalizations of the eigenvectors.
Thus, in the proofs, we can normalize $\widetilde v_j$ by $\widetilde v_j'\Ch_0\widetilde v_j=1$.
In this case, $\widetilde h_{j+1|1}$ is a unit vector of $\LL_2(\pi)$.

\begin{prop}\label{prop:stability-eigenvectors}
Let $1\leq j\leq r$ be such that $\widehat\Lambda_{j+1|1}$ is a simple generalized eigenvalue, with
$$
\gamma_j:=\min_{1\leq i\leq r,\,i\neq j}\left|\widehat\Lambda_{i+1|1}-\widehat\Lambda_{j+1|1}\right|>0,
$$
and let $\bar\kappa$ be as in (\ref{eq:stability-all}). If $\bar\kappa<\gamma_j$, then
$$
\sin\angle_\pi\left(\widetilde h_{j+1|1},\widehat h_{j+1|1}\right)\leq\frac{\varrho\left(\kappa_\tau+|\widetilde\Lambda_{j+1|1}|\,\kappa_0\right)}{\gamma_j-\bar\kappa}.
$$
\end{prop}

Proposition~\ref{prop:stability-eigenvectors} is an estimate of Davis--Kahan type.
Its right-hand side tends to $0$ with the sizes $\kappa_0$ and $\kappa_\tau$ of the perturbations.
The gap $\gamma_j$ and the parameter $\varrho$ are fixed by the test space and the lag.
The proof is given in Appendix~\ref{app:stability}.

The function $\widetilde h_{j+1|1}$ involves the unknown means $\pi(f_i)$.
By contrast, the matrices $\Ch_\tau$ and $\Ch_0$, their perturbations and the generalized eigenvalues $\widetilde\Lambda_{j+1|1}$ do not require these means.
In practice, the means $\pi(f_i)$ are replaced by estimates $\widetilde m_i$, and we set
$$
\check h_{j+1|1}:=\sum_{1\leq i\leq r}\widetilde v_j(i)\left(f_i-\widetilde m_i\right)\with \widetilde m:=(\widetilde m_1,\ldots,\widetilde m_r).
$$
By the next lemma, replacing the means only adds their error to the bound of Proposition~\ref{prop:stability-eigenvectors}.

\begin{lem}\label{lem:estimated-means}
For any vector $\widetilde m\in\RR^r$, with $\pi(f):=(\pi(f_1),\ldots,\pi(f_r))$, we have
$$
\sin\angle_\pi\left(\check h_{j+1|1},\widehat h_{j+1|1}\right)\leq\sin\angle_\pi\left(\widetilde h_{j+1|1},\widehat h_{j+1|1}\right)+\varrho^{1/2}\,\left|\widetilde m-\pi(f)\right|.
$$
\end{lem}

\begin{proof}
We normalize $\widetilde v_j$ by $\widetilde v_j'\Ch_0\widetilde v_j=1$.
Then $\widetilde h_{j+1|1}$ is a unit vector of $\LL_2(\pi)$.
Since $\varrho^{-1}$ is the smallest eigenvalue of $\Ch_0$, we have
$$
|\widetilde v_j|^2\leq\varrho\,\widetilde v_j'\Ch_0\widetilde v_j=\varrho.
$$
We also have $\check h_{j+1|1}=\widetilde h_{j+1|1}+a\,\one$ with
$$
a:=\sum_i\widetilde v_j(i)\left(\pi(f_i)-\widetilde m_i\right)\imp |a|\leq\varrho^{1/2}\,|\widetilde m-\pi(f)|.
$$
Since $\pi(\widetilde h_{j+1|1})=0$, we have
$$
\langle\check h_{j+1|1},\widetilde h_{j+1|1}\rangle_\pi=1
\andd
\Vert\check h_{j+1|1}\Vert_{2,\pi}^2=1+a^2.
$$
This implies that
$$
\sin\angle_\pi\left(\check h_{j+1|1},\widetilde h_{j+1|1}\right)=\frac{|a|}{(1+a^2)^{1/2}}\leq|a| .
$$
We conclude with the triangle inequality for the sines of the angles (Section~\ref{sec:notation-general}).
\end{proof}

Since $\one$ is orthogonal to the test space in $\LL_2(\pi)$, the error on the means only adds a constant
to the estimated ratio $h_{j+1|1}$.

\section{Feynman--Kac models}\label{sec:paths}

The $h$-process cannot be simulated, since $M_h$ depends on the unknown pair $(\lambda_1,h_1)$.
In this section, we show that the Feynman--Kac path measures associated with $(G,M)$ can be used instead.
The price to pay is a boundary bias, which is quantified in Theorem~\ref{theo:two-time}.
All the results of this section are deterministic.
Their particle approximations are discussed in Section~\ref{sec:particle-models}.

\subsection{Definition of the model}\label{sec:FK-review}
By construction, the transition of the $h$-process of Section~\ref{sec:hprocess} is given by
\begin{equation}\label{PhM}
M_h(x,dy)=\frac{Q_s(x,dy)\,\psi_1(y)}{Q_s(\psi_1)(x)}=\frac{Q(x,dy)\,h_1(y)}{Q(h_1)(x)}=\frac{M(x,dy)\,h_1(y)}{M(h_1)(x)}.
\end{equation}
Thus $M_h$ is also the $h$-transform of $M$ associated with the function $h_1$.

We fix an initial distribution $\eta_0$ on $E$ and we set $E_n:=E^{n+1}$.
The unnormalized and normalized Feynman--Kac path measures on $E_n$ are defined by
$$
\Gamma_n(d(x_0,\ldots,x_n)):=\eta_0(dx_0)\,Q(x_0,dx_1)\cdots Q(x_{n-1},dx_n)
\andd
\QQ_n:=\frac{\Gamma_n}{\Gamma_n(\one)}.
$$
The normalizing constant $\Gamma_n(\one)=\eta_0 Q^n(\one)$ is positive and finite.
For any function $F_n$ on $E_n$ we have the Feynman--Kac formula
$$
\Gamma_n(F_n)=\EE\Big(F_n(X_0,\ldots,X_n)\prod_{0\leq k<n}G(X_k)\Big).
$$
In the above display, $X_k$ stands for a Markov chain with transition $M$ and initial distribution $\eta_0$;
see for instance \cite{DM-book-2004,DM-book-2013}.
By (\ref{eq:gstar}) and (\ref{eq:h1-bounds}) we also have
\begin{equation}\label{eq:hstar}
\sup h_1\leq h_\star\,\inf h_1
\with
h_\star:=q_\star\,g_\star^{1/2}\leq q_\star^2 .
\end{equation}
We shall also use the following minorization property.

\begin{lem}\label{lem:contraction}
With the probability measure $\overline{\mu}:=G^{-1/2}\mu/\mu(G^{-1/2})$, for any $x\in E$ we have
$$
q^{-1}_{\star}~\overline{\mu}(dy)
\leq
M(x,dy)\leq q_{\star}~\overline{\mu}(dy).
$$
\end{lem}

\begin{proof}
We have
$$
M(x,dy)=G(x)^{-1/2}q_s(x,y)\,G(y)^{-1/2}\mu(dy)\andd G(x)^{1/2}=\int q_s(x,z)\,G(z)^{-1/2}\mu(dz).
$$
This implies that
$$
M(x,dy)=\frac{q_s(x,y)\,G(y)^{-1/2}\mu(dy)}{\int q_s(x,z)\,G(z)^{-1/2}\mu(dz)}.
$$
We conclude using (\ref{eq:H}).
\end{proof}

\subsection{Evolution semigroups}

For a function $f$ on $E$ and $0\leq k\leq n$, we denote by $f_{[k]}$ the function on $E_n$ defined by
$f_{[k]}(\bfx_n):=f(x_k)$ for any $\bfx_n=(x_0,\ldots,x_n)\in E_n$.
In this notation, we have
\begin{equation}\label{FK-marg}
\Gamma_n(f_{[n]})=\gamma_n(f):=\EE\Big(f(X_n)\prod_{0\leq k<n}G(X_k)\Big)
\andd
\QQ_n(f_{[n]})=\eta_n(f):={\gamma_n(f)}/{\gamma_n(\one)}.
\end{equation}
For $0\leq k\leq n$, we also set
\begin{equation}\label{eq:Kkn}
Q_{k,n}(f)(x_k):=\EE\left(f(X_n)\prod_{k\leq l<n}G(X_l)\,\middle\vert\,X_k=x_k\right)=Q^{n-k}(f)(x_k),
\end{equation}
with the convention $Q_{n,n}=Q^0:=I$.
Composing the integral actions (\ref{int-op-def}), we have
$$
\gamma_n=\gamma_kQ_{k,n}\andd \eta_n=\phi^{n-k}(\eta_k)
\with
\phi(\eta):=\Ba_{G}(\eta) M=\frac{\eta Q}{(\eta Q)(\one)},
$$
and the convention $\phi^0:=I$.
For any probability measure $\nu$ on $E$ and $n\geq0$, we have
$$
\phi^n(\nu)=\frac{\nu Q^n}{\nu Q^n(\one)}.
$$

The historical process $\Xa_n:=(X_0,\ldots,X_n)$ is a Markov chain on the path spaces $E_n$.
Its transitions from $E_n$ into $E_{n+1}$ are given by
$$
\Ma_{n+1}(\bfx_n,d\mathbf{y}_{n+1}):=\delta_{\bfx_n}\left(d(y_0,\ldots,y_n)\right)\,M(x_n,dy_{n+1}).
$$
They extend a path by an elementary move of its terminal state.
We also set $\Ga_n(\bfx_n):=G(x_n)$.
The path-space counterpart of the semigroup (\ref{eq:Kkn}) is defined by
$$
\Qa_{k,n}(F_n)(\bfx_k):=\EE\left(F_n(\Xa_n)\prod_{k\leq l<n}\Ga_l(\Xa_l)\,\middle\vert\,\Xa_k=\bfx_k\right).
$$
The Feynman--Kac formula then reads
\begin{equation}\label{FK-marg-path}
\Gamma_n(F_n)=\EE\Big(F_n(\Xa_n)\prod_{0\leq k<n}\Ga_k(\Xa_k)\Big)
\imp
\Gamma_n=\Gamma_k\Qa_{k,n}.
\end{equation}
In other words, the path measures $(\Gamma_n,\QQ_n)$ are the marginal measures (\ref{FK-marg}) of the historical process.
Since the state spaces $E_n$ depend on the time parameter, the corresponding flow is time-inhomogeneous.
For any $p\leq n$ and any probability measure $\mathbb{P}$ on $E_n$, we set
$$
\Phi_{n+1}(\mathbb{P}):=\Ba_{\Ga_n}(\mathbb{P})\,\Ma_{n+1}
\andd
\Phi_{p,n}:=\Phi_{n}\circ\Phi_{n-1}\circ\cdots\circ\Phi_{p+1},
$$
with the convention $\Phi_{n,n}:=I$.
For any probability measure $\mathbb{P}$ on $E_p$ we have
$$
\QQ_{n+1}=\Phi_{n+1}(\QQ_n)
\andd
\Phi_{p,n}(\mathbb{P})=\frac{\mathbb{P}\,\Qa_{p,n}}{\mathbb{P}\,\Qa_{p,n}(\one)}.
$$
These are the path-space counterparts of the evolution equations of the marginal measures $\eta_n$
\cite[Section~3.4]{DM-book-2004}, \cite[Section~15.1]{DM-book-2013}.
We identify a probability measure $\nu$ on $E$ with a probability measure on $E_0$.
The Feynman--Kac path measure on $E_n$ with initial distribution $\nu$ is
\begin{equation}\label{eq:Phi-0n}
\Phi_{0,n}(\nu)=\frac{\nu\,\Qa_{0,n}}{\nu\,\Qa_{0,n}(\one)}.
\end{equation}
For any bounded function $f$ on $E$ we have
$$
\QQ_n=\Phi_{0,n}(\eta_0)
\andd
\Phi_{0,n}(\nu)(f_{[n]})=\phi^n(\nu)(f).
$$

\subsection{The leading eigen-triple}\label{sec:fixed-point}

Recall that $Q$ is self-adjoint in $\LL_2(\mu_G)$, with $\mu_G=G^{-1}\mu$. We set
\begin{equation}\label{def-eta-infty}
\eta_\infty(dx):=\Ba_{h_1}(\mu_G)(dx)=\frac{1}{\mu_G(h_1)}~h_1(x)\,\mu_G(dx).
\end{equation}
For any bounded function $f$ we have
$$
(\eta_\infty Q)(f)=\mu_G(h_1)^{-1}\langle h_1,Q(f)\rangle_{\mu_G}=\mu_G(h_1)^{-1}\langle Q(h_1),f\rangle_{\mu_G}=\lambda_1~\eta_\infty(f).
$$
This yields
\begin{equation}\label{fixed-points}
\eta_\infty Q=\lambda_1~\eta_\infty,\qquad
\phi(\eta_\infty)=\eta_\infty\andd
(\eta_\infty Q)(\one)=\eta_\infty (G)=\lambda_1.
\end{equation}
In addition, we have
$$
h_1(x)\,\eta_\infty(dx)=\mu_G(h_1)^{-1}\,h_1(x)^2\,\mu_G(dx)=\mu_G(h_1)^{-1}\,\pi(dx).
$$
This implies that
\begin{equation}\label{eq:eta-infty-pi}
\Ba_{h_1}(\eta_\infty)=\pi
\andd
\eta_\infty(h_1)=\frac{\mu_G(h_1^2)}{\mu_G(h_1)}=\frac{1}{\mu_G(h_1)}.
\end{equation}
Thus $\eta_\infty$ is a left eigenmeasure of $Q$ and the fixed point of the flow $\phi$.
It is also invariant for the Markov transition $K_{\eta_\infty}=S_{\eta_\infty}M$ of Section~\ref{sec:mckean},
since $\eta_\infty K_{\eta_\infty}=\phi(\eta_\infty)=\eta_\infty$.
The triple $(\lambda_1,\eta_\infty,h_1)$ is called the leading eigen-triple of $Q$
\cite{DGJ-Lyapunov-2026,DGJ-lagged-2026}.
In these works, $\eta_\infty$ is called the quasi-invariant measure.
When $G\leq1$, the Feynman--Kac model describes a Markov chain with transitions $M$, killed with probability $1-G$ at each step.
In this situation, $\eta_n$ is the law of the chain conditioned to survive up to time $n$.
The fixed point $\eta_\infty$ is its quasi-stationary distribution, also called the Yaglom limit, and $\lambda_1$ is its survival rate
\cite{Champagnat-Villemonais-2016,Collet-Martinez-SanMartin-2013}, \cite[Section~2.5.1]{DM-book-2004}, \cite{DM-Doucet-2004,Meleard-Villemonais-2012}.

The ground state can be recovered from $\eta_\infty$ when the density $p$ can be evaluated.
We consider the symmetric kernel $k_G(x,y):=G(x)\,p(x,y)\,G(y)$.
We have $Q(x,dy)=k_G(x,y)\,\mu_G(dy)$, so that
$$
\lambda_1h_1(x)=Q(h_1)(x)=\mu_G(h_1)\,\eta_\infty\left(k_G(x,\cdot)\right).
$$
Integrating with respect to $\eta_\infty$ and using (\ref{eq:eta-infty-pi}), we find that
\begin{equation}\label{eq:h1-eta-infty}
\lambda_1=\mu_G(h_1)^2\,(\eta_\infty\otimes\eta_\infty)(k_G)
\imp
h_1(x)=\frac{\eta_\infty\left(k_G(x,\cdot)\right)}{\left(\lambda_1\,(\eta_\infty\otimes\eta_\infty)(k_G)\right)^{1/2}} .
\end{equation}
Therefore, estimates of $\lambda_1$ and $h_1$ can be obtained from an estimate of the fixed point $\eta_\infty$.
By Theorem~\ref{theo:two-time}~(iv) below, $\eta_\infty$ is the limit of the flow $\eta_n=\phi^n(\eta_0)$.

\subsection{The $h$-process representation}\label{sec:h-representation}

By (\ref{eq:h1-bounds}), the functions $\psi_1$ and $h_1$ are bounded above and below by positive constants.
Thus the spaces $\LL_2(\pi)$, $\LL_2(\mu)$ and $\LL_2(\mu_G)$ coincide, with equivalent norms.
The following uniform mixing property of the $h$-process is the main ingredient of this section.

\begin{lem}\label{lem:h-mixing}
For any $f\in\LL_2(\pi)$ and $k\geq1$,
\begin{align*}
\Vert M_h^k(f)-\pi(f)\Vert_\infty\leq c\,\lambda_{2|1}^{\,k-1}\,
\Vert\overline f\Vert_{2,\pi},\qquad\text{with}\qquad \overline f=f-\pi(f).
\end{align*}
\end{lem}

\begin{proof}
We have
$$
M_h^k(f)-\pi(f)=M_h^k(\overline f)=\lambda_1^{-k}~Q_s^k(\psi_1\overline f)/\psi_1\andd
\langle \psi_1,\psi_1\overline f\rangle_\mu=\pi(\overline f)=0.
$$
We conclude with Theorem~\ref{theo:ground}~(iv) and the lower bound of $\psi_1$ in (\ref{eq:h1-bounds}),
using the identity $\Vert \psi_1\overline f\Vert_{2,\mu}=\Vert\overline f\Vert_{2,\pi}$.
\end{proof}

\begin{lem}\label{lem:h-representation}
Let $\nu$ be a probability measure on $E$, let $(X^h_k)_{k\geq 0}$ be the $h$-process with transition $M_h$, started
here from the initial distribution
$$
\Ba_{h_1}(\nu)(dx)=\frac{h_1(x)\,\nu(dx)}{\nu(h_1)}
$$
instead of $\pi$, and let
$\PP^h_n$ be the law of $(X^h_0,\ldots,X^h_n)$. Then
$$
\Phi_{0,n}(\nu)(d(x_0,\ldots,x_n))=\frac{h_1^{-1}(x_n)}{\EE\left(h_1^{-1}(X^h_n)\right)}~\PP^h_n(d(x_0,\ldots,x_n)) .
$$
\end{lem}

\begin{proof}
By (\ref{PhM}), we have $Q(x,dy)=\lambda_1h_1(x)M_h(x,dy)h_1(y)^{-1}$.
This implies that
$$
\nu(dx_0)\prod_{1\leq k\leq n}Q(x_{k-1},dx_k)
=\lambda_1^n\,\nu(h_1)\,\Ba_{h_1}(\nu)(dx_0)\prod_{1\leq k\leq n}M_h(x_{k-1},dx_k)\;h_1(x_n)^{-1}.
$$
We conclude by normalization.
\end{proof}

The terminal factor $h_1^{-1}$ of Lemma~\ref{lem:h-representation} is propagated backward by the $h$-process.
For any $l\geq0$ we set
\begin{equation}\label{def-varpi-l}
\varpi_l:=\frac{M_h^l(h_1^{-1})}{\pi(h_1^{-1})}.
\end{equation}

\begin{lem}\label{lem:terminal-weights}
For any $j,l\geq 0$ we have
$$M_h^j(\varpi_l)=\varpi_{j+l}, \qquad\pi(\varpi_l)=1,\quad \mbox{\rm and}\quad h_\star^{-1}\leq\varpi_l\leq h_\star.$$ In addition, for $l\geq1$, we have
$$\Vert\varpi_l-\one\Vert_\infty\leq c\,\lambda_{2|1}^{\,l-1}.$$
\end{lem}

\begin{proof}
The first identity is the semigroup property.
By (\ref{eq:hstar}), we have $\sup\varpi_0\leq h_\star\inf\varpi_0$, so that $h_\star^{-1}\leq\varpi_0\leq h_\star$.
These properties are preserved by the Markov transition $M_h$, which leaves $\pi$ invariant.
The last estimate follows from Lemma~\ref{lem:h-mixing}, since $\Vert\varpi_0-\one\Vert_{2,\pi}\leq h_\star$.
\end{proof}

\subsection{The boundary bias}\label{sec:covariances}

For functions $f,g$ on $E$ and $0\leq k,l\leq n$, we set
$$
(f_{[k]}\,g_{[l]})(\bfx_n):=f(x_k)\,g(x_{l})
$$
for any $\bfx_n=(x_0,\ldots,x_n)\in E_n$.
We use the covariances (\ref{eq:Cov-functions}) on the path spaces $E_n$.
They are taken with respect to the Feynman--Kac path measures and their particle approximations.
Their target is the covariance $\Ch_\tau$ of the stationary $h$-process defined in (\ref{eq:Ch-def}).
For $0\leq k,l\leq n$, we set
\begin{equation}\label{refCnpij}
C^{(n)}_{k,l}(f,g):=\Cov_{\QQ_n}\left(f_{[k]},g_{[l]}\right).
\end{equation}
Let $\nu$ be a probability measure on $E$ and let $k,\tau,d\geq0$. We set $\ell:=k+\tau+d$.
By Lemma~\ref{lem:h-representation} and the Markov property of the $h$-process,
for any bounded functions $f,g$ we have
\begin{equation}\label{eq:two-time-h}
\Phi_{0,\ell}(\nu)\left(f_{[k]}\,g_{[k+\tau]}\right)=\frac{\nu\left(h_1\,M_h^k(\varphi_d)\right)}{\nu\left(h_1\,\varpi_\ell\right)}
\with  \varphi_d:=f\,M_h^\tau\left(g\,\varpi_d\right).
\end{equation}
In other words, the conditional trajectories are those of the $h$-process started from $\Ba_{h_1}(\nu)$.
They are weighted at the terminal time by $\varpi_d$, which tends to $\one$ as the depth $d$ increases.
The next theorem quantifies the two resulting boundary biases.

\begin{theo}\label{theo:two-time}
Let $\nu$ be a probability measure on $E$, let $k\geq1$ and $\tau,d\geq0$, and set $\ell:=k+\tau+d$.
For any $f,g\in B_1(E)$, we have:
\begin{enumerate}[label=(\roman*)]
\item the initial bias estimate
\begin{equation}\label{eq:initial-bias}
\left|\Phi_{0,\ell}(\nu)\left(f_{[k]}\,g_{[k+\tau]}\right)-\Phi_{0,\ell}(\eta_\infty)\left(f_{[k]}\,g_{[k+\tau]}\right)\right|
\leq c\,\lambda_{2|1}^{\,k-1}\,\Vert\nu-\eta_\infty\Vert_{\rm tv};
\end{equation}
\item if $d\geq1$, the terminal bias estimate
\begin{equation}\label{eq:stationary-bias}
\left|\Phi_{0,\ell}(\eta_\infty)\left(f_{[k]}\,g_{[k+\tau]}\right)-\EE_\pi\left(f(X^h_0)\,g(X^h_\tau)\right)\right|
\leq c\,\lambda_{2|1}^{\,d-1};
\end{equation}
\item if $d\geq1$, the covariance estimate
\begin{equation}\label{eq:cov-bias}
\left|\Cov_{\Phi_{0,\ell}(\nu)}\left(f_{[k]},g_{[k+\tau]}\right)-\Ch_\tau(f,g)\right|
\leq c\left(\lambda_{2|1}^{\,k-1}\,\Vert\nu-\eta_\infty\Vert_{\rm tv}+\lambda_{2|1}^{\,d-1}\right);
\end{equation}
\item for any $l\geq1$, the marginal estimate
\begin{equation}\label{eq:lagged-marginal}
\left|\phi^l(\nu)(f)-\eta_\infty(f)\right|\leq c\,\lambda_{2|1}^{\,l-1}\,\Vert\nu-\eta_\infty\Vert_{\rm tv}.
\end{equation}
\end{enumerate}
In particular, with $\nu=\eta_0$, $n=\ell$ and $d=n-k-\tau\geq1$, we have
\begin{align*}
|C^{(n)}_{k,k+\tau}(f,g)-\Ch_\tau(f,g)|&\leq c\left(\lambda_{2|1}^{\,k-1}\,\Vert\eta_0-\eta_\infty\Vert_{\rm tv}+\lambda_{2|1}^{\,d-1}\right)\leq 2c\,\lambda_{2|1}^{(k\wedge d)-1}
\intertext{and}
|\eta_n(f)-\eta_\infty(f)|&\leq c\,\lambda_{2|1}^{\,n-1}\,\Vert\eta_0-\eta_\infty\Vert_{\rm tv}\leq c\,\lambda_{2|1}^{\,n-1}.
\end{align*}
\end{theo}

The proof of the theorem is given in Appendix~\ref{app:two-time}.
The qualitative content of this result is classical.
Far from the terminal time, the conditional trajectories of a Feynman--Kac path measure evolve as the $h$-process
\cite[Section~7.6]{DM-book-2013}.
The $h$-process is the discrete time analogue of the $Q$-process of a Markov process conditioned on not being killed.
Far from the initial time, the $h$-process is close to its invariant measure.
Under strong mixing conditions, the exponential stability of Feynman--Kac semigroups
and the convergence to their stationary distribution were first proved in \cite{DM-Guionnet-2001,DM-Miclo-2000}.
Theorem~\ref{theo:two-time} provides a non-asymptotic two-time estimate at the rate given by the spectral gap,
uniform in the lag and in the initial distribution.
The initial bias is proportional to $\Vert\nu-\eta_\infty\Vert_{\rm tv}$.
To the best of our knowledge, this estimate is not available in this form in the literature,
although the underlying arguments are standard.
This factor explains why the lagged estimators of Section~\ref{sec:lagged}
are accurate with a fixed number of particles.

\section{Feynman--Kac particle models}\label{sec:particle-models}

The measures $\eta_n$ and $\QQ_n$ of Section~\ref{sec:paths} cannot be computed. In this section, we describe the particle algorithms
which approximate them. They are the mean field particle interpretations of the McKean models of Section~\ref{sec:mckean}, with the
maximal coupling selection (Section~\ref{sec:max-coupling}). Since the path measures are the marginal measures of the historical
process, the same algorithms, run with path-valued particles, give the genealogical tree models and the covariance estimators
(Section~\ref{sec:genealogical}). Their time averages give the lagged estimators (Section~\ref{sec:lagged}).

\subsection{Mean field particle models}\label{sec:mckean}

Let $S_\eta$ be a collection of Markov transitions such that $\eta S_\eta=\Ba_G(\eta)$ for any probability measure $\eta$ on $E$. Then we
have
$$
\eta_{n+1}=\phi(\eta_n)=\eta_nK_{\eta_n}\with K_\eta:=S_\eta M.
$$
The measures $\eta_n$ are thus the laws of the states of a nonlinear Markov chain, called a McKean interpretation of the flow, whose
transitions $K_{\eta_n}$ depend on the law of the current state \cite[Section~2.5.3]{DM-book-2004}, \cite[Section~1.2.1]{DM-book-2013}.
The choice of the selection transitions $S_\eta$ is far from unique. All the ones we use are {\em acceptance-rejection} selections: a
particle at $x$ stays at $x$ with some probability $\alpha_\eta(x)$, and otherwise jumps to a point chosen with a probability measure
$\Xi(\eta)$:
$$
S_\eta(x,dy)=\alpha_\eta(x)\,\delta_x(dy)+\left(1-\alpha_\eta(x)\right)~\Xi(\eta)(dy).
$$
Given the acceptance probabilities, the condition $\eta S_\eta=\Ba_G(\eta)$ determines the law of the jumps. When $\eta(\alpha_\eta)<1$, it
holds if, and only if,
$$
0\leq\alpha_\eta\leq1\wedge\frac{G}{\eta(G)}
\andd 
\Xi(\eta)(dy)=\frac{1}{\eta(1-\alpha_\eta)}\left(\frac{G(y)}{\eta(G)}-\alpha_\eta(y)\right)\eta(dy).
$$
This follows from the decomposition
$$
\eta S_\eta(f)=\eta(\alpha_\eta f)+\eta(1-\alpha_\eta)\,\Xi(\eta)(f)=\eta(\alpha_\eta f)+\eta\left(\left(\frac{G}{\eta(G)}-\alpha_\eta\right)f\right)=\Ba_G(\eta)(f).
$$
When $\alpha_\eta=1$ $\eta$-almost everywhere, we have $G/\eta(G)=1$ and $S_\eta=Id$. The acceptance probabilities range from
$\alpha_\eta=0$, where all the particles are resampled, to the largest choice $\alpha_\eta=1\wedge (G/\eta(G))$.

The mean field particle model associated with the McKean transitions $K_\eta$ is the Markov chain $\xi_n=(\xi^i_n)_{1\leq i\leq N}\in E^N$,
starting with $N$ independent random variables with common law $\eta_0$, whose components are conditionally independent given
$\xi_n$, with the laws
$$
\PP\left(\xi^i_{n+1}\in dx\,\middle|\,\xi_n\right)=K_{\eta^N_n}(\xi^i_n,dx)
\with
\eta^N_n:=m(\xi_n)
$$
\cite[Chapter~3]{DM-book-2004}, \cite[(1.53)]{DM-book-2013}, \cite{DM-Miclo-2000}. The particles $\xi^i_n$ depend on $N$; to simplify the
notation, we do not indicate this dependence. Each particle first selects a point $\widehat\xi^i_n$ with the law $S_{\eta^N_n}(\xi^i_n,\cdot)$,
and then moves to $\xi^i_{n+1}$ with the law $M(\widehat\xi^i_n,\cdot)$. This yields the conditional unbiasedness property
\begin{equation}\label{eq:CI}
\EE(\eta^N_{n+1}\,|\,\Ta_n)=\eta^N_n K_{\eta^N_n}=\phi(\eta^N_n)\with\Ta_n:=\sigma(\xi_0,\ldots,\xi_n).
\tag{CI}
\end{equation}
For the genealogical tree models of Section~\ref{sec:genealogical}, we use the $\sigma$-field $\Aa_n\supset\Ta_n$ generated by the
populations and their ancestral lines up to the time $n$; (\ref{eq:CI}) also holds with $\Aa_n$ in place of $\Ta_n$. In the literature
on genetic algorithms, the multinomial selection $S_\eta(x,\cdot)=\Ba_G(\eta)$ is called proportional, or roulette wheel, selection
\cite{Goldberg-1989,Holland-1975}.

\paragraph{The maximal coupling selection.}\label{sec:max-coupling} In this article, we use the maximal acceptance (or maximal coupling)
selection
\begin{equation}\label{eq:MC}
S_\eta(x,dy)=\left(1\wedge\frac{G(x)}{\eta(G)}\right)\delta_x(dy)+\left(1-\frac{G(x)}{\eta(G)}\right)_+\Ba_{(G-\eta(G))_+}(\eta)(dy).
\tag{MC}
\end{equation}
A rejected particle jumps to a point chosen with a probability proportional to the excess $(G-\eta(G))_+$ of the potential above its
mean. A particle is rejected with the probability
$$
\eta\left(\left(1-\frac{G}{\eta(G)}\right)_+\right)=\Vert\eta-\Ba_G(\eta)\Vert_{\rm tv}\leq\PP(X\neq Y)
$$
for any pair of random variables $X\sim\eta$ and $Y\sim\Ba_G(\eta)$. The transition (\ref{eq:MC}) is thus a maximal coupling of $\eta$ and
$\Ba_G(\eta)$: among the selections above, it moves the particles with the smallest probability. For $x=(x^1,\ldots,x^N)\in E^N$, the
$i$-th particle stays at $x^i$ with probability $1\wedge (G(x^i)/m(x)(G))$. Otherwise, it jumps to a point $x^j$ chosen with probability
proportional to $(G(x^j)/m(x)(G)-1)_+$, independently of the other particles.

This choice matters for the time discretizations of continuous time models, with $G=e^{-\Delta t V}$ and $M=e^{\Delta t L}$ for some
Markov generator $L$. With (\ref{eq:MC}), a particle is moved with the probability $\Delta t\,(V(x)-\eta(V))_++O(\Delta t^2)$. As
$\Delta t\rightarrow0$, the particle models converge to the interacting jump models in which each particle is killed at rate
$(V(x)-\eta^N(V))_+$ and replaced by a copy of a particle chosen with probability proportional to $(\eta^N(V)-V)_+$
\cite[Section~1.5.2]{DM-book-2004}, \cite[Section~9.6]{DM-book-2013}. With the multinomial selection, all the particles are resampled
at each step, and the asymptotic variances of the particle estimates diverge as $\Delta t\rightarrow0$ \cite[Section~9.6.2]{DM-book-2013},
\cite{DM-Jacob-Lee-Murray-Peters-2013}.

\subsection{Genealogical tree models}\label{sec:genealogical}

The path measures $\QQ_n$ are the marginal measures of the historical process, and they satisfy $\QQ_{n+1}=\Phi_{n+1}(\QQ_n)$
(Section~\ref{sec:FK-review}). The particle models of Section~\ref{sec:mckean} can thus be run with the historical process in place of
the Markov chain. The particles are the paths
$$
\zeta^i_n:=\left(\xi^i_{0,n},\xi^i_{1,n},\ldots,\xi^i_{n,n}\right)\in E_n,\qquad 1\leq i\leq N.
$$
The selection step selects these paths according to the potential $G$ evaluated at their terminal states $\xi^i_{n,n}$. The mutation
step extends each selected path by an elementary $M$-move of its terminal state, and keeps its past unchanged. The paths $\zeta^i_n$
are thus the ancestral lines of the particles $\xi^i_n:=\xi^i_{n,n}$: for $0\leq k\leq n$, the state $\xi^i_{k,n}$ is the position at
time $k$ of the ancestor of $\xi^i_n$. The occupation measure of the genealogical tree is
$$
\QQ^N_n:=m(\zeta_n)\with\zeta_n:=\left(\zeta^i_n\right)_{1\leq i\leq N}
$$
\cite[Chapter~3]{DM-book-2004}, \cite[Chapter~15]{DM-book-2013}, \cite{DM-Miclo-2001}. Its terminal marginal is $\eta^N_n$.

For any bounded functions $f$ on $E$ and $F$ on $E_n$, we set
\begin{equation}\label{eq:unbiased}
\gamma^N_n(f):=\eta^N_n(f)\prod_{0\leq k<n}\eta^N_k(G)
\andd 
\Gamma^N_n(F):=\QQ^N_n(F)\prod_{0\leq k<n}\eta^N_k(G).
\end{equation}
These are unbiased estimators of $\gamma_n$ and $\Gamma_n$, that is
$$
\EE(\gamma^N_n(f))=\gamma_n(f)\andd\EE(\Gamma^N_n(F))=\Gamma_n(F).
$$
This property only uses (\ref{eq:CI}). It was first proved in \cite{DM-1996}; see also \cite[Section~9.4]{DM-book-2004},
\cite[Chapter~9]{DM-book-2013}, \cite[(1.16) and Section~2.2.4]{DM-Hu-Wu-2012} and \cite[Proposition~2.17]{DM-Miclo-2000}.

\label{sec:cov-estimators}Let $f_1,\ldots,f_r$ be the test functions of
Section~\ref{sec:galerkin}, and let $\Ch_0$ and $\Ch_\tau$ be the $r\times r$ matrices defined in that section. The genealogical tree
estimators of the covariances (\ref{refCnpij}) are
$$
C^{(N,n)}_{k,l}(f,g):=\Cov_{\QQ^N_n}\left(f_{[k]},g_{[l]}\right).
$$
By Lemma~\ref{lem:concentration} and Theorem~\ref{theo:two-time}, for any fixed $\tau\geq0$ we have
$$
C^{(N,n)}_{k,k+\tau}(f,g)\longrightarrow_{N\rightarrow\infty}C^{(n)}_{k,k+\tau}(f,g)=\Cov_{\QQ_n}\left(f_{[k]},g_{[k+\tau]}\right)\longrightarrow_{k\wedge(n-k)\rightarrow\infty}\Ch_\tau(f,g).
$$
To simplify the notation, we write $C^{(n)}_{k,k+\tau}(i,j)$ and $C^{(N,n)}_{k,k+\tau}(i,j)$ instead of $C^{(n)}_{k,k+\tau}(f_i,f_j)$ and
$C^{(N,n)}_{k,k+\tau}(f_i,f_j)$, and $f_{i,[k]}:=(f_i)_{[k]}$. The matrix $C^{(N,n)}_{k,k}$ is symmetric, but for $\tau\geq1$ the matrix
$C^{(N,n)}_{k,k+\tau}$ is in general not symmetric. We thus estimate the symmetric matrix $\Ch_\tau$ by
$$
\widetilde C^{(N,n)}_{k,k+\tau}:=\frac12\left(C^{(N,n)}_{k,k+\tau}+\left(C^{(N,n)}_{k,k+\tau}\right)^{\prime}\right).
$$
The approximation error of these estimators is controlled by the following exponential concentration inequality.

\begin{lem}[Exponential concentration]\label{lem:concentration}
For any $n\geq0$, any function $F$ on $E_n$ with $\osc(F)\leq1$, any $N\geq1$ and any $\alpha\geq0$, the event
$$
\left|[\QQ^N_n-\QQ_n](F)\right|\leq c\,\sqrt{\frac{(n+1)(1+\alpha)}{N}}
$$
has probability at least $1-e^{-\alpha}$.
\end{lem}

The proof of Lemma~\ref{lem:concentration}, with explicit constants which only depend on $h_\star=q_\star g_\star^{1/2}$
(Lemma~\ref{lem:concentration-explicit}), is given in Appendix~\ref{app:concentration}. The bound grows like $\sqrt{n}$ with the time
horizon $n$. This is a quantitative form, under (\ref{eq:H}), of the instability of the forward walking estimators of quantum Monte Carlo;
the weight fluctuations only enter through the constant $c$.

\subsection{Lagged particle measures}\label{sec:lagged}

The genealogical tree estimators have a bias of order $1/N$ \cite[Proposition~15.3.1]{DM-book-2013}, which only vanishes when the
number of particles tends to infinity. In quantum Monte Carlo, one often runs a single long simulation with a moderate number of
particles, and averages the estimators over time. The bias of order $1/N$ of these time averages is the population control bias of
diffusion Monte Carlo. It is classically corrected by reweighting each measurement with the product of the mean potentials over the
preceding steps \cite{Hetherington-1984,UNR-1993}. The lagged Feynman--Kac formulae of \cite{ACDMJ-2025} provide a framework for these
time averages: the particle model is a uniformly ergodic Markov chain, and suitably weighted time averages converge almost surely,
with a fixed number of particles, to quantities whose distance to the target is exponentially small in the lag. Below we extend this
approach to the two-time functionals of the genealogical trees.

We consider the particle model of Section~\ref{sec:mckean} with the selection (\ref{eq:MC}), together
with its genealogical tree. For $0\leq p\leq n$, the unnormalized particle measures started at the time $p$ are
$$
\gamma^N_{p,n}(f):=\eta^N_n(f)\prod_{p\leq q<n}\eta^N_q(G)=\frac{\gamma^N_n(f)}{\gamma^N_p(\one)}
\imp
\gamma^N_{p,n}(\one)=\prod_{p\leq q<n}\eta^N_q(G).
$$
We fix a window length $\ell\geq0$. For any time $p\geq0$, the {\em window measure} $\QQ^N_{p,p+\ell}$ is the occupation measure of the
ancestral lines of the particles at the time $p+\ell$, over the time window $\{p,\ldots,p+\ell\}$:
$$
\QQ^N_{p,p+\ell}:=m\left(\zeta_{p,p+\ell}\right)
\with
\zeta_{p,p+\ell}:=\left(\zeta^i_{p,p+\ell}\right)_{1\leq i\leq N}
\andd
\zeta^i_{p,p+\ell}:=\left(\xi^i_{p,p+\ell},\ldots,\xi^i_{p+\ell,p+\ell}\right).
$$
The corresponding {\em unnormalized window measure} is
$$
\Gamma^N_{p,p+\ell}:=\gamma^N_{p,p+\ell}(\one)\,\QQ^N_{p,p+\ell}.
$$
These are measures on $E_\ell$, whose coordinates are indexed by the position $k\in\{0,\ldots,\ell\}$ in the window, and not by the
absolute time $p+k$. For instance, we have
$$
\QQ^N_{p,p+\ell}(f_{[\ell]})=\eta^N_{p+\ell}(f)\andd\Gamma^N_{p,p+\ell}(f_{[\ell]})=\gamma^N_{p,p+\ell}(f).
$$

The lagged estimators are averages over the first $n$ windows; here, $n$ is the number of windows of the run,
and not the time horizon of the path measures. We set
$$
\Gamma^{(\ell,N)}_{n}:=\frac1n\sum_{0\leq p<n}\Gamma^N_{p,p+\ell}
\andd 
\gamma^{(\ell,N)}_{n}:=\frac1n\sum_{0\leq p<n}\gamma^N_{p,p+\ell} .
$$
The {\em lagged estimators} are the probability measures on $E_\ell$ defined for any $F\in B_1(E_\ell)$ by
$$
\WW^{(\ell,N)}_{n}(F):=\frac{\Gamma^{(\ell,N)}_{n}(F)}{\Gamma^{(\ell,N)}_{n}(\one)}
=\frac{\sum_{0\leq p<n}\gamma^N_{p,p+\ell}(\one)\,\QQ^N_{p,p+\ell}(F)}{\sum_{0\leq p<n}\gamma^N_{p,p+\ell}(\one)}.
$$
For functions of the terminal states, we set
$$
\eta^{(\ell,N)}_n(f):=\WW^{(\ell,N)}_{n}(f_{[\ell]})=\frac{\gamma^{(\ell,N)}_{n}(f)}{\gamma^{(\ell,N)}_{n}(\one)}.
$$
This is the lagged estimator of $\eta_\infty(f)$ of \cite[(3.2)]{ACDMJ-2025}.

In the sequel, the number of particles $N$ is fixed, and we do not indicate the
dependence on the window length $\ell$ in the notation. For any functions $f$ and $g$ and $k+\tau\leq\ell$, the lagged estimator of the
covariance $\Ch_\tau(f,g)$ of the $h$-process is
$$
L^{(N,n)}_{k,k+\tau}(f,g):=\Cov_{\WW^{(\ell,N)}_{n}}\left(f_{[k]},g_{[k+\tau]}\right).
$$
The moments of the two-time functionals are thus averaged over the windows before the covariances are formed. By
Theorem~\ref{theo:lagged} below, for any fixed $\tau\geq0$ we have
$$
L^{(N,n)}_{k,k+\tau}(f,g)\longrightarrow_{n\rightarrow\infty}\Cov_{\Phi_{0,\ell}(\pi^N)}\left(f_{[k]},g_{[k+\tau]}\right)\longrightarrow_{k\wedge(\ell-k)\rightarrow\infty}\Ch_\tau(f,g),
$$
where the second limit is taken as the window length $\ell$ grows. We write $L^{(N,n)}_{k,k+\tau}(i,j)$ instead of $L^{(N,n)}_{k,k+\tau}(f_i,f_j)$,
and we denote by $L^{(N,n)}_{k,k+\tau}$ the $r\times r$ matrix with these entries. The symmetric estimate of $\Ch_\tau$ is
$$
\widetilde L^{(N,n)}_{k,k+\tau}:=\frac12\left(L^{(N,n)}_{k,k+\tau}+\left(L^{(N,n)}_{k,k+\tau}\right)^{\prime}\right).
$$

The next theorem describes the behaviour of the lagged estimators as $n\rightarrow\infty$.

\begin{theo}\label{theo:lagged}
Let $N\geq1$ and $\ell\geq0$.
\begin{enumerate}[label=(\roman*)]
\item The particle model $(\xi_n)_{n\geq0}$ is a uniformly ergodic Markov chain on $E^N$.
Its invariant probability measure $\Pi^N$ is exchangeable, and its one-dimensional
marginal $\pi^N$ satisfies $$\Vert\pi^N-\eta_\infty\Vert_{\rm tv}\leq c/N.
$$
\item For any $F\in B_1(E_\ell)$, almost surely we have
$$
\lim_{n\rightarrow\infty}\WW^{(\ell,N)}_{n}(F)=\Phi_{0,\ell}(\pi^N)(F).
$$
\item Let $k,d\geq1$ and $\tau\geq0$, and assume that $\ell=k+\tau+d$, so that the positions $k$ and $k+\tau$ are at
the distances $k$ and $d$ from the ends of the window. For any $f,g\in B_1(E)$, almost surely, we have
$$
\limsup_{n\rightarrow\infty}\left|L^{(N,n)}_{k,k+\tau}(f,g)-\Ch_\tau(f,g)\right|
\leq c\left(\frac{\lambda_{2|1}^{\,k-1}}{N}+\lambda_{2|1}^{\,d-1}\right).
$$
\end{enumerate}
\end{theo}

The proof of Theorem~\ref{theo:lagged} is given in Appendix~\ref{app:lagged}. The next theorem quantifies the statistical error of the
lagged estimators, with a fixed number of particles. We set
\begin{equation}\label{eq:cNL}
c_{\ell,N}:=3\sqrt2\;g_\star^{\ell}\left(\ell+q_\star^N\right)^{1/2}.
\end{equation}

\begin{theo}\label{theo:lagged-fluct}
Let $N\geq1$ and $\ell\geq0$. For any initial distribution of
the particles, any $n\geq1$ and any $F\in B_1(E_\ell)$:
 \begin{align*}
 \EE\left(\left|\WW^{(\ell,N)}_{n}(F)-\Phi_{0,\ell}(\pi^N)(F)\right|^2\right)^{1/2}\leq c_{\ell,N}/\sqrt n.
 \end{align*}
Consequently, for any $k,d\geq1$, $\tau\geq0$ with $\ell=k+\tau+d$, and any $f,g\in B_1(E)$, we have
$$
\EE\left(\left|L^{(N,n)}_{k,k+\tau}(f,g)-\Ch_\tau(f,g)\right|^2\right)^{1/2}
\leq c\left(\frac{\lambda_{2|1}^{\,k-1}}{N}+\lambda_{2|1}^{\,d-1}\right)+\frac{3\,c_{\ell,N}}{\sqrt n}.
$$
\end{theo}

The last estimate is the non-asymptotic counterpart of Theorem~\ref{theo:lagged}~(iii). With $N$ fixed, the error tends to $0$ when
the distances $k$ and $d$ to the ends of the window increase, and then the length $n$ of the run tends to $\infty$. The proof of
Theorem~\ref{theo:lagged-fluct} is given in Appendix~\ref{app:lagged-fluct}.

The lagged estimators also satisfy an exponential concentration inequality, with a fixed number of particles, which follows from the
Hoeffding inequality for uniformly ergodic Markov chains of \cite{Glynn-Ormoneit-2002}. We set
\begin{equation}\label{eq:cNL-exp}
\bar c_{\ell,N}:=6\sqrt3\,(\ell+1)\,q_\star^{N}\,g_\star^{\,\ell}.
\end{equation}

\begin{prop}\label{prop:lagged-concentration}
Let $N\geq1$ and $\ell\geq0$. For any initial distribution of the particles, any $n\geq1$, $F\in B_1(E_\ell)$ and $\alpha\geq0$, the event
$$
\left|\WW^{(\ell,N)}_{n}(F)-\Phi_{0,\ell}(\pi^N)(F)\right|\leq\bar c_{\ell,N}\,\sqrt{\frac{1+\alpha}{n}}
$$
has probability at least $1-e^{-\alpha}$.
\end{prop}

The proof of Proposition~\ref{prop:lagged-concentration} is given in Appendix~\ref{app:lagged-fluct}. The constants $c_{\ell,N}$ and
$\bar c_{\ell,N}$ come from two sources:
\begin{itemize}
\item the Doeblin conditions satisfied by the population after one step, and by the windows of the genealogical tree after $\ell+1$
steps, with the constant $q_\star^{-N}$;
\item the ratio $g_\star^\ell$ of the extreme values of the weights of the windows.
\end{itemize}
This dependence in $N$ and $\ell$ is very pessimistic. For the model of Section~\ref{sec:num-finite}, with $q_\star\simeq128$,
$g_\star\simeq3.35$ and $\ell=32$, the observed errors are of order $10^{-3}$ for $n=10^5$. Under Lyapunov conditions, estimates with a
polynomial dependence on $\ell$ and fluctuations of order $1/\sqrt{nN}$ are obtained in \cite{DGJ-lagged-2026}; see also
\cite[Theorem~4.3]{ACDMJ-2025}.

\section{Particle spectral estimates}\label{sec:particles}

Throughout this section, the particle models are those of Section~\ref{sec:particle-models}, with the selection (\ref{eq:MC}). The
particle estimators depend on the number of particles $N$ and on the parameter $n$. For the genealogical tree estimators, $n$ is the
time horizon. For the lagged estimators, $n$ is the number of windows, and the estimators also depend on the window length $\ell$.
These parameters are fixed in each statement, and we do not indicate them in the notation: the superscripts $({\rm gen})$ and
$({\rm lag})$ refer to the genealogical tree and to the lagged estimators. Limits as $n\rightarrow\infty$ are taken with the other
parameters fixed.

\subsection{The first eigenpair of $Q$}\label{sub:Q1}

By (\ref{fixed-points}), we have $\lambda_1=\eta_\infty(G)$. Lemma~\ref{lem:concentration} and Theorem~\ref{theo:lagged}~(i)--(ii) thus
suggest the following two estimators of the top eigenvalue of $Q$:
\begin{equation}\label{eq:estimateLambda1}
\widetilde{\lambda}_1^{({\rm gen})}:=\QQ^N_n(G_{[n]})=\eta_n^N(G)\andd\widetilde{\lambda}_1^{({\rm lag})}:=\WW^{(\ell,N)}_{n}(G_{[\ell]})=\eta^{(\ell,N)}_n(G).
\end{equation}
Combining Lemma~\ref{lem:concentration} with the estimate (\ref{eq:lagged-marginal}) of Theorem~\ref{theo:two-time}, we obtain a high
probability bound on $|\widetilde{\lambda}_1^{({\rm gen})}-\lambda_1|$. This bound increases like $\sqrt{n}$ with the time horizon $n$. A
time-uniform bound follows from the $\LL_p$-estimates of \cite[Theorem~14.3.1 and Proposition~12.2.4]{DM-book-2013}, combined with
(\ref{eq:lagged-marginal}): for any $p\geq 1$, $N\geq 1$ and $n\geq 1$, we have
\begin{equation}\label{eq:lambda1-particles}
\EE\left(\left|\widetilde\lambda^{({\rm gen})}_1-\lambda_1\right|^p\right)^{1/p}
\leq c_p\left(\frac{1}{\sqrt N}+\lambda_{2|1}^{\,n-1}\right).
\end{equation}
Time-uniform high probability bounds then follow from Markov's inequality.

For the lagged estimator $\widetilde\lambda^{({\rm lag})}_1$, we first study its limit as $n\rightarrow\infty$.

\begin{cor}\label{cor:lagged-lambda1}
Let $N\geq 1$ and $\ell\geq1$. Almost surely, we have
$$
\lim_{n\rightarrow\infty}\widetilde\lambda^{({\rm lag})}_1=\phi^\ell(\pi^N)(G)
\andd
\left|\phi^\ell(\pi^N)(G)-\lambda_1\right|\leq c\,\frac{\lambda_{2|1}^{\,\ell-1}}{N}.
$$
\end{cor}

\begin{proof}
The almost sure limit is Theorem~\ref{theo:lagged}~(ii) with $F=G_{[\ell]}$. The estimate follows from $\lambda_1=\eta_\infty(G)$, from
(\ref{eq:lagged-marginal}) applied to $f=G/\Vert G\Vert_\infty$, and from Theorem~\ref{theo:lagged}~(i).
\end{proof}

Combining Theorems~\ref{theo:lagged} and~\ref{theo:lagged-fluct} with Corollary~\ref{cor:lagged-lambda1}, we obtain the following
$\LL_2$-bound.

\begin{prop}[Lagged estimator of $\lambda_1$]\label{cor:lagged-lambda1-fluct}
Let $N\geq 1$ and $\ell\geq 1$. For any initial distribution of the particles and any $n\geq1$,
$$
\EE\left(\left|\widetilde\lambda^{({\rm lag})}_1-\lambda_1\right|^2\right)^{1/2}\leq c\left(\frac{\lambda_{2|1}^{\,\ell-1}}{N}+\frac{c_{\ell,N}}{\sqrt n}\right)
$$
with the constant $c_{\ell,N}$ defined in \eqref{eq:cNL}. In addition, almost surely,
$$
\left|\log\widetilde\lambda^{({\rm lag})}_1-\log\lambda_1\right|\leq c\,\left|\widetilde\lambda^{({\rm lag})}_1-\lambda_1\right|.
$$
\end{prop}

\begin{proof}
By Theorem~\ref{theo:lagged}~(ii), we have $\Phi_{0,\ell}(\pi^N)(G_{[\ell]})=\phi^\ell(\pi^N)(G)$. The first estimate follows from
Theorem~\ref{theo:lagged-fluct} with $F=G_{[\ell]}/\Vert G\Vert_\infty$, from Corollary~\ref{cor:lagged-lambda1} and from Minkowski's
inequality. The estimator $\widetilde\lambda^{({\rm lag})}_1$ is a weighted average of the values $\eta^N_{p+\ell}(G)$, so that
$$
\widetilde\lambda^{({\rm lag})}_1\wedge\lambda_1\geq\inf G\imp\left|\log\widetilde\lambda^{({\rm lag})}_1-\log\lambda_1\right|\leq\frac{\left|\widetilde\lambda^{({\rm lag})}_1-\lambda_1\right|}{\inf G}.
$$
\end{proof}

By Corollary~\ref{cor:lagged-lambda1} and Proposition~\ref{prop:lagged-concentration}, applied to $F=G_{[\ell]}/\Vert G\Vert_\infty$, with
probability at least $1-\delta$, the relative error on $\lambda_1$ is at most
$$
c\left(\frac{\lambda_{2|1}^{\,\ell-1}}{N}+\bar c_{\ell,N}\sqrt{\frac{1+\log(1/\delta)}{n}}\right).
$$
The first term is the population control bias of the time averages, reduced by the exponentially small factor $\lambda_{2|1}^{\,\ell-1}$.
The second one is the statistical error.

When the density $p$ can be evaluated, the representation (\ref{eq:h1-eta-infty}) of the ground state suggests the estimators
$$
\widetilde h^{({\rm gen})}_1(x):=\frac{\widetilde u^{({\rm gen})}(x)}{\left(\widetilde\lambda^{({\rm gen})}_1\,(\eta^N_n\otimes\eta^N_n)(k_G)\right)^{1/2}}
\with 
\widetilde u^{({\rm gen})}(x):=\eta^N_n\left(k_G(x,\cdot)\right),
$$
and
$$
\widetilde h^{({\rm lag})}_1(x):=\frac{\widetilde u^{({\rm lag})}(x)}{\left(\widetilde\lambda^{({\rm lag})}_1\,(\eta^{(\ell,N)}_n\otimes\eta^{(\ell,N)}_n)(k_G)\right)^{1/2}}
\with 
\widetilde u^{({\rm lag})}(x):=\eta^{(\ell,N)}_n\left(k_G(x,\cdot)\right).
$$
We recall that
$$
u(x):=\eta_\infty\left(k_G(x,\cdot)\right)=\lambda_1\,\mu_G(h_1)\,h_1(x)
$$
(Section~\ref{sec:fixed-point}), and we set
\begin{equation}\label{eq:eps1}
\varepsilon^{({\rm gen})}_1:=\frac{\Vert\widetilde u^{({\rm gen})}-u\Vert_{2,\mu_G}}{\lambda_1\,\mu_G(h_1)}
\andd 
\varepsilon^{({\rm lag})}_1:=\frac{\Vert\widetilde u^{({\rm lag})}-u\Vert_{2,\mu_G}}{\lambda_1\,\mu_G(h_1)}.
\end{equation}

\begin{prop}[Ground state]\label{prop:ground-state}
We have
$$
\sin\angle_{\mu_G}(\widetilde h^{({\rm gen})}_1,h_1)\leq\varepsilon^{({\rm gen})}_1
\andd
\sin\angle_{\mu_G}(\widetilde h^{({\rm lag})}_1,h_1)\leq\varepsilon^{({\rm lag})}_1.
$$
In addition:
\begin{enumerate}[label=(\roman*)]
\item for any $N\geq 1$, $n\geq 1$ and $\ell\geq 1$, and any initial distribution of the particles,
$$
\EE\left(\left(\varepsilon^{({\rm gen})}_1\right)^2\right)^{1/2}\leq c\left(\frac{1}{\sqrt N}+\lambda_{2|1}^{\,n-1}\right)
\andd
\EE\left(\left(\varepsilon^{({\rm lag})}_1\right)^2\right)^{1/2}\leq c\left(\frac{\lambda_{2|1}^{\,\ell-1}}{N}+\frac{c_{\ell,N}}{\sqrt n}\right);
$$
\item for any $N\geq 1$ and $\ell\geq 1$, almost surely,
$$
\limsup_{n\rightarrow\infty}\varepsilon^{({\rm lag})}_1\leq c\,\frac{\lambda_{2|1}^{\,\ell-1}}{N}.
$$
\end{enumerate}
\end{prop}

The proof of Proposition~\ref{prop:ground-state} is given in Appendix~\ref{app:ground-state}.

\subsection{The eigenpairs of $M_h$}\label{sub:M}

The eigenpairs $(\lambda_{k|1},h_{k|1})$, $k\geq2$, of $M_h$ are estimated with the generalized eigenvalue problem of
Section~\ref{sec:galerkin}, using particle approximations $(\widetilde\Ch_\tau,\widetilde\Ch_0)$ of the matrices $(\Ch_\tau,\Ch_0)$. In this
subsection, we assume (\ref{eq:Hplus}), and $f_1,\ldots,f_r\in B_1(E)$ are the test functions of Section~\ref{sec:test-spaces}.

We recall that $\varrho:=\Vert\Ch_0^{-1}\Vert$. Since $\Ch_0$ is positive definite, with diagonal entries $\pi(\overline f_i^{\,2})\leq1$, we have
$$
\Vert\Ch_0\Vert\leq{\rm tr}(\Ch_0)\leq r\imp r\varrho\geq r\,\Vert\Ch_0\Vert^{-1}\geq1.
$$
For any $\delta\in\,]0,1[$, $N\geq 1$, $k,d\geq 1$ and $\tau\geq 1$, we set
\begin{equation}\label{eq:precision-delta}
\alpha_{r,\delta}:=\log\frac{16\,r^2}{\delta}
\andd
\varepsilon_{N,d}(\delta):=c\,r\,\varrho\left(\sqrt{\frac{\alpha_{r,\delta}\,(1+\tau+d)}{N}}+\lambda_{2|1}^{\,d-1}\right),
\end{equation}
as well as
\begin{equation}\label{eq:precision-lag}
\varepsilon^{({\rm lag})}_{N,k,d}:=c\,r\,\varrho\left(\frac{\lambda_{2|1}^{\,k-1}}{N}+\lambda_{2|1}^{\,d-1}\right).
\end{equation}
In the above displays, $c\geq1$ is a constant which only depends on the model; it is given in the proofs of
Theorem~\ref{theo:second} and Proposition~\ref{prop:lagged-ratios}.

\paragraph{Genealogical tree covariance estimators.} The first approach uses the genealogical tree estimators of
Section~\ref{sec:cov-estimators}:
\begin{equation}\label{eq:cov1}
\left(\widetilde\Ch_\tau,\widetilde\Ch_0\right):=\left(\widetilde C^{(N,n)}_{k,k+\tau},\,C^{(N,n)}_{k+\tau,k+\tau}\right).
\end{equation}
These estimators are subject to two errors. The first one is the boundary bias. By Theorem~\ref{theo:two-time}~(iii) with $\nu=\eta_0$,
we have
$$
\left|C^{(n)}_{k,k+\tau}(f,g)-\Ch_\tau(f,g)\right|\leq c\left(\lambda_{2|1}^{\,k-1}+\lambda_{2|1}^{\,d-1}\right)\with d:=n-k-\tau.
$$
The second one is the particle error, which grows with the time horizon $n=k+\tau+d$ (Lemma~\ref{lem:concentration}). For an
arbitrary initial distribution $\eta_0$, we thus choose the smallest time horizon such that $k\geq d$, that is
\begin{equation}\label{eq:canonical-times}
k:=d\andd  n:=2d+\tau.
\end{equation}
In this case, we have
$$
n+1\leq2(1+\tau+d)\andd\left|C^{(n)}_{k,k+\tau}(f,g)-\Ch_\tau(f,g)\right|\leq 2c\,\lambda_{2|1}^{\,d-1}.
$$
When $\eta_0$ is close to $\eta_\infty$, for instance after a burn-in period, $k$ can be taken smaller than $d$ (Remark~\ref{rmk:choice-kd}).

\paragraph{Lagged covariance estimators.} The second approach uses the lagged estimators of Section~\ref{sec:lagged}:
\begin{equation}\label{eq:cov2}
\left(\widetilde\Ch_\tau,\widetilde\Ch_0\right):=\left(\widetilde L^{(N,n)}_{k,k+\tau},\,L^{(N,n)}_{k+\tau,k+\tau}\right).
\end{equation}
In this case, $N$ and the window length $\ell$ are fixed, and $k$ and $k+\tau$ are positions in the window, at the distances $k\geq1$
and $d:=\ell-k-\tau\geq1$ from its ends.

\subsubsection{Estimation of the eigenvalues}

When the matrix $\widetilde\Ch_0$ is positive definite, we denote by $\widetilde\Lambda^{({\rm gen})}_{j+1|1}$ and $\widetilde\Lambda^{({\rm lag})}_{j+1|1}$,
$1\leq j\leq r$, the generalized eigenvalues of the pairs (\ref{eq:cov1})--(\ref{eq:canonical-times}) and (\ref{eq:cov2}). When they
are positive, we set
\begin{equation}\label{eq:estimate-ratios}
\widetilde\lambda^{({\rm gen})}_{j+1|1}:=\left(\widetilde\Lambda^{({\rm gen})}_{j+1|1}\right)^{1/\tau}
\andd 
\widetilde\lambda^{({\rm lag})}_{j+1|1}:=\left(\widetilde\Lambda^{({\rm lag})}_{j+1|1}\right)^{1/\tau}.
\end{equation}
With the estimators (\ref{eq:estimateLambda1}) of $\lambda_1$, the eigenvalues $\lambda_{j+1}=\lambda_1\lambda_{j+1|1}$ of $Q$ are estimated by
\begin{equation}\label{eq:estimate-higher}
\widetilde\lambda^{({\rm gen})}_{j+1}:=\widetilde\lambda^{({\rm gen})}_1\,\widetilde\lambda^{({\rm gen})}_{j+1|1}
\andd 
\widetilde\lambda^{({\rm lag})}_{j+1}:=\widetilde\lambda^{({\rm lag})}_1\,\widetilde\lambda^{({\rm lag})}_{j+1|1}.
\end{equation}
The next theorem gives a high probability bound on the genealogical tree estimates of the generalized eigenvalues and of $\lambda_1$,
on the same event.

\begin{theo}\label{theo:second}
Let $\tau\geq1$ and $d\geq1$, with the times (\ref{eq:canonical-times}). For any
$\delta\in\,]0,1[$ such that $\varepsilon_{N,d}(\delta)\leq1/2$, there exists an event of probability at
least $1-\delta$ on which $\widetilde\Ch_0$ is positive definite and
$$
\max_{1\leq j\leq r}\left|\widetilde\Lambda^{({\rm gen})}_{j+1|1}-\widehat\Lambda_{j+1|1}\right|\vee
\left|\log\widetilde\lambda^{({\rm gen})}_1-\log\lambda_1\right|\leq\varepsilon_{N,d}(\delta).
$$
\end{theo}

The proof of Theorem~\ref{theo:second} is given in Appendix~\ref{app:second}. The confidence level $\delta$ only enters through the
factor $\sqrt{\alpha_{r,\delta}}$, in front of the particle error; the boundary bias $\lambda_{2|1}^{\,d-1}$ is deterministic. Markov's
inequality applied to $\LL_p$-estimates would instead give the factor $\delta^{-1/p}$, in front of both terms. The factor $\log(r^2)$
comes from the union bound over the entries of the covariance matrices.

Combining Proposition~\ref{prop:galerkin} and Theorem~\ref{theo:second}, we obtain the following corollary.

\begin{cor}[Eigenvalues, genealogical tree estimators]\label{cor:ratios-particles}
On the event of Theorem~\ref{theo:second}, for any $1\leq j\leq r$ such that $\lambda_{j+1}>0$,
$\theta_{{\mathcal T},j}<\pi/2$, and
\begin{equation}\label{eq:signal-condition}
\varepsilon_{N,d}(\delta)\leq\frac12\,\lambda_{j+1|1}^\tau\cos^2\theta_{{\mathcal T},j},
\end{equation}
we have $\widetilde\Lambda^{({\rm gen})}_{j+1|1}>0$ and
\begin{enumerate}[label=(\roman*)]
\item for the eigenvalue of $M_h$,
$$
\left|\log\widetilde\lambda^{({\rm gen})}_{j+1|1}-\log\lambda_{j+1|1}\right|
\leq\frac{2\,\varepsilon_{N,d}(\delta)}{\tau\,\lambda_{j+1|1}^\tau\cos^2\theta_{{\mathcal T},j}}
+\frac{1}{\tau}\log\frac{1}{\cos^2\theta_{{\mathcal T},j}};
$$
\item for the eigenvalue of $Q$,
$$
\left|\log\widetilde\lambda^{({\rm gen})}_{j+1}-\log\lambda_{j+1}\right|
\leq\varepsilon_{N,d}(\delta)\left(1+\frac{2}{\tau\,\lambda_{j+1|1}^\tau\cos^2\theta_{{\mathcal T},j}}\right)
+\frac{1}{\tau}\log\frac{1}{\cos^2\theta_{{\mathcal T},j}}.
$$
\end{enumerate}
For $j=1$, $\theta_{{\mathcal T},1}=\theta_{\mathcal T}$ is the angle between $h_{2|1}$ and the test space.
\end{cor}

\begin{proof}
We write $\widetilde\Lambda_{j+1|1}$ and $\widetilde\lambda_{j+1|1}$ instead of $\widetilde\Lambda^{({\rm gen})}_{j+1|1}$ and $\widetilde\lambda^{({\rm gen})}_{j+1|1}$. We have
$$
\log\widetilde\lambda_{j+1|1}-\log\lambda_{j+1|1}=\frac1\tau\left[\log\widetilde\Lambda_{j+1|1}-\log\widehat\Lambda_{j+1|1}\right]+\frac1\tau\left[\log\widehat\Lambda_{j+1|1}-\log\lambda_{j+1|1}^\tau\right].
$$
By Proposition~\ref{prop:galerkin}, we have
$$
\lambda_{j+1|1}^\tau\cos^2\theta_{{\mathcal T},j}\leq\widehat\Lambda_{j+1|1}\leq\lambda_{j+1|1}^\tau
\imp
0\leq\log\lambda_{j+1|1}^\tau-\log\widehat\Lambda_{j+1|1}\leq\log\frac{1}{\cos^2\theta_{{\mathcal T},j}}.
$$
By (\ref{eq:signal-condition}) and Theorem~\ref{theo:second}, we also have
$$
\widehat\Lambda_{j+1|1}\geq2\varepsilon_{N,d}(\delta)
\imp
\widetilde\Lambda_{j+1|1}\geq\widehat\Lambda_{j+1|1}/2>0
\andd
|\log\widetilde\Lambda_{j+1|1}-\log\widehat\Lambda_{j+1|1}|\leq\frac{2\,\varepsilon_{N,d}(\delta)}{\widehat\Lambda_{j+1|1}}.
$$
This gives (i). Item (ii) follows from (i), from Theorem~\ref{theo:second} and from the decomposition
$$
\log\widetilde\lambda^{({\rm gen})}_{j+1}-\log\lambda_{j+1}=\left[\log\widetilde\lambda^{({\rm gen})}_1-\log\lambda_1\right]+\left[\log\widetilde\lambda^{({\rm gen})}_{j+1|1}-\log\lambda_{j+1|1}\right].
$$
\end{proof}

In Corollary~\ref{cor:ratios-particles}~(i), the first term is the particle and boundary error, and the second one is the Galerkin bias.
The Galerkin bias does not depend on the particles, and it decreases like $1/\tau$.
The particle error is amplified by the factor $1/(\tau\lambda_{j+1|1}^\tau)$, since the signal $\widehat\Lambda_{j+1|1}$ decays geometrically with the lag.
Thus reducing the Galerkin bias by increasing the lag requires the number of particles to grow like $\lambda_{j+1|1}^{-2\tau}$.
The condition (\ref{eq:signal-condition}) ensures that $\widetilde\Lambda^{({\rm gen})}_{j+1|1}$ is positive, so that its $\tau$-th root is defined.

For the lagged estimators, we first study the limits as $n\rightarrow\infty$, as in Corollary~\ref{cor:lagged-lambda1}. In this
situation, the number of particles $N$ is fixed, and the precision is governed by the positions $k$ and $d$ in the window.

\begin{prop}[Eigenvalues of $M_h$, lagged estimators]\label{prop:lagged-ratios}
Let $N\geq1$, $\tau\geq1$, $k,d\geq1$ and $\ell=k+\tau+d$. If $\varepsilon^{({\rm lag})}_{N,k,d}\leq1/2$, then, almost surely, the
generalized eigenvalues $\widetilde\Lambda^{({\rm lag})}_{j+1|1}$ converge as $n\rightarrow\infty$ to limits $\Lambda^{({\rm lag})}_{j+1|1}$ such that
$$
\max_{1\leq j\leq r}\left|\Lambda^{({\rm lag})}_{j+1|1}-\widehat\Lambda_{j+1|1}\right|\leq\varepsilon^{({\rm lag})}_{N,k,d}.
$$
If moreover $\lambda_{j+1}>0$, $\theta_{{\mathcal T},j}<\pi/2$ and 
$$
\varepsilon^{({\rm lag})}_{N,k,d}\leq\frac12\lambda_{j+1|1}^\tau\cos^2\theta_{{\mathcal T},j},
$$
then, almost surely,
$$
\limsup_{n\rightarrow\infty}\left|\log\widetilde\lambda^{({\rm lag})}_{j+1|1}-\log\lambda_{j+1|1}\right|
\leq\frac{2\,\varepsilon^{({\rm lag})}_{N,k,d}}{\tau\,\lambda_{j+1|1}^\tau\cos^2\theta_{{\mathcal T},j}}
+\frac{1}{\tau}\log\frac{1}{\cos^2\theta_{{\mathcal T},j}}
$$
and, for the estimator (\ref{eq:estimate-higher}) of the eigenvalue $\lambda_{j+1}$ of $Q$,
$$
\limsup_{n\rightarrow\infty}\left|\log\widetilde\lambda^{({\rm lag})}_{j+1}-\log\lambda_{j+1}\right|
\leq\varepsilon^{({\rm lag})}_{N,k,d}\left(1+\frac{2}{\tau\,\lambda_{j+1|1}^\tau\cos^2\theta_{{\mathcal T},j}}\right)
+\frac{1}{\tau}\log\frac{1}{\cos^2\theta_{{\mathcal T},j}}.
$$
\end{prop}

The proof of Proposition~\ref{prop:lagged-ratios} is given in Appendix~\ref{app:lagged-ratios}. Compared with
Theorem~\ref{theo:second} and Corollary~\ref{cor:ratios-particles}, the particle error $\sqrt{(1+\tau+d)/N}$ disappears from the
asymptotic bias, and the initial boundary error is divided by $N$. With a fixed, possibly small, number of particles, the bias can
thus be made arbitrarily small by increasing $k$ and $d$; the remaining error is the statistical error of the time averages. More
precisely, with probability at least $1-\delta$, the conclusions of Theorem~\ref{theo:second} and Corollary~\ref{cor:ratios-particles}
hold for the lagged estimators, with $\varepsilon_{N,d}(\delta)$ replaced by
$$
c\,r\,\varrho\left(\frac{\lambda_{2|1}^{\,k-1}}{N}+\lambda_{2|1}^{\,d-1}+\bar c_{\ell,N}\sqrt{\frac{\alpha_{r,\delta}}{n}}\right).
$$
This follows from Theorem~\ref{theo:lagged}, Proposition~\ref{prop:lagged-concentration} and the union bound over the at most $5r^2$
lagged means involved in the two matrices and in the estimator of $\lambda_1$, as in the proof of Theorem~\ref{theo:second}.

\begin{rmk}[Choice of the positions $k$ and $d$]\label{rmk:choice-kd}
By Theorem~\ref{theo:two-time}~(iii), the boundary bias of the covariances of $\Phi_{0,\ell}(\nu)$ at the positions $k$ and $k+\tau$ is
at most
$$
c\left(\lambda_{2|1}^{\,k-1}\,\varepsilon_0+\lambda_{2|1}^{\,d-1}\right)\with \varepsilon_0:=\Vert\nu-\eta_\infty\Vert_{\rm tv}.
$$
The fluctuations and the cost of the estimators grow with the length $\ell=k+\tau+d$. For a given length, the two terms of the bias are
balanced when
$$
d-k\simeq\frac{\log(1/\varepsilon_0)}{\log(1/\lambda_{2|1})}.
$$
For the genealogical tree estimators started from an arbitrary distribution $\eta_0$, we only have $\varepsilon_0\leq1$, and this gives the
choice $k=d$ of (\ref{eq:canonical-times}). For the lagged estimators, we have $\nu=\pi^N$ and $\varepsilon_0\leq c/N$ by
Theorem~\ref{theo:lagged}~(i), so that
$$
d-k\simeq\frac{\log N}{\log(1/\lambda_{2|1})}.
$$
For a given length $\ell$, the bias is then reduced by a factor $\sqrt N$ with respect to the choice $k=d$. For the model of
Section~\ref{sec:num-finite}, $\lambda_{2|1}=0.834$ and $N=5$ give $d-k\simeq9$, close to the choice $k=10$ and $d=20$ used there.
\end{rmk}

\subsubsection{Estimation of the eigenfunctions}

For $1\leq j\leq r$, we let $\widetilde v_j$ be a generalized eigenvector associated with $\widetilde\Lambda_{j+1|1}$, for the genealogical tree
or the lagged estimates of $(\Ch_\tau,\Ch_0)$. As explained in Section~\ref{sec:stability}, the unknown means $\pi(f_i)$ are replaced by
estimates $\widetilde m_i$. We use the means which center the estimates of $\Ch_0$, that is
$$
\widetilde m_i:=\QQ^N_n(f_{i,[k+\tau]})\andd\widetilde m_i:=\WW^{(\ell,N)}_{n}(f_{i,[k+\tau]})
$$
for the genealogical tree and for the lagged estimators. This yields the estimators
\begin{equation}\label{eq:estimate-ratio-functions}
\begin{array}{l}
\displaystyle\widetilde h^{({\rm gen})}_{j+1|1}:=\sum_{1\leq i\leq r}\widetilde v_j(i)\left(f_i-\QQ^N_n(f_{i,[k+\tau]})\right)\\[1.2em]
\displaystyle\widetilde h^{({\rm lag})}_{j+1|1}:=\sum_{1\leq i\leq r}\widetilde v_j(i)\left(f_i-\WW^{(\ell,N)}_{n}(f_{i,[k+\tau]})\right)
\end{array}
\end{equation}
of the Galerkin approximation $\widehat h_{j+1|1}$ of $h_{j+1|1}$. Only these estimators are computable; the functions $\widetilde h_{j+1|1}$ of
Section~\ref{sec:stability}, with the exact means, only appear in the proofs. Their errors are controlled by the next two propositions.

\begin{prop}[Eigenfunctions of $M_h$, genealogical tree estimators]\label{prop:eigenfunctions-particles}
On the event of Theorem~\ref{theo:second}, the following holds for all the indices $1\leq j\leq r$ such that
$\widehat\Lambda_{j+1|1}$ is a simple generalized eigenvalue with a gap $\gamma_j>0$ (see
Proposition~\ref{prop:stability-eigenvectors}) satisfying $\varepsilon_{N,d}(\delta)\leq\gamma_j/2$:
$$
\sin\angle_\pi\left(\widetilde h^{({\rm gen})}_{j+1|1},\widehat h_{j+1|1}\right)\leq\frac{3\,\varepsilon_{N,d}(\delta)}{\gamma_j}.
$$
In particular, with probability at least $1-\delta$, this bound holds for all such $j$ at the same time.
\end{prop}

\begin{prop}[Eigenfunctions of $M_h$, lagged estimators]\label{prop:lagged-ratio-functions}
Let $N\geq1$, $\tau\geq1$, $k,d\geq1$ and $\ell=k+\tau+d$, and let $1\leq j\leq r$ be such that $\widehat\Lambda_{j+1|1}$ is a simple
generalized eigenvalue with a gap $\gamma_j>0$ satisfying $\varepsilon^{({\rm lag})}_{N,k,d}<\gamma_j/2$. Then, almost surely,
$$
\limsup_{n\rightarrow\infty}\sin\angle_\pi\left(\widetilde h^{({\rm lag})}_{j+1|1},\widehat h_{j+1|1}\right)\leq\frac{3\,\varepsilon^{({\rm lag})}_{N,k,d}}{\gamma_j}.
$$
\end{prop}

The proofs of Propositions~\ref{prop:eigenfunctions-particles} and~\ref{prop:lagged-ratio-functions} are given in
Appendix~\ref{app:eigenfunctions}. Combined with Propositions~\ref{prop:galerkin-eigenfunction} and~\ref{prop:galerkin-higher}, and with
the triangle inequality for the sines of the angles, they bound the angles between the estimated ratios and the eigenfunctions
$h_{j+1|1}$, with the additional Galerkin terms of these propositions. When $\widehat\Lambda_{j+1|1}$ belongs to a cluster of close generalized
eigenvalues, separated from the other ones by a gap, the same arguments give the same bounds for the invariant subspace of the
cluster, as in the Davis--Kahan $\sin\Theta$ theorem \cite{Stewart-Sun-1990}.

\subsection{The higher eigenpairs of $Q$}\label{sub:Qk}

The eigenpairs $(\lambda_{j+1},h_{j+1})=(\lambda_1\lambda_{j+1|1},h_1h_{j+1|1})$ of $Q$, $1\leq j\leq r$, are estimated by combining the estimators
of Sections~\ref{sub:Q1} and~\ref{sub:M}, computed with the same particle system. We keep the notation and the assumptions of
Section~\ref{sub:M}.

The estimators (\ref{eq:estimate-higher}) of $\lambda_{j+1}$ are controlled by Corollary~\ref{cor:ratios-particles}~(ii) and by
Proposition~\ref{prop:lagged-ratios}. In both cases, the error on $\log\lambda_1$ only adds $\varepsilon_{N,d}(\delta)$, resp.\
$\varepsilon^{({\rm lag})}_{N,k,d}$, to the error on $\log\lambda_{j+1|1}$.

When the density $p$ can be evaluated, the excited states $h_{j+1}=h_1\,h_{j+1|1}$ are estimated by
\begin{equation}\label{eq:estimate-higher-functions}
\widetilde h^{({\rm gen})}_{j+1}:=\widetilde h^{({\rm gen})}_1\,\widetilde h^{({\rm gen})}_{j+1|1}
\andd 
\widetilde h^{({\rm lag})}_{j+1}:=\widetilde h^{({\rm lag})}_1\,\widetilde h^{({\rm lag})}_{j+1|1},
\end{equation}
with the estimators of $h_1$ of Section~\ref{sub:Q1} and the estimators (\ref{eq:estimate-ratio-functions}) of the ratios. Their errors
involve the errors (\ref{eq:eps1}) on the ground state.

\begin{prop}[Eigenfunctions of $Q$]\label{prop:higher-functions}
Let $1\leq j\leq r$ be such that $\widehat\Lambda_{j+1|1}$ is a simple generalized eigenvalue with a gap $\gamma_j>0$.
\begin{enumerate}[label=(\roman*)]
\item On the event of Theorem~\ref{theo:second}, if $\varepsilon_{N,d}(\delta)\leq\gamma_j/2$,
$$
\sin\angle_{\mu_G}\left(\widetilde h^{({\rm gen})}_{j+1},~h_1\,\widehat h_{j+1|1}\right)\leq\frac{3\,\varepsilon_{N,d}(\delta)}{\gamma_j}+2\,(r\varrho)^{1/2}\,\varepsilon^{({\rm gen})}_1,
$$
with
$$
\EE((\varepsilon^{({\rm gen})}_1)^2)^{1/2}\leq c\,(N^{-1/2}+\lambda_{2|1}^{\,n-1}).
$$
\item Under the assumptions of Proposition~\ref{prop:lagged-ratio-functions}, almost surely,
$$
\limsup_{n\rightarrow\infty}\sin\angle_{\mu_G}\left(\widetilde h^{({\rm lag})}_{j+1},~h_1\,\widehat h_{j+1|1}\right)\leq\frac{3\,\varepsilon^{({\rm lag})}_{N,k,d}}{\gamma_j}+c\,(r\varrho)^{1/2}\,\frac{\lambda_{2|1}^{\,\ell-1}}{N}.
$$
\end{enumerate}
\end{prop}

The proof of Proposition~\ref{prop:higher-functions} is given in Appendix~\ref{app:higher-functions}.

Combined with Propositions~\ref{prop:galerkin-eigenfunction} and~\ref{prop:galerkin-higher}, Proposition~\ref{prop:higher-functions}
bounds the angles $\angle_{\mu_G}(\widetilde h_{j+1},h_{j+1})$, with the same additional Galerkin terms. The error on the ground state enters
with the factor $(r\varrho)^{1/2}$, since the estimated ratios are only controlled in $\LL_2(\pi)$. With a fixed number of particles, its
asymptotic bias is of order $\lambda_{2|1}^{\,\ell-1}/N$, as for the top eigenvalue.

\section{Numerical illustrations}\label{sec:numerics}

We present four illustrations on toy models.
\begin{itemize}
\item Section~\ref{sec:num-finite} illustrates the error bounds of Sections~\ref{sec:paths}--\ref{sec:particles} on a Gaussian kernel on a finite grid.
The test space is chosen so that the Galerkin method is exact.
We compare the genealogical tree and lagged estimators, whose errors are only boundary and particle errors.
\item Section~\ref{sec:num-dw} considers a double well on a finite grid.
Its slow mode is carried by the tunneling between the two wells.
We show the estimated ground state, first excited state and slow mode $h_{2|1}$, and the influence of the test functions.
\item Section~\ref{sec:num-mcg} illustrates the limitation (L2) of the Monte Carlo Galerkin method of Section~\ref{sec:intro-mc-galerkin} on lattice oscillators.
With the same test functions and budget, we compare the lagged estimators with the Monte Carlo Galerkin method and its guided version.
\item Section~\ref{sec:num-fn} considers two-dimensional double wells whose nodal line is not always given by a symmetry.
We compare the lagged estimators with the fixed-node approximation and with the Monte Carlo Galerkin method.
\end{itemize}

\subsection{A Gaussian kernel on a finite grid}\label{sec:num-finite}

The state space $E$ is made of $20$ equally spaced points $x_1,\ldots,x_{20}$ of $[-1,1]$.
We let $\mu_0$ be the uniform probability measure on $E$, and we set
$$
q_0(x,y)=e^{-x^2/2}\left(e^{-(x-y)^2/0.02}+10^{-2}\right)e^{-y^2/2}.
$$
This is a Gaussian kernel with a Gaussian confinement.
The constant $10^{-2}$ is added in order to satisfy (\ref{eq:H}).
We also set
$$
G(x):=\mu_0\left(q_0(x,\cdot)\right),\qquad \mu:=G\,\mu_0
\andd
M(x,dy):=\frac{q_0(x,y)}{G(x)}\,\mu_0(dy).
$$
The transition $M$ is reversible with respect to $\mu$, and we have
$$
q_s(x,y)=\frac{q_0(x,y)}{(G(x)G(y))^{1/2}},\qquad q_\star\simeq128\andd g_\star\simeq3.35.
$$
Assumption (\ref{eq:Hplus}) holds since $q_0$ is the sum of two positive semi-definite kernels.
We also have
$$
\lambda_{2|1}=0.834,\qquad\lambda_{3|1}=0.737,\qquad\lambda_{4|1}=0.629\andd\lambda_{5|1}=0.552.
$$
We use the lag $\tau=2$ and the indicator functions of $x_1,\ldots,x_{19}$.
Their centered versions span the whole space of centered functions.
Thus the Galerkin method is exact (Propositions~\ref{prop:galerkin} and~\ref{prop:galerkin-higher}),
and all the errors below are particle and boundary errors.
The density $p(x,y)=q_0(x,y)/(G(x)G(y))$ is known, and the eigenfunctions are estimated by (\ref{eq:estimate-higher-functions}).
All the particle models use the maximal coupling selection (\ref{eq:MC}).

\begin{figure}[!htbp]
\centering
\includegraphics[width=\textwidth]{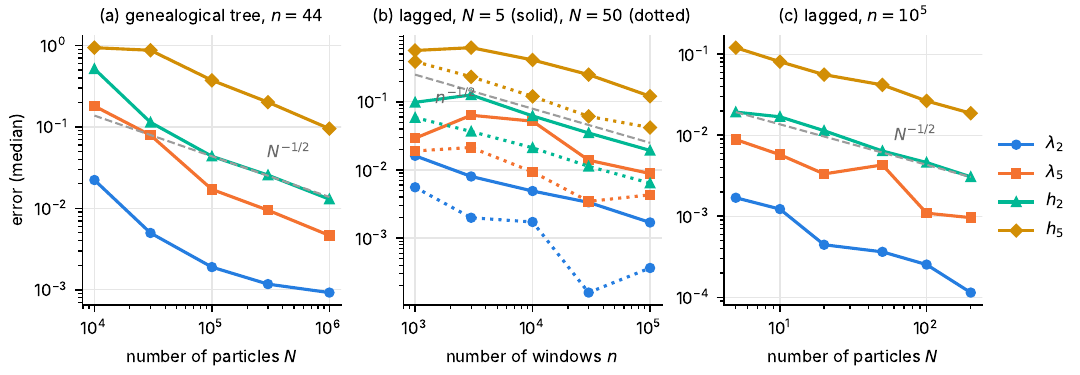}
\caption{Model of Section~\ref{sec:num-finite}, $\tau=2$, $d=20$, maximal coupling selection: median relative errors
on $\lambda_2$ and $\lambda_5$, and median errors $\Vert\widetilde h_j-h_j\Vert_{2,\mu_G}$ on $h_2$ and $h_5$, with the sign of $\widetilde h_j$ chosen to minimize this error.
(a) Genealogical tree estimators with $k=22$ and $n=44$, as functions of $N$, medians over the runs, among $20$, for which
$\widetilde\Ch_0$ is invertible. (b) Lagged estimators with $k=10$, as functions of the number of windows $n$, for $N=5$ (solid lines) and $N=50$
(dotted lines), medians over $8$ runs. (c) Lagged estimators with $k=10$ and $n=10^5$, as functions of $N$, medians over $8$ runs. The dashed
lines have slope $-1/2$.}
\label{fig:errors}
\end{figure}

Figure~\ref{fig:errors} shows the errors of the genealogical tree estimators as functions of $N$, with
$$
d=20,\qquad k=\tau+d=22\andd n=2(\tau+d)=44.
$$
The times (\ref{eq:canonical-times}) give the same bound on the boundary bias with $n=42$.
The figure also shows the errors of the lagged estimators, with $k=10$ and $d=20$, as functions of $N$ and of the length $n$ of the run.

The genealogical tree estimators require the estimated covariance matrix of lag $0$ to be invertible.
This requires all the points to be visited.
Once $N$ is large enough, their errors decrease approximately like $N^{-1/2}$, as predicted by Theorem~\ref{theo:second}.
For the lagged estimators and $n\leq10^5$, the statistical error dominates the asymptotic bias of Proposition~\ref{prop:lagged-ratios}.
Their errors decrease approximately like $(nN)^{-1/2}$, that is like the inverse square root of the number of simulated particle moves.
This is much better than the bound of Theorem~\ref{theo:lagged-fluct}.
With $N=5$ particles and $n=10^5$, that is $5\times10^5$ particle moves, the lagged estimators estimate $\lambda_2$ with a relative error of $1.7\times10^{-3}$.
The genealogical tree estimators reach the same error with $N=10^5$ particles over $44$ time steps, that is $4.4\times10^6$ particle moves.
The lagged estimators also give much smaller errors on the eigenfunctions.

In this example, the error bounds of Sections~\ref{sec:galerkin} and~\ref{sec:particles} are only qualitative.
The invariant measure $\pi$ puts the mass $1.6\times10^{-4}$ on $x_1$ and $x_{20}$, so that $\varrho=\Vert\Ch_0^{-1}\Vert=1.2\times10^5$.
Thus the condition $\kappa_0<\varrho^{-1}$ of Section~\ref{sec:stability} fails, while the errors on the eigenvalues are of order $10^{-3}$.
The estimators do not depend on the basis of the test space, while $\varrho$ does.
Thus the bounds can be applied in the basis which minimizes $\varrho$.
For instance, removing the indicator function of $x_{10}$ instead of the one of $x_{20}$ gives $\varrho=6.2\times10^3$.
The Python code used for Figure~\ref{fig:errors} is provided as supplementary material.

\subsection{A double well on a finite grid}\label{sec:num-dw}

We use the construction of Section~\ref{sec:num-finite} with a double well potential.
The state space $E$ is made of $40$ equally spaced points of $[-1.6,1.6]$, and $\mu_0$ is the uniform probability measure on $E$.
We set
$$
q_0(x,y)=e^{-V(x)/2}\left(e^{-(x-y)^2/0.02}+10^{-2}\right)e^{-V(y)/2}\with  V(x)=2\,(x^2-1)^2.
$$
The functions $G$, $\mu$ and $M$ are defined from $q_0$ as in Section~\ref{sec:num-finite}.
Assumptions (\ref{eq:H}) and (\ref{eq:Hplus}) hold, with $q_\star\simeq207$ and $g_\star\simeq63$.
The ground state $h_1$ is concentrated in the two wells.
The second eigenvalue is given by the tunneling between them, and we have $\lambda_{2|1}=0.955$.
The next eigenvalues correspond to the vibrations inside the wells, and they are much smaller:
$$
\lambda_{3|1}\simeq\lambda_{4|1}\simeq0.652\andd\lambda_{5|1}=0.464.
$$
Since $\mu_G=\mu_0$ and $k_G=q_0$, the ground state is estimated by (\ref{eq:h1-eta-infty}).
The first excited state is estimated by (\ref{eq:estimate-higher-functions}).

\begin{figure}[!htbp]
\centering
\includegraphics[width=\textwidth]{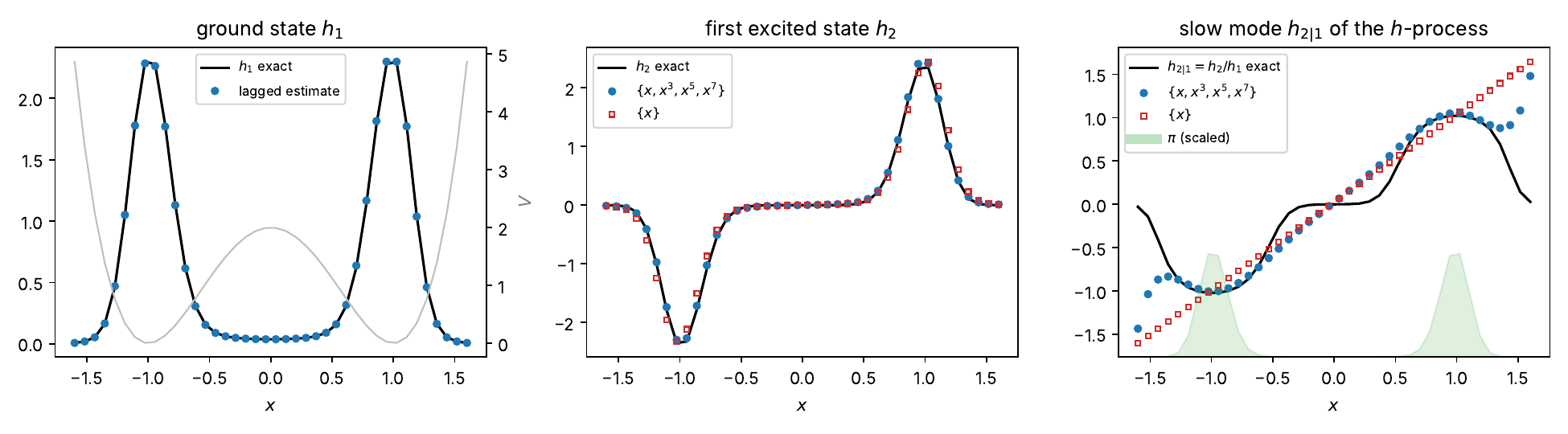}
\caption{Double well of Section~\ref{sec:num-dw}, lagged estimators with $N=20$, $\tau=5$ and $10^6$ particle moves, one run.
Left: potential $V$ (grey), exact ground state $h_1$ and its estimate. Center: exact first excited state $h_2$ and its
estimates with two sets of test functions. Right: exact slow mode $h_{2|1}=h_2/h_1$, its estimates, and the invariant measure
$\pi$ of the $h$-process (shaded). The functions are normalized in $\LL_2(\mu_G)$, and $h_{2|1}$ in $\LL_2(\pi)$.}
\label{fig:dw}
\end{figure}

We use the lagged estimators with the maximal coupling selection (\ref{eq:MC}) and the parameters
$$
N=20,\qquad \tau=5,\qquad d=\lceil3/(1-\lambda_{2|1})\rceil=66\andd k=33.
$$
We use $n=5\times10^4$ windows, that is $10^6$ particle moves, and the two sets of test functions $\{x\}$ and $\{x,x^3,x^5,x^7\}$.

With the four odd monomials, we obtain the following medians over $8$ runs.
The relative errors on $\lambda_1$ and $\lambda_2$ are $1.9\times10^{-4}$ and $7.4\times10^{-4}$.
The errors $\Vert\widetilde h_j-h_j\Vert_{2,\mu_G}$ on $h_1$ and $h_2$ are $0.012$ and $0.023$, and we have $\sin\angle_\pi(\widetilde h_{2|1},h_{2|1})=0.021$.
With the single test function $x$, the errors on $h_2$ and on $h_{2|1}$ are of order $0.12$.
They do not decrease with the length of the run, since they are given by the Galerkin error.
Indeed, the distance $\sin\theta_{\mathcal T}$ from $h_{2|1}$ to the test space is $0.119$ for $\{x\}$, and $0.015$ for $\{x,x^3,x^5,x^7\}$
(Proposition~\ref{prop:galerkin-eigenfunction}).

Figure~\ref{fig:dw} shows the estimates obtained with one run.
As the sign function, the slow mode $h_{2|1}$ is close to $-1$ and $+1$ in the two wells.
It is only approximated in $\LL_2(\pi)$, that is where the invariant measure $\pi$ of the $h$-process puts its mass.
Outside the wells, the estimated ratios differ from $h_{2|1}$, but these regions have a negligible weight.
The estimates of $h_2=h_1\,h_{2|1}$ are accurate on the whole grid.

\subsection{Comparison with the Monte Carlo Galerkin method}\label{sec:num-mcg}

We now illustrate the limitation (L2) of the Monte Carlo Galerkin method of Section~\ref{sec:intro-mc-galerkin}.
We use lattice versions of the harmonic and quartic oscillators.
The state space $E$ is made of the $41$ points $x_i=ih$, with $|i|\leq20$.
We take $h=0.3$ for $V(x)=x^2/2$, and $h=0.15$ for $V(x)=x^2/2+x^4$.
The transition $M$ is the lazy random walk on the grid, with the probabilities $1/4,1/2,1/4$, conditioned to stay in $E$.
We set
$$
G(x):=\widehat G(x)\,e^{-\Delta t\,V(x)}\with \Delta t=h^2/2.
$$
Here $\widehat G(x)$ is the probability that the unconstrained lazy walk stays in $E$.
It is $3/4$ at the two ends of the grid and $1$ elsewhere.
The transition $M$ is reversible with respect to the measure $\mu:=\widehat G$ times the counting measure.
Since $M$ is lazy, $Q_s=G^{1/2}MG^{1/2}$ is a nonnegative operator on $\LL_2(\mu)$.
Its kernel is tridiagonal, so that (\ref{eq:H}) does not hold.
However, (\ref{eq:H}) holds for the iterate $Q_s^{40}$ (Section~\ref{sec:intro-relax}).
The reference values are computed by diagonalizing $Q_s$.

\begin{figure}[!htbp]
\centering
\includegraphics[width=0.85\textwidth]{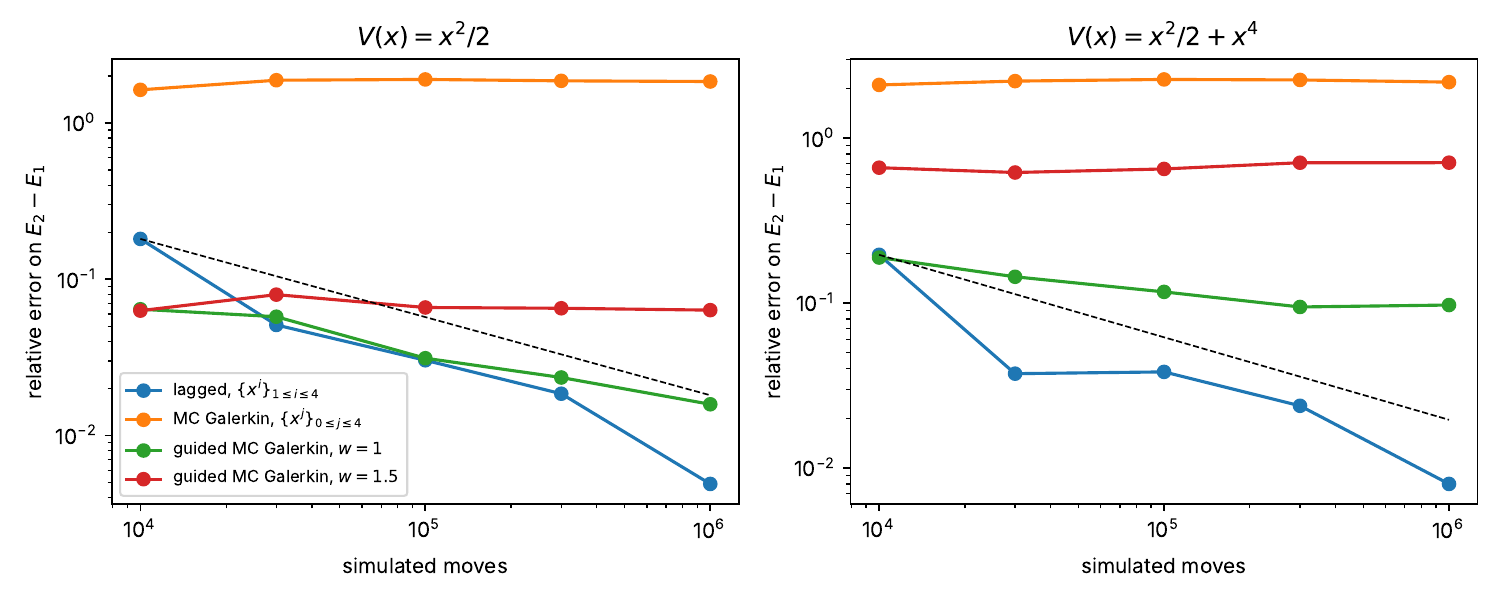}
\caption{Lattice oscillators of Section~\ref{sec:num-mcg}, $\tau=10$: relative error on the excitation energy $E_2-E_1$ as a function of the
number of simulated moves, medians over $8$ runs. The dashed lines have slope $-1/2$.}
\label{fig:mcg}
\end{figure}

Both methods use the lag $\tau=10$, the same polynomial test functions and the same budget of $10^6$ simulated moves.
The lagged estimators use the test functions $f_i(x)=x^i$, with $1\leq i\leq4$, and the parameters
$$
N=20,\qquad d=\lceil3/(1-\lambda_{2|1})\rceil\andd k=\lfloor d/2\rfloor.
$$
The Monte Carlo Galerkin method uses $20$ stationary chains with transition $M$ and the basis $\{x^j\}_{0\leq j\leq4}$.
This basis also has to approximate $\psi_1$.
The {\em guided Monte Carlo Galerkin method} is the same method with the basis
$$
\{\psi_T\,x^j\}_{0\leq j\leq4}\with\psi_T(x)=e^{-x^2/(2w^2)}.
$$
The function $\psi_T$ is a guiding (or trial) function.
Its products with simple functions are the basis functions of the correlation function Monte Carlo method of Ceperley and Bernu
\cite{Bernu-Ceperley-Lester-1990,Ceperley-Bernu-1988}.
However, this method samples them with a diffusion guided by $\psi_T$, and not with the chain with transition $M$.
Both Monte Carlo Galerkin methods use the same $20$ independent stationary chains, without any interaction.
The matrix elements are the weighted time averages of Section~\ref{sec:intro-mc-galerkin}, with the weights $G(X_0)^{1/2}Z_\tau(X)\,G(X_\tau)^{1/2}$.
The guiding function only enters through the basis.
For $w=1$, $\psi_T$ is the ground state of the continuous harmonic oscillator.
The estimators do not depend on the scaling of the test functions.
Thus these functions need not belong to $B_1(E)$.

\begin{table}[!htbp]
\centering
\small
\begin{tabular}{llcccc}
\toprule
model & method & $\lambda_1$ & $E_2-E_1$ & $E_3-E_1$ & $h_{2|1}$\\
\midrule
$V(x)=x^2/2$ & lagged, $\{x^i\}_{1\leq i\leq4}$ & $2.1\times10^{-4}$ & $4.9\times10^{-3}$ & $7.3\times10^{-3}$ & $0.018$\\
 & MC Galerkin, $\{x^j\}_{0\leq j\leq4}$ & $1.4\times10^{-2}$ & $1.8$ & $1.6$ & $0.15$\\
 & guided MC Galerkin, $w=1$ & $2.6\times10^{-4}$ & $1.6\times10^{-2}$ & $3.2\times10^{-3}$ & $0.018$\\
 & guided MC Galerkin, $w=1.5$ & $2.2\times10^{-4}$ & $6.3\times10^{-2}$ & $7.6\times10^{-2}$ & $0.53$\\
\midrule
$V(x)=x^2/2+x^4$ & lagged, $\{x^i\}_{1\leq i\leq4}$ & $4.8\times10^{-5}$ & $8.0\times10^{-3}$ & $1.1\times10^{-2}$ & $0.016$\\
 & MC Galerkin, $\{x^j\}_{0\leq j\leq4}$ & $3.3\times10^{-3}$ & $2.2$ & $2.0$ & $0.32$\\
 & guided MC Galerkin, $w=1$ & $8.1\times10^{-5}$ & $9.7\times10^{-2}$ & $0.18$ & $0.16$\\
 & guided MC Galerkin, $w=1.5$ & $4.7\times10^{-4}$ & $0.71$ & $0.83$ & $0.46$\\
\bottomrule
\end{tabular}
\caption{Lattice oscillators of Section~\ref{sec:num-mcg}, $10^6$ simulated moves, $\tau=10$: relative errors on $\lambda_1$ and on the
excitation energies $E_k-E_1=-\log\lambda_{k|1}/\Delta t$, and errors $\sin\angle_\pi(\widetilde h_{2|1},h_{2|1})$ on the ratio $h_{2|1}$, medians over $8$ runs.}
\label{tab:mcg}
\end{table}

Table~\ref{tab:mcg} and Figure~\ref{fig:mcg} show that the Monte Carlo Galerkin method fails with the same polynomials.
Polynomials of degree four do not approximate the ground state $\psi_1$.
The Rayleigh--Ritz vectors of the excited states are orthogonal to the estimated ground state, and they inherit this error.
This is a Galerkin bias, which does not decrease with the budget.
Our estimators only require the test functions to approximate the ratios $h_{k|1}$.
These ratios are close to Hermite polynomials for the harmonic oscillator, and they are smooth functions for the quartic one.
The errors of our estimators decrease approximately at the Monte Carlo rate.

A guided basis removes the problem only when $\psi_T$ is close to $\psi_1$.
With the exact ground state of the continuous harmonic oscillator, both methods have comparable errors.
For the quartic oscillator, the error on $E_2-E_1$ is of order $0.1$ with the best Gaussian guiding function.
It reaches $0.7$ with a guiding function which is too wide.
In our approach, a guiding function $\psi_T$ only enters through the importance sampling transformation of the pair $(G,M)$.
This transformation leaves the $h$-process unchanged, and hence the targets $\Ch_\tau$, $\lambda_{k|1}$ and $h_{k|1}$.
It only modifies the variance of the particle estimators.

These examples are chosen to illustrate (L2).
For instance, consider the lazy random walk on $\{1,\ldots,10\}$ killed at the boundary.
We simulate it with the conditioned moves and the potential $\widehat G$ above, with the complete set of indicator test functions.
In this situation, the Galerkin method is exact and the weights $Z_\tau(X)$ do not degenerate.
We then observed that the Monte Carlo Galerkin method is as accurate as the lagged estimators for the same budget.
The boundary bias and the particle interactions are the price paid by our approach.
It only pays off when one of the limitations (L1)--(L4) is active.

\subsection{Comparison with the fixed-node approximation}\label{sec:num-fn}

In diffusion Monte Carlo, excited states are often computed with the fixed-node approximation
\cite{Foulkes-Hood-Needs-1999,Reynolds-Ceperley-Alder-Lester-1982}.
The walkers are constrained to stay in the nodal pockets of a trial function $\psi_T$.
The method is exact when the nodes of $\psi_T$ are those of the targeted eigenfunction.
On a finite state space, we use its lattice version \cite{tenHaaf-et-al-1995}.
It is written for the trial function $\psi_T$ and the symmetric matrix of $Q_s$ defined by
$$
A(z,z'):=\mu(z)^{1/2}q_s(z,z')\mu(z')^{1/2}.
$$
The moves between points $z,z'$ with $\psi_T(z)\psi_T(z')<0$ are replaced by the diagonal terms
$$
A^{\rm FN}(z,z):=A(z,z)-\sum_{z'\,:\,\psi_T(z)\psi_T(z')<0}A(z,z')\,\frac{|\psi_T(z')|}{|\psi_T(z)|}.
$$
The matrix $A^{\rm FN}$ is block diagonal on the nodal pockets of $\psi_T$.
One checks that
$$
A^{\rm FN}\leq A\andd A^{\rm FN}\psi_T=A\psi_T,
$$
where the inequality holds in the sense of quadratic forms.
Assume that $\psi_T$ is the eigenvector of $A$ associated with $\lambda_2$.
Then, by the Perron--Frobenius theorem in each pocket, the largest eigenvalue of $A^{\rm FN}$ is $\lambda_2$.
The fixed-node estimate $\lambda_2^{\rm FN}$ of $\lambda_2$ is the largest eigenvalue of $A^{\rm FN}$.
This is the growth rate of the corresponding diffusion Monte Carlo population.
In the following, $\lambda_2^{\rm FN}$ is computed exactly, that is without statistical error, which favours the fixed-node method.

In dimension one, the nodal set of $h_2$ is a point, which is often given by a symmetry.
In this case, the fixed-node approximation with the exact node is exact in continuous space.
We thus consider a two-dimensional double well, whose nodal line is not given by a symmetry.
The state space $E$ is the grid of $32\times24$ equally spaced points $z=(x,y)$ of $[-1.8,1.8]\times[-1.4,1.4]$.
We let $\mu_0$ be the uniform probability measure on $E$, and we set
$$
q_0(z,z')=e^{-\Delta t\,V(z)/2}\,e^{-|z-z'|^2/(2\Delta t)}\,e^{-\Delta t\,V(z')/2}
\with
V(x,y)=3\,(x^2-1)^2+\frac92\,y^2+g\,x\,y^2+c\,x\,y
$$
and $\Delta t=0.1$.
The functions $G$, $\mu$ and $M$ are defined from $q_0$ as in Section~\ref{sec:num-finite}.
Unlike in Sections~\ref{sec:num-finite} and~\ref{sec:num-dw}, the kernel is local, without additive constant.
This reduces the lattice effects of the fixed-node approximation.
Assumption (\ref{eq:H}) holds with a very large constant $q_\star$.
Assumption (\ref{eq:Hplus}) holds since the Gaussian kernel is positive semi-definite.

\begin{figure}[!htbp]
\centering
\includegraphics[width=\textwidth]{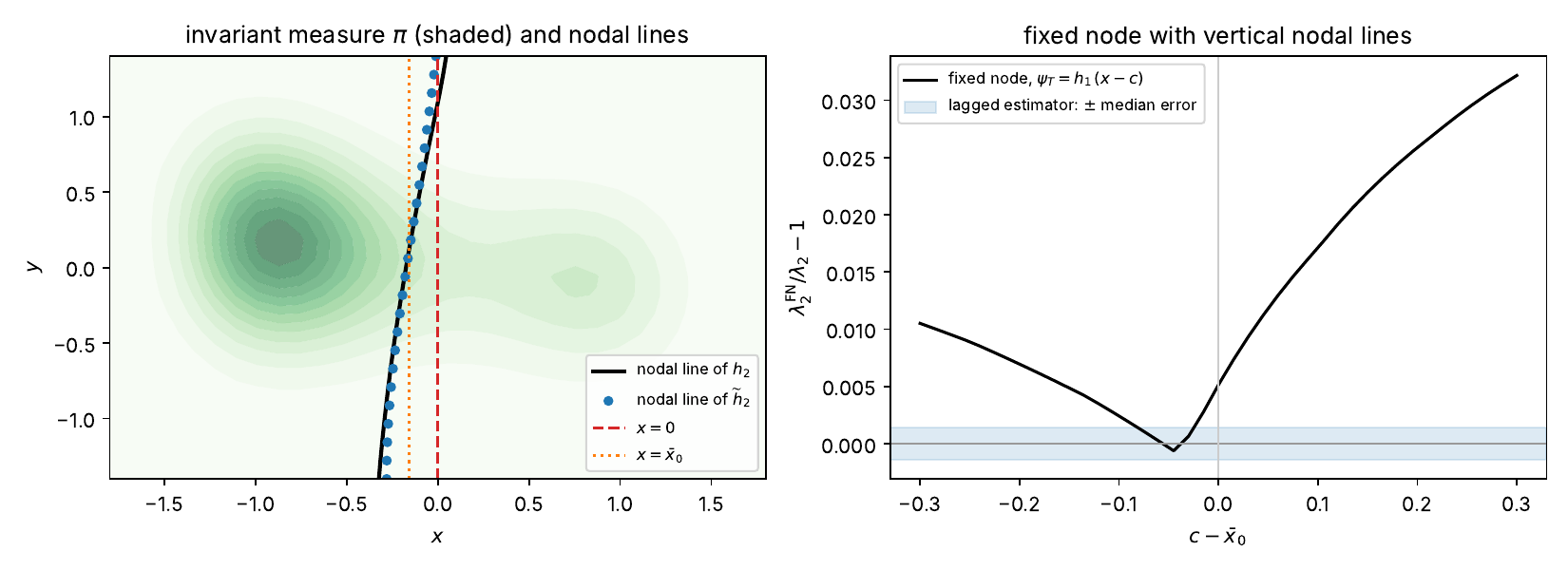}
\caption{Coupled two-dimensional double well of Section~\ref{sec:num-fn}. Left: invariant measure $\pi$ of the $h$-process
(shaded), nodal line of $h_2$, nodal line of the estimate $\widetilde h_2$ given by the lagged estimators with the $13$ test functions
(one run), and the vertical lines $\{x=0\}$ and $\{x=\bar x_0\}$. Right: relative error $\lambda_2^{\rm FN}/\lambda_2-1$ of the lattice
fixed-node approximation with the trial function $\psi_T=h_1\,(x-c)$, as a function of $c-\bar x_0$, computed without statistical
error, and median error of the lagged estimators with $N=20$, $\tau=5$ and $10^6$ particle moves (shaded band).}
\label{fig:fn}
\end{figure}

We consider two models.
\begin{itemize}
\item The uncoupled model $g=c=0$, for which $\lambda_{2|1}=0.945$ and $\lambda_{3|1}=0.739$.
The nodal line of $h_2$ is $\{x=0\}$.
\item The coupled model $g=1$ and $c=1.5$, for which $\lambda_{2|1}=0.943$ and $\lambda_{3|1}=0.756$.
The left well carries $74\%$ of the mass of $\pi$.
The nodal line of $h_2$ is tilted and curved (Figure~\ref{fig:fn}).
On the support of $\pi$, its abscissa ranges from $-0.28$ to $-0.01$.
Its mean with respect to the marginal of $\pi$ in $y$ is $\bar x_0=-0.16$.
\end{itemize}

The fixed-node approximation is used with the trial functions $\psi_T=h_1\,x$ and $\psi_T=h_1\,(x-\bar x_0)$.
Both are built with the exact ground state.
The nodal line of the first one is $\{x=0\}$.
The nodal line of the second one is the vertical line at the mean position of the exact one.
The lagged estimators use the parameters of Section~\ref{sec:num-dw}, that is
$$
N=20,\qquad\tau=5,\qquad d=\lceil3/(1-\lambda_{2|1})\rceil\andd k=\lfloor d/2\rfloor,
$$
with $10^6$ particle moves.
We use two sets of test functions:
the functions $\{x,x^3,x^5,x^7\}$, which do not depend on $y$, and the $13$ test functions
$$
\{x^iy^j\}_{1\leq i+j\leq3}\cup\{x^5,x^7\}.
$$
For the coupled model, the distances $\sin\theta_{\mathcal T}$ from $h_{2|1}$ to these test spaces are $0.13$ and $0.022$.
The results are summarized in Table~\ref{tab:fn}.

\begin{table}[!htbp]
\centering
\small
\begin{tabular}{lccc}
\toprule
 & uncoupled & coupled & coupled\\
method & $\lambda_2$ & $\lambda_2$ & $\lambda_3$\\
\midrule
FN, $\psi_T=h_1\,x$, resp.\ $h_1\,y$ & $7.4\times10^{-5}$ & $2.3\times10^{-2}$ & $8.2\times10^{-2}$\\
FN, $\psi_T=h_1\,(x-\bar x_0)$, resp.\ $h_1\,(y-\bar y_0)$ & $7.4\times10^{-5}$ & $5.1\times10^{-3}$ & $4.7\times10^{-2}$\\
lagged, $\{x,x^3,x^5,x^7\}$ & $1.3\times10^{-3}$ & $1.9\times10^{-3}$ & $0.25$\\
lagged, $13$ monomials & $1.4\times10^{-3}$ & $1.4\times10^{-3}$ & $3.8\times10^{-3}$\\
MC Galerkin, $13$ monomials and $\one$ & $1.2\times10^{-2}$ & $1.1\times10^{-2}$ & $3.0\times10^{-2}$\\
FN, $\psi_T=\widetilde h_2$, resp.\ $\widetilde h_3$ (lagged) & $1.2\times10^{-3}$ & $4.1\times10^{-4}$ & $3.0\times10^{-3}$\\
\midrule
nodal lines of $\widetilde h_2$, resp.\ $\widetilde h_3$ & $0.012$ & $0.014$ & $0.056$\\
\bottomrule
\end{tabular}
\caption{Two-dimensional double wells of Section~\ref{sec:num-fn}: relative errors on $\lambda_2$ and, for the coupled model, on
$\lambda_3$. FN: lattice fixed-node approximation, computed without statistical error, with the trial function $\psi_T$; its nodal line
is $\{x=0\}$, resp.\ $\{y=0\}$, in the first line, and the straight line at the mean position of the exact one in the second line.
In the sixth line, $\psi_T$ is the estimate of $h_2$, resp.\ $h_3$, given by the lagged estimators with the $13$ monomials
$\{x^iy^j\}_{1\leq i+j\leq3}\cup\{x^5,x^7\}$. The lagged estimators use $N=20$, $\tau=5$ and $10^6$ particle moves, the Monte Carlo
Galerkin method uses $20$ stationary chains with transition $M$, $\tau=5$ and $10^6$ moves, and the values involving them are medians
over $8$ runs. Last line: mean distance between the estimated and exact nodal lines, measured along the $x$-axis for $h_2$ and along
the $y$-axis for $h_3$, and averaged with respect to the corresponding marginal of $\pi$.}
\label{tab:fn}
\end{table}

For the uncoupled model, the nodal line is given by the symmetry.
The fixed-node estimate with this nodal line has the relative error $7.4\times10^{-5}$, which is only due to the lattice.
The lagged estimators have the error $1.3\times10^{-3}$.

For the coupled model, the nodal line is not known a priori.
With the nodal line $\{x=0\}$, the fixed-node error is $2.3\times10^{-2}$.
With the vertical line at the mean position of the exact nodal line, it is still $5.1\times10^{-3}$.
The lagged estimators do not use any information on the nodes.
Their error is $1.4\times10^{-3}$ with the $13$ test functions, and $1.9\times10^{-3}$ with the test functions which do not depend on $y$.
As shown in Figure~\ref{fig:fn}, the fixed-node error changes sign when the vertical nodal line is moved.
Thus $\lambda_2^{\rm FN}$ is not a bound on $\lambda_2$, in agreement with the discussion of \cite{Foulkes-Hood-Needs-1999} for excited states.
In addition, the position of the nodal line cannot be tuned without knowing $\lambda_2$.
The two approaches can also be combined.
The trial function $\psi_T=\widetilde h_2$ given by the lagged estimators has a nodal line within $0.014$ of the exact one on average.
With this trial function, the fixed-node error is $4.1\times10^{-4}$ for the coupled model.

The fixed-node approximation is more sensitive to the nodes for the higher excited states.
For the coupled model, the third eigenfunction $h_3$, with $\lambda_{3|1}=0.756$, corresponds to a vibration in the direction $y$ inside the wells.
Its nodal line is tilted by the coupling $c\,x\,y$.
On the support of $\pi$, its ordinate ranges from $-1.40$ to $0.39$.
Its mean with respect to the marginal of $\pi$ in $x$ is $\bar y_0=0.064$.
With the trial function $\psi_T=h_1\,y$, whose nodal line is $\{y=0\}$, the fixed-node error on $\lambda_3$ is $8.2\times10^{-2}$.
With the horizontal line $\{y=\bar y_0\}$, it is still $4.7\times10^{-2}$.
For excited states, the nodal pockets are not equivalent, and the fixed-node estimate is the largest eigenvalue of $A^{\rm FN}$ over the pockets.
The lagged estimators with the $13$ test functions, which contain the dependence on $y$, estimate $\lambda_3$ with the error $3.8\times10^{-3}$.
The fixed-node approximation with the trial function $\widetilde h_3$ given by the lagged estimators has the error $3.0\times10^{-3}$.
With the test functions $\{x,x^3,x^5,x^7\}$, which do not depend on $y$, the error on $\lambda_3$ is $0.25$.
This is a Galerkin error.
It shows that the test functions have to resolve the targeted excited states.

For comparison, we also use the Monte Carlo Galerkin method of Sections~\ref{sec:intro-mc-galerkin} and~\ref{sec:num-mcg}.
We use the same $13$ test functions together with the constant function $\one$, and the lag $\tau=5$.
The budget is the same, that is $10^6$ moves of $20$ stationary chains with transition $M$.
For the uncoupled and the coupled models, the errors on $\lambda_2$ are $1.2\times10^{-2}$ and $1.1\times10^{-2}$.
The error on $\lambda_3$ is $3.0\times10^{-2}$, that is about eight times the error of the lagged estimators.
The same polynomials also have to approximate the ground state $\psi_1$.
This is the limitation (L2) of Section~\ref{sec:intro-mc-galerkin}.
These toy models only illustrate the role of the nodes.
In realistic applications of the fixed-node approximation, the nodal surfaces are high-dimensional and their errors are not controlled.

\appendix
\addcontentsline{toc}{section}{Appendix}
\addtocontents{toc}{\protect\setcounter{tocdepth}{-1}}

\section{List of notation\label{p-notation}}

{\small
\renewcommand{\arraystretch}{1.15}
\begin{center}
\begin{tabular}{@{}>{$}l<{$}p{0.62\textwidth}l@{}}
\toprule
\mbox{\rm Symbol}&Meaning&Defined in\\
\midrule
\multicolumn{3}{@{}l}{\em Model and spectrum}\\
G,~M,~p,~\mu&potential, Markov transition, its density, its reversible measure&\S\ref{sec:intro-setup}\\
Q,~Q_s,~q_s&Feynman--Kac operator $GM$, symmetrized form, its kernel&\S\ref{sec:intro-setup}\\
q_\star,~g_\star,~h_\star&constants of (\ref{eq:H}), $\sup G/\inf G$, bound on $\sup h_1/\inf h_1$&(\ref{eq:H}), (\ref{eq:gstar}), (\ref{eq:hstar})\\
\lambda_k,~h_k,~\psi_k&eigenvalues, eigenfunctions of $Q$ in $\LL_2(\mu_G)$ and of $Q_s$ in $\LL_2(\mu)$&\S\ref{sec:intro-setup}\\
\lambda_{k|1},~h_{k|1}&eigenvalues $\lambda_k/\lambda_1$ and eigenfunctions $h_k/h_1$ of $M_h$&\S\ref{sec:hprocess}\\
M_h,~\pi&transition of the $h$-process and its invariant measure&\S\ref{sec:hprocess}\\
\Ch_\tau&covariances of the $h$-process, and the matrix $(\Ch_\tau(i,j))$&(\ref{eq:Ch-def})\\
\midrule
\multicolumn{3}{@{}l}{\em Galerkin estimators}\\
f_i,~\mathcal T&test functions and test space&\S\ref{sec:test-spaces}\\
\widehat\Lambda_{j+1|1},~\widehat h_{j+1|1}&Galerkin eigenvalues and eigenfunctions&(\ref{generalized-eigenvales})\\
\theta_{\mathcal T},~\theta_{{\mathcal T},k}&angles between the eigenfunctions and the test space&\S\ref{sec:galerkin-errors}\\
\varrho,~\gamma_j&$\Vert\Ch_0^{-1}\Vert$, gap of the generalized eigenvalue $\widehat\Lambda_{j+1|1}$&\S\ref{sec:stability}\\
\midrule
\multicolumn{3}{@{}l}{\em Feynman--Kac models}\\
\phi,~\eta_n,~\eta_\infty&Feynman--Kac flow, its marginals and its fixed point&\S\ref{sec:FK-review}, (\ref{def-eta-infty})\\
\QQ_n,~\Phi_{0,n}(\nu)&path measures, with initial distribution $\eta_0$ or $\nu$&\S\ref{sec:FK-review}\\
f_{[k]}&function $\bfx_n\mapsto f(x_k)$ on path space&\S\ref{sec:FK-review}\\
C^{(n)}_{k,l}&covariances $\Cov_{\QQ_n}(f_{[k]},g_{[l]})$&(\ref{refCnpij})\\
\midrule
\multicolumn{3}{@{}l}{\em Particle models}\\
\xi_n,~\eta^N_n,~m(x)&particles, their occupation measure, empirical measures&\S\ref{sec:notation-general}, \S\ref{sec:mckean}\\
\QQ^N_n,~C^{(N,n)}_{k,l}&genealogical tree measure and covariance estimators&\S\ref{sec:genealogical}\\
\WW^{(\ell,N)}_{n},~L^{(N,n)}_{k,l}&lagged measures and covariance estimators&\S\ref{sec:lagged}\\
\pi^N&marginal of the invariant measure of the particle model&Thm.~\ref{theo:lagged}\\
c_{\ell,N},~\bar c_{\ell,N}&constants of the fluctuations of the lagged estimators&(\ref{eq:cNL}), (\ref{eq:cNL-exp})\\
\midrule
\multicolumn{3}{@{}l}{\em Particle spectral estimates}\\
\widetilde\lambda^{({\rm gen})}_1,~\widetilde\lambda^{({\rm lag})}_1&genealogical tree and lagged estimates of $\lambda_1$&(\ref{eq:estimateLambda1})\\
\widetilde h^{({\rm gen})}_1,~\widetilde h^{({\rm lag})}_1&genealogical tree and lagged estimates of $h_1$, errors $\varepsilon^{({\rm gen})}_1$, $\varepsilon^{({\rm lag})}_1$&\S\ref{sub:Q1}\\
\widetilde\lambda^{({\rm gen})}_{j+1|1},~\widetilde\lambda^{({\rm lag})}_{j+1|1}&estimates of $\lambda_{j+1|1}$&(\ref{eq:estimate-ratios})\\
\widetilde h^{({\rm gen})}_{j+1|1},~\widetilde h^{({\rm lag})}_{j+1|1}&estimates of $h_{j+1|1}$&(\ref{eq:estimate-ratio-functions})\\
\widetilde\lambda^{({\rm gen})}_{j+1},~\widetilde h^{({\rm gen})}_{j+1}&estimates of $\lambda_{j+1}$ and $h_{j+1}$, and similarly with $({\rm lag})$&(\ref{eq:estimate-higher}), (\ref{eq:estimate-higher-functions})\\
\varepsilon_{N,d}(\delta),~\varepsilon^{({\rm lag})}_{N,k,d}&precisions of the genealogical tree and lagged estimators&(\ref{eq:precision-delta}), (\ref{eq:precision-lag})\\
\bottomrule
\end{tabular}
\end{center}
}

The constants $c,c_p$ only depend on the model, and they may change from line to line.

\section{Proofs}\label{app:proofs}

\subsection{Proof of Proposition~\ref{prop:mixing}}\label{app:mixing}
By stationarity and the Markov property, we have
$$
\EE_\pi\left(f(X^h_0)\,g(X^h_\tau)\right)=\pi\left(f\,M_h^\tau(g)\right).
$$
By (\ref{eq:spectral-Ph}) and Proposition~\ref{prop:hprocess}~(iii), this implies that
$$
\Ch_{\tau}(f,g)=\pi\left(\overline f\,M_h^\tau(g)\right)
=\sum_{k\geq2}\lambda_{k|1}^\tau~\pi(h_{k|1}f)~\pi(h_{k|1}g).
$$
By (\ref{eq:spectral-Ph}), we have $\pi(h_{k|1}f)=\langle h_1f,h_k\rangle_{\mu_G}$.
This yields the spectral representation of the proposition.
To prove the estimate, for $k\geq2$ we set
$$
a_k:=\langle \psi_1f,\psi_k\rangle_\mu\andd b_k:=\langle \psi_1g,\psi_k\rangle_\mu.
$$
By Theorem~\ref{theo:ground}~(ii) and the definition of $\lambda_{2|1}$, for any $k\geq2$ and $\tau\geq1$ we have
$$
|\lambda_{k|1}|\leq\lambda_{2|1}\imp|\lambda_{k|1}^\tau|\leq\lambda_{2|1}^\tau.
$$
Since $(\psi_k)_{k\geq1}$ is orthonormal in $\LL_2(\mu)$, we have $\langle \psi_1,\psi_k\rangle_\mu=0$ for $k\geq2$.
Since $\pi(dx)=\psi_1(x)^2\mu(dx)$, we obtain
$$
a_k=\langle \psi_1\overline f,\psi_k\rangle_\mu,\qquad b_k=\langle \psi_1\overline g,\psi_k\rangle_\mu
\andd
\Vert \psi_1\overline f\Vert_{2,\mu}=\Vert\overline f\Vert_{2,\pi}.
$$
Bessel's inequality for the orthonormal family $(\psi_k)_{k\geq2}$ in $\LL_2(\mu)$ yields
$$
\sum_{k\geq2}a_k^2\leq\Vert \psi_1\overline f\Vert_{2,\mu}^2=\Vert\overline f\Vert_{2,\pi}^2
\andd
\sum_{k\geq2}b_k^2\leq\Vert\overline g\Vert_{2,\pi}^2 .
$$
We conclude with the Cauchy--Schwarz inequality:
$$
\left|\Ch_{\tau}(f,g)\right|\leq\lambda_{2|1}^\tau\sum_{k\geq2}|a_k|\,|b_k|\leq \lambda_{2|1}^\tau\,\Vert\overline f\Vert_{2,\pi}\Vert\overline g\Vert_{2,\pi}.
$$

\subsection{Proof of Propositions~\ref{prop:galerkin}, \ref{prop:galerkin-eigenfunction} and~\ref{prop:galerkin-higher}}\label{app:galerkin}

Recall that $\LL_{2,0}(\pi):=\{\varphi\in\LL_2(\pi):\pi(\varphi)=0\}$.
In this proof, we denote by $P$ the restriction of $M_h^\tau$ to $\LL_{2,0}(\pi)$.
By Proposition~\ref{prop:hprocess}, $P$ is self-adjoint.
By (\ref{eq:spectral-Ph}) and since $\lambda_{k|1}\to0$, it is compact.
Its eigenvalues are $\lambda_{k+1|1}^\tau$, associated with the orthonormal eigenfunctions $h_{k+1|1}$, $k\geq1$,
and the eigenvalue $0$ on the orthogonal of these eigenfunctions.
Under (\ref{eq:Hplus}), all these eigenvalues are nonnegative, so that $P$ is a nonnegative operator.
Its $k$-th largest eigenvalue, counted with multiplicity, is $\lambda_{k+1|1}^\tau$.

For $\varphi=\sum_iv_i\overline f_i\in {\mathcal T}$, we have
$$
v'\Ch_0v=\Vert\varphi\Vert_{2,\pi}^2\andd v'\Ch_{\tau}v=\pi(\varphi\, P\varphi).
$$
As explained in Section~\ref{sec:rayleigh-ritz}, the generalized eigenvalue problem is thus the Rayleigh--Ritz method
for the quotient $R^h_\tau(\varphi)=\pi(\varphi\,P\varphi)/\Vert\varphi\Vert_{2,\pi}^2$ in the test space ${\mathcal T}$.
The Courant--Fischer characterization of the generalized eigenvalues reads
$$
\widehat\Lambda_{k+1|1}=\max_{V\subset {\mathcal T},\,\dim V=k}~\min_{\varphi\in V-\{0\}}R^h_\tau(\varphi).
$$
In particular, $\widehat\Lambda_{2|1}$ is the maximum of $R^h_\tau$ over ${\mathcal T}-\{0\}$.
This maximum is attained at the unit vector $\widehat h_{2|1}$.
Indeed, we have $\Ch_\tau\widehat v_1=\widehat\Lambda_{2|1}\Ch_0\widehat v_1$ and $\widehat v_1'\Ch_0\widehat v_1=1$, so that
$$
R^h_\tau(\widehat h_{2|1})=\widehat v_1'\Ch_\tau\widehat v_1=\widehat\Lambda_{2|1}.
$$

{\em Proof of Proposition~\ref{prop:galerkin}~(i).}
By the Courant--Fischer characterization of the eigenvalues of the compact self-adjoint operator $P$, we have
$$
\lambda_{k+1|1}^\tau=\max_{V\subset\LL_{2,0}(\pi),\,\dim V=k}~\min_{\varphi\in V-\{0\}}R^h_\tau(\varphi).
$$
Restricting the maximum to the subspaces of ${\mathcal T}\subset\LL_{2,0}(\pi)$ can only decrease it.

{\em Proof of Proposition~\ref{prop:galerkin}~(ii).} For $h\in H_k$, we have
$$
\Vert\Pi_{\mathcal T}h\Vert_{2,\pi}^2=\Vert h\Vert_{2,\pi}^2-\Vert h-\Pi_{\mathcal T}h\Vert_{2,\pi}^2\geq\cos^2\theta_{{\mathcal T},k}\,\Vert h\Vert_{2,\pi}^2.
$$
Thus $\Pi_{\mathcal T}$ is injective on $H_k$, and $V:=\Pi_{\mathcal T}(H_k)\subset {\mathcal T}$ has dimension $k$.
Let $\varphi=\Pi_{\mathcal T}h\in V$, with $h\in H_k$ and $\Vert h\Vert_{2,\pi}=1$.
We decompose $\varphi=a+b$ with $a:=\Pi_{H_k}\varphi$ and $b\perp H_k$.
Since $P(H_k)\subset H_k$ and $P$ is self-adjoint, we have $\pi(a\,Pb)=\pi(b\,Pa)=0$.
Since $P$ is nonnegative and its eigenvalues on $H_k$ are at least $\lambda_{k+1|1}^\tau$, this implies that
$$
\pi(\varphi\,P\varphi)=\pi(a\,Pa)+\pi(b\,Pb)\geq\pi(a\,Pa)\geq\lambda_{k+1|1}^\tau\,\Vert a\Vert_{2,\pi}^2 .
$$
On the other hand, $\Pi_{\mathcal T}$ is an orthogonal projection and $h$ is a unit vector of $H_k$.
This yields
$$
\pi(\varphi\,h)=\pi(\Pi_{\mathcal T}h\,h)=\Vert\Pi_{\mathcal T}h\Vert_{2,\pi}^2=\Vert\varphi\Vert_{2,\pi}^2
\imp
\Vert a\Vert_{2,\pi}\geq\pi(a\,h)=\pi(\varphi\,h)=\Vert\varphi\Vert_{2,\pi}^2.
$$
Therefore, we have
$$
R^h_\tau(\varphi)\geq\lambda_{k+1|1}^\tau\,\frac{\Vert a\Vert_{2,\pi}^2}{\Vert\varphi\Vert_{2,\pi}^2}\geq\lambda_{k+1|1}^\tau\,\Vert\varphi\Vert_{2,\pi}^2\geq\lambda_{k+1|1}^\tau\cos^2\theta_{{\mathcal T},k}.
$$
Since $R^h_\tau$ is invariant under scaling, this holds for any $\varphi\in V-\{0\}$.
The Courant--Fischer characterization with this subspace $V$ gives
$$
\widehat\Lambda_{k+1|1}\geq\lambda_{k+1|1}^\tau\cos^2\theta_{{\mathcal T},k}.
$$
We conclude by taking $\tau$-th roots and logarithms, together with (i).

{\em Proof of Proposition~\ref{prop:galerkin-eigenfunction}.}
We set $c:=\cos\angle_\pi(\widehat h_{2|1},h_{2|1})$.
Changing $h_{2|1}$ into $-h_{2|1}$ if needed, we have $c=\langle\widehat h_{2|1},h_{2|1}\rangle_\pi\in[0,1]$.
We write $\widehat h_{2|1}=c\, h_{2|1}+w$ with $w\in\LL_{2,0}(\pi)$, $w\perp h_{2|1}$ and
$$
\Vert w\Vert_{2,\pi}^2=1-c^2=\sin^2\angle_\pi(\widehat h_{2|1},h_{2|1}).
$$
On $\LL_{2,0}(\pi)\cap h_{2|1}^\perp$, the eigenvalues of $P$ are at most $\lambda_{3|1}^\tau$. This implies that
$$
\widehat\Lambda_{2|1}=R^h_\tau(\widehat h_{2|1})=c^2\lambda_{2|1}^\tau+\pi(w\,Pw)
\leq c^2\lambda_{2|1}^\tau+(1-c^2)\,\lambda_{3|1}^\tau .
$$
Equivalently, we have
$$
(1-c^2)(\lambda_{2|1}^\tau-\lambda_{3|1}^\tau)\leq\lambda_{2|1}^\tau-\widehat\Lambda_{2|1}.
$$
This is the first inequality.
By Proposition~\ref{prop:galerkin}~(ii) with $k=1$, we also have
$$
\lambda_{2|1}^\tau-\widehat\Lambda_{2|1}\leq\lambda_{2|1}^\tau\sin^2\theta_{\mathcal T}.
$$
This yields the second inequality.

{\em Proof of Proposition~\ref{prop:galerkin}~(iii).}
If $h_{2|1}\in{\mathcal T}$, then $\theta_{\mathcal T}=0$.
In this case, Proposition~\ref{prop:galerkin-eigenfunction} gives $\sin\angle_\pi(\widehat h_{2|1},h_{2|1})=0$, so that
$$
\widehat h_{2|1}=\pm h_{2|1}\andd \widehat\Lambda_{2|1}=R^h_\tau(h_{2|1})=\lambda_{2|1}^\tau.
$$
Conversely, if $\widehat\Lambda_{2|1}=\lambda_{2|1}^\tau$, the first inequality of Proposition~\ref{prop:galerkin-eigenfunction} gives $\widehat h_{2|1}=\pm h_{2|1}$.
Thus we have $h_{2|1}\in{\mathcal T}$.

{\em Proof of Proposition~\ref{prop:galerkin-higher}.}
We denote by $P_{\mathcal T}:=\Pi_{\mathcal T}P$ the restriction to ${\mathcal T}$.
For $\varphi=\sum_iv_i\overline f_i\in{\mathcal T}$ and $1\leq i\leq r$, we have
$$
\langle\varphi,P\widehat h_{i+1|1}\rangle_\pi=v'\Ch_\tau\widehat v_i=\widehat\Lambda_{i+1|1}\,v'\Ch_0\widehat v_i=\widehat\Lambda_{i+1|1}\langle\varphi,\widehat h_{i+1|1}\rangle_\pi
\imp
P_{\mathcal T}\widehat h_{i+1|1}=\widehat\Lambda_{i+1|1}\widehat h_{i+1|1}.
$$
The generalized eigenvectors can be chosen with $\widehat v_i'\Ch_0\widehat v_l=1_{i=l}$.
Thus the Ritz vectors $\widehat h_{2|1},\ldots,\widehat h_{r+1|1}$ form an orthonormal basis of ${\mathcal T}$ made of eigenvectors of $P_{\mathcal T}$.
We set $u:=h_{j+1|1}$ and $\ell:=\lambda_{j+1|1}^\tau$, so that $Pu=\ell u$.
Since $\Pi_{\mathcal T}Pu=\ell\,\Pi_{\mathcal T}u$, we have
$$
(P_{\mathcal T}-\ell)\,\Pi_{\mathcal T}u=\Pi_{\mathcal T}P\,\Pi_{\mathcal T}u-\Pi_{\mathcal T}P\,u=-\Pi_{\mathcal T}P\,(I-\Pi_{\mathcal T})\,u.
$$
This implies that
$$
\Vert(P_{\mathcal T}-\ell)\,\Pi_{\mathcal T}u\Vert_{2,\pi}\leq\beta_\tau\,\Vert(I-\Pi_{\mathcal T})u\Vert_{2,\pi}=\beta_\tau\sin\angle_\pi(u,{\mathcal T}).
$$
We decompose $\Pi_{\mathcal T}u=a\,\widehat h_{j+1|1}+w$, with $w$ in the span of the Ritz vectors $\widehat h_{i+1|1}$, $i\neq j$.
In the basis of the Ritz vectors, $P_{\mathcal T}-\ell$ is diagonal with the entries $\widehat\Lambda_{i+1|1}-\ell$. Thus
$$
\delta_j\,\Vert w\Vert_{2,\pi}\leq\Vert(P_{\mathcal T}-\ell)\,w\Vert_{2,\pi}\leq\Vert(P_{\mathcal T}-\ell)\,\Pi_{\mathcal T}u\Vert_{2,\pi}\leq\beta_\tau\sin\angle_\pi(u,{\mathcal T}).
$$
The decomposition $u=a\,\widehat h_{j+1|1}+w+(I-\Pi_{\mathcal T})u$ is orthogonal, and $u$ and $\widehat h_{j+1|1}$ are unit vectors.
This implies that
$$
\sin^2\angle_\pi(\widehat h_{j+1|1},u)=\Vert w\Vert_{2,\pi}^2+\Vert(I-\Pi_{\mathcal T})u\Vert_{2,\pi}^2\leq\left(1+\frac{\beta_\tau^2}{\delta_j^2}\right)\sin^2\angle_\pi(u,{\mathcal T}).
$$
This is the first estimate.
Since $\Pi_{\mathcal T}$ is an orthogonal projection and $P$ is a nonnegative operator of norm $\lambda_{2|1}^\tau$ on $\LL_{2,0}(\pi)$, we have $\beta_\tau\leq\lambda_{2|1}^\tau$.
Since $u\in H_j$, we also have $\sin\angle_\pi(u,{\mathcal T})\leq\sin\theta_{{\mathcal T},j}$.
Finally, let $i\neq j$.
Proposition~\ref{prop:galerkin}~(ii) trivially holds when $\theta_{{\mathcal T},i}=\pi/2$.
Since $H_i\subset H_r$, Proposition~\ref{prop:galerkin}~(i) and~(ii) give
$$
0\leq\lambda_{i+1|1}^\tau-\widehat\Lambda_{i+1|1}\leq\lambda_{i+1|1}^\tau\sin^2\theta_{{\mathcal T},i}\leq\lambda_{2|1}^\tau\sin^2\theta_{{\mathcal T},r}.
$$
By the triangle inequality, this implies that
$$
\delta_j\geq\delta^\star_j-\lambda_{2|1}^\tau\sin^2\theta_{{\mathcal T},r}.
$$
The last estimate follows.

\subsection{Proof of Propositions~\ref{prop:stability-eigenvalues} and~\ref{prop:stability-eigenvectors}}\label{app:stability}

{\em Proof of Proposition~\ref{prop:stability-eigenvalues}.}
For any $v\neq0$, we consider the Rayleigh quotients
$$
R(v):=\frac{v'\Ch_\tau v}{v'\Ch_0v}\in[0,\widehat\Lambda_{2|1}]\andd\widetilde R(v):=\frac{v'\widetilde\Ch_\tau v}{v'\widetilde\Ch_0v}.
$$
Since $v'\widetilde\Ch_0v\geq(\varrho^{-1}-\kappa_0)|v|^2$, we have
$$
|\widetilde R(v)-R(v)|=\frac{|v'(\widetilde\Ch_\tau-\Ch_\tau)v-R(v)\,v'(\widetilde\Ch_0-\Ch_0)v|}{v'\widetilde\Ch_0v}
\leq\frac{\kappa_\tau+\widehat\Lambda_{2|1}\,\kappa_0}{\varrho^{-1}-\kappa_0}=\bar\kappa .
$$
By the Courant--Fischer theorem, the generalized eigenvalues of both pencils are the max-min values of their Rayleigh quotients
over the $j$-dimensional subspaces.
Thus a uniform perturbation of the Rayleigh quotients by at most $\bar\kappa$ changes each of them by at most $\bar\kappa$ \cite[Chapter~VI]{Stewart-Sun-1990}.

{\em Proof of Proposition~\ref{prop:stability-eigenvectors}.}
We set $S:=(\Ch_0)^{1/2}$ and $A:=S^{-1}\Ch_\tau S^{-1}$, so that $\Vert S^{-1}\Vert^2=\varrho$.
The matrix $A$ is symmetric.
Its eigenvalues are the $\widehat\Lambda_{i+1|1}$, with the orthonormal eigenvectors $\widehat u_i:=S\widehat v_i$.
For any vectors $v,w$ we have
$$
\langle\sum_iv(i)\overline f_i,\sum_iw(i)\overline f_i\rangle_\pi=v'\Ch_0w=(Sv)'(Sw).
$$
Thus the angles between the functions are the Euclidean angles between the vectors $S v$.
We set $u:=S\widetilde v_j$, which is a unit vector, and $\widetilde\Lambda:=\widetilde\Lambda_{j+1|1}$.
Since $\widetilde\Ch_\tau\widetilde v_j=\widetilde\Lambda\,\widetilde\Ch_0\widetilde v_j$, we have
$$
\begin{array}{rcl}
(A-\widetilde\Lambda)\,u&=&S^{-1}\left(\Ch_\tau\widetilde v_j-\widetilde\Lambda\,\Ch_0\widetilde v_j\right)\\[0.3em]
&=&S^{-1}\left((\Ch_\tau-\widetilde\Ch_\tau)\widetilde v_j-\widetilde\Lambda\,(\Ch_0-\widetilde\Ch_0)\widetilde v_j\right).
\end{array}
$$
Since $|\widetilde v_j|=|S^{-1}u|\leq \varrho^{1/2}$, this implies that
$$
|(A-\widetilde\Lambda)u|\leq \varrho\,(\kappa_\tau+|\widetilde\Lambda|\,\kappa_0).
$$
We write $u=\cos\vartheta\,\widehat u_j+\sin\vartheta\,w$ with a unit vector $w\perp\widehat u_j$.
The subspace $\widehat u_j^\perp$ is invariant under $A$.
By (\ref{eq:stability-all}), the eigenvalues of $A$ on $\widehat u_j^\perp$ are at distance at least
$$
\gamma_j-|\widetilde\Lambda-\widehat\Lambda_{j+1|1}|\geq\gamma_j-\bar\kappa>0
$$
from $\widetilde\Lambda$. This implies that
$$
|(A-\widetilde\Lambda)u|\geq|\sin\vartheta|\,|(A-\widetilde\Lambda)w|\geq|\sin\vartheta|\,(\gamma_j-\bar\kappa).
$$
This gives the estimate.

\subsection{Proof of Theorem~\ref{theo:two-time}}\label{app:two-time}
We use the terminal weights $\varpi_j$ and the function $\varphi_d$ of (\ref{eq:two-time-h}).
Since $|g|\leq1$, we have
$$
|\varphi_d|\leq M_h^\tau(\varpi_d)=\varpi_{\tau+d}\leq h_\star
\andd
|\pi(\varphi_d)|\leq\pi(\varpi_{\tau+d})=1.
$$
By (\ref{eq:eta-infty-pi}), we have $\Ba_{h_1}(\eta_\infty)=\pi$.
Thus, for any bounded function $u$, we have
$$
\eta_\infty(h_1u)=\eta_\infty(h_1)\,\pi(u).
$$
Since $\pi$ is $M_h$-invariant and $\pi(\varpi_\ell)=1$, (\ref{eq:two-time-h}) with $\nu=\eta_\infty$ gives
$$
\Phi_{0,\ell}(\eta_\infty)\left(f_{[k]}\,g_{[k+\tau]}\right)=\pi(\varphi_d).
$$

{\em Proof of (i).} Since $\varpi_\ell=M_h^k(\varpi_{\tau+d})$, we have
$$
\Phi_{0,\ell}(\nu)\left(f_{[k]}\,g_{[k+\tau]}\right)-\Phi_{0,\ell}(\eta_\infty)\left(f_{[k]}\,g_{[k+\tau]}\right)=\frac{\nu\left(h_1\,M_h^k(v)\right)}{\nu(h_1\,\varpi_\ell)}
\with v:=\varphi_d-\pi(\varphi_d)\,\varpi_{\tau+d}.
$$
Since $\pi(v)=0$, we have $\eta_\infty(h_1M_h^k(v))=\eta_\infty(h_1)\,\pi(v)=0$. This implies that
$$
\left|\nu\left(h_1\,M_h^k(v)\right)\right|=\left|(\nu-\eta_\infty)\left(h_1\,M_h^k(v)\right)\right|\leq2\,\Vert\nu-\eta_\infty\Vert_{\rm tv}\,\sup h_1\,\Vert M_h^k(v)\Vert_\infty .
$$
By Lemma~\ref{lem:h-mixing}, we have
$$
\Vert v\Vert_\infty\leq2h_\star\imp\Vert M_h^k(v)\Vert_\infty\leq c\,\lambda_{2|1}^{\,k-1}.
$$
We conclude with (\ref{eq:hstar}), which gives
$$
\nu(h_1\varpi_\ell)\geq h_\star^{-1}\inf h_1\andd\sup h_1\leq h_\star\inf h_1 .
$$

{\em Proof of (ii).} By Lemma~\ref{lem:terminal-weights} and the contraction of $M_h^\tau$ in $\LL_2(\pi)$, we have
$$
\left|\pi(\varphi_d)-\pi\left(f\,M_h^\tau(g)\right)\right|=\left|\pi\left(f\,M_h^\tau\left(g\,(\varpi_d-\one)\right)\right)\right|\leq\Vert\varpi_d-\one\Vert_\infty\leq c\,\lambda_{2|1}^{\,d-1}.
$$
We conclude using the identity $\pi(f\,M_h^\tau(g))=\EE_\pi(f(X^h_0)\,g(X^h_\tau))$.

{\em Proof of (iii).} We set $\QQ:=\Phi_{0,\ell}(\nu)$.
By the definitions (\ref{eq:Cov-functions}) and (\ref{eq:Ch-def}), we have
$$
\begin{array}{l}
\Cov_{\QQ}\left(f_{[k]},g_{[k+\tau]}\right)-\Ch_{\tau}(f,g)\\[0.5em]
\qquad=\left(\QQ\left(f_{[k]}g_{[k+\tau]}\right)-\EE_\pi\left(f(X^h_0)\,g(X^h_\tau)\right)\right)-\left(\QQ(f_{[k]}) \QQ(g_{[k+\tau]})-\pi(f)\pi(g)\right).
\end{array}
$$
The first term is estimated by (i) and (ii). For the second one, we write
$$
\QQ(f_{[k]}) ~\QQ(g_{[k+\tau]})-\pi(f)\pi(g)=\left(\QQ(f_{[k]})-\pi(f)\right)\QQ(g_{[k+\tau]})+\pi(f)\left(\QQ(g_{[k+\tau]})-\pi(g)\right).
$$
We apply (i) and (ii) with the lag $0$ to the pair $(f,\one)$ at the time $k$, whose terminal depth is $\tau+d\geq d$.
We also apply them to the pair $(g,\one)$ at the time $k+\tau\geq k$, whose terminal depth is $d$.
The function $j\mapsto\lambda_{2|1}^{j}$ is non-increasing, and we have $|\pi(f)|\leq1$ and $|\QQ(g_{[k+\tau]})|\leq1$.
Thus the resulting bounds are of the same order as (\ref{eq:cov-bias}).

{\em Proof of (iv).} By (\ref{fixed-points}), we have
$$
\Phi_{0,l}(\nu)(f_{[l]})=\phi^l(\nu)(f)\andd \phi^l(\eta_\infty)=\eta_\infty.
$$
Thus (iv) is (i) with $k=l$, $\tau=d=0$ and $g=\one$.

The last assertions follow from (iii) and (iv) with $\nu=\eta_0$, since $\Vert\eta_0-\eta_\infty\Vert_{\rm tv}\leq1$.

\subsection{Proof of Lemma~\ref{lem:concentration}}\label{app:concentration}
Lemma~\ref{lem:concentration} follows from the following version with explicit constants.

\begin{lem}\label{lem:concentration-explicit}
Let $a_\star:=6h_\star^{\,2}$ and $b_\star:=2\sqrt2\,h_\star$, with $h_\star=q_\star g_\star^{1/2}$ as in (\ref{eq:hstar}). For any $n\geq0$,
any function $F$ on $E_n$ with $\osc(F)\leq1$, any $N\geq1$ and any $\alpha\geq0$, the event
$$
\left|[\QQ^N_n-\QQ_n](F)\right|\leq a_\star\,\frac{(n+1)(1+\alpha)}{N}+b_\star\sqrt{\frac{(n+1)\,\alpha}{N}}
$$
has probability at least $1-2e^{-\alpha}$.
\end{lem}

We apply Lemma~\ref{lem:concentration-explicit} with $\alpha+\log2$ in place of $\alpha$, and we set
$$
u:=\frac{(n+1)(1+\alpha)}{N}.
$$
Since $1+\alpha+\log2\leq2(1+\alpha)$, the bound of Lemma~\ref{lem:concentration-explicit} is then at most
$$
2a_\star\,u+\sqrt2\,b_\star\sqrt u\leq(2a_\star+\sqrt2\,b_\star)\sqrt u\qquad\mbox{\rm when $u\leq1$}.
$$
When $u>1$, since $\QQ^N_n$ and $\QQ_n$ are probability measures, we have
$$
|[\QQ^N_n-\QQ_n](F)|\leq\osc(F)\leq1<\sqrt u.
$$
Since $a_\star,b_\star\geq1$, this gives Lemma~\ref{lem:concentration} with $c=2a_\star+\sqrt2\,b_\star$.

{\em Proof of Lemma~\ref{lem:concentration-explicit}.}
We apply the exponential concentration inequality of \cite[Theorem~15.5.1]{DM-book-2013} to $F$ and to $-F$.
The constants of this inequality only involve the Dobrushin coefficients $\beta(\Pa_{p,n})\leq1$ and the oscillations $g_{p,n}$ defined by
$$
\Pa_{p,n}(F):=\frac{\Qa_{p,n}(F)}{\Qa_{p,n}(\one)}
\andd
g_{p,n}:=\sup_{x,y}\frac{G_{p,n}(x)}{G_{p,n}(y)}\with G_{p,n}:=Q^{n-p}(\one);
$$
see \cite[Definition~12.1.5 and Proposition~15.1.5]{DM-book-2013}.
We have $g_{n,n}=1$. For $p<n$, we have
$$
G_{p,n}=G^{1/2}\,Q_s^{n-p}(G^{-1/2}).
$$
By (\ref{eq:H}), this implies that
$$
q_-\leq\frac{Q_s^{n-p}(G^{-1/2})(x)}{\mu(Q_s^{n-p-1}(G^{-1/2}))}\leq q_+\imp
g_{p,n}\leq q_\star g_\star^{1/2}=h_\star.
$$
We bound the Dobrushin coefficients by $1$ and the oscillations by $h_\star$ in the constants of \cite[Theorem~15.5.1]{DM-book-2013}.
Using $1+2(\alpha+\sqrt\alpha)\leq3(1+\alpha)$, we obtain the constants $a_\star$ and $b_\star$.

\subsection{Proof of Theorem~\ref{theo:lagged}}\label{app:lagged}

We denote by $\mathbf P_N$ the transition of the particle model $(\xi_n)_{n\geq0}$ on $E^N$.
We use the empirical measures $m(x)$ of Section~\ref{sec:notation-general}.

For each window, the lagged estimators involve the populations of particles and the ancestral lines over the window.
For $n\geq\ell$, we therefore consider the {\em window process}
$$
Y_n:=\left(\xi_{n-\ell},\ldots,\xi_{n-1},\zeta_{n-\ell,n}\right)\in\mathcal Y_\ell:=(E^N)^\ell\times(E_\ell)^N.
$$
Here $\zeta_{n-\ell,n}=(\zeta^i_{n-\ell,n})_{1\leq i\leq N}$ are the windows of the ancestral lines of Section~\ref{sec:lagged}.
Their terminal coordinates are the particles $\xi^i_n$.
For all $p\geq0$ and every bounded measurable function $F$ on $E_\ell$,
the unnormalized window measures are functions of a single state of this process. We have
\begin{equation}\label{eq:window-functional}
\Gamma^N_{p,p+\ell}(F)=\mathcal U_F\left(Y_{p+\ell}\right)
\with
\mathcal U_F(y):=\Big(\prod_{1\leq q\leq\ell}m(z_q)(G)\Big)\,\frac1N\sum_{1\leq i\leq N}F(y^i)
\end{equation}
for $y=(z_1,\ldots,z_\ell,(y^i)_{1\leq i\leq N})\in\mathcal Y_\ell$. We also have
$$
|\mathcal U_F|\leq\Vert F\Vert_\infty\Vert G\Vert_\infty^\ell\andd\mathcal U_{\one}\geq(\inf G)^\ell.
$$

The selection (\ref{eq:MC}) of the ancestral lines only involves their terminal states and the empirical measure $\eta^N_n=m(\xi_n)$ of these terminal states.
Thus the transition from $Y_n$ to $Y_{n+1}$ consists of the following steps:
\begin{itemize}
\item the windows $\zeta^i_{n-\ell,n}$ are selected with the transition (\ref{eq:MC}) evaluated at their terminal states;
\item the first coordinate of each selected window is dropped, and an elementary $M$-move of its terminal state is appended;
\item the population $\xi_n$ is appended to the stored populations, and the oldest one is dropped.
\end{itemize}
This transition does not depend on $n$.
Thus $(Y_n)_{n\geq\ell}$ is a time-homogeneous Markov chain with respect to the filtration $(\Aa_n)_{n\geq\ell}$ of Section~\ref{sec:mckean}.

Let $\mathcal R_{N,\ell}$ be the Markov kernel from $E^N$ to $\mathcal Y_\ell$ defined by
$$
\mathcal R_{N,\ell}(x,\cdot):=\mbox{\rm law of }Y_\ell=\left(\xi_0,\ldots,\xi_{\ell-1},\zeta_{0,\ell}\right)\mbox{\rm\ given }\xi_0=x .
$$
For $n\geq0$, we have $Y_{n+\ell}=(\xi_n,\ldots,\xi_{n+\ell-1},\zeta_{n,n+\ell})$.
The ancestral lines $\zeta^i_{n,n+\ell}$ cover the times $n,\ldots,n+\ell$.
Thus their first coordinates $\xi^i_{n,n+\ell}$ belong to the population $(\xi^j_n)_{1\leq j\leq N}$,
and the states of the ancestral lines before the time $n$ do not enter $Y_{n+\ell}$.
The selections only involve the terminal states and their empirical measure.
Thus, given $\Aa_n$, the variable $Y_{n+\ell}$ is obtained from $\xi_n$ and from the randomness used in the selection and mutation steps after the time $n$,
exactly as $Y_\ell$ is obtained from $\xi_0$.
By the Markov property of the genealogical tree at the time $n$, for every initial distribution of the particles and every
bounded function $\mathcal F$ on $\mathcal Y_\ell$, we have
\begin{equation}\label{eq:renewal}
\EE\left(\mathcal F(Y_{n+\ell})\,\middle|\,\Aa_n\right)=\mathcal R_{N,\ell}(\mathcal F)(\xi_n).
\end{equation}
In other words, the conditional law of $Y_{n+\ell}$ given $\Aa_n$ only depends on $\xi_n$.
It depends neither on $n$ nor on the initial distribution of the particles.

Given $\xi_n$, the particles at the time $n+1$ are conditionally independent.
Each of them is obtained by a selection in the population $\{\xi^1_n,\ldots,\xi^N_n\}$, followed by a mutation with the kernel $M$.
By Lemma~\ref{lem:contraction}, we have $M(x,\cdot)\geq q_\star^{-1}\,\overline\mu$ for any $x\in E$. This implies that
\begin{equation}\label{eq:Doeblin-walkers}
\mathbf P_N(x,\cdot)\geq q_\star^{-N}\,\overline\mu^{\otimes N}\qquad\mbox{\rm for any $x\in E^N$.}
\end{equation}
For $n\geq\ell$, the state $Y_n$ is $\Aa_n$-measurable.
By (\ref{eq:renewal}) at the time $n+1$ and the Markov property of the particle model, we have
\begin{equation}\label{eq:Doeblin-windows}
\PP\left(Y_{n+\ell+1}\in\cdot\,\middle|\,\Aa_n\right)=\int\mathbf P_N(\xi_n,dx)\,\mathcal R_{N,\ell}(x,\cdot)
\geq q_\star^{-N}\left(\overline\mu^{\otimes N}\mathcal R_{N,\ell}\right)(\cdot).
\end{equation}
Thus the transition of the window process over $\ell+1$ steps is bounded below by $q_\star^{-N}$ times a probability measure
which does not depend on the initial state.
This implies that $(Y_n)_{n\geq\ell}$ is uniformly ergodic \cite[Theorem~16.0.2]{Meyn-Tweedie-2009}.

(i) By (\ref{eq:Doeblin-walkers}), the particle model is uniformly ergodic \cite[Theorem~16.0.2]{Meyn-Tweedie-2009}.
Its dynamics commutes with the permutations of the particles.
Thus its unique invariant measure $\Pi^N$ is exchangeable.
We start from $N$ independent variables with law $\eta_0$.
By exchangeability and ergodicity, for any $f\in B_1(E)$ we have
$$
\EE(\eta^N_n(f))=\EE(f(\xi^1_n))\longrightarrow_{n\rightarrow\infty}\pi^N(f).
$$
By \cite[Proposition~15.3.1]{DM-book-2013} with $p=n$, and by (\ref{eq:lagged-marginal}) with $\nu=\eta_0$, we also have
$$
|\EE(\eta^N_n(f))-\eta_n(f)|\leq c/N\andd \eta_n(f)\longrightarrow_{n\rightarrow\infty}\eta_\infty(f).
$$
This yields the estimate (i) as in \cite[Proposition~4.1]{ACDMJ-2025}.

(ii) Assume that $\xi_0\sim\Pi^N$. Then we have $\xi_n\sim\Pi^N$ for every $n\geq0$.
By (\ref{eq:renewal}), $Y_{n+\ell}$ has the law $\Pi^N_\ell:=\Pi^N\mathcal R_{N,\ell}$ for every $n\geq0$.
Since $(Y_n)_{n\geq\ell}$ is a time-homogeneous Markov chain, $\Pi^N_\ell$ is invariant.
It is its unique invariant measure, since this chain is uniformly ergodic.

By (\ref{eq:window-functional}), the numerator and the denominator of $\WW^{(\ell,N)}_{n}(F)$ are the time averages
$$
\Gamma^{(\ell,N)}_{n}(F)=\frac1n\sum_{0\leq p<n}\mathcal U_F\left(Y_{p+\ell}\right)
\andd
\Gamma^{(\ell,N)}_{n}(\one)=\frac1n\sum_{0\leq p<n}\mathcal U_{\one}\left(Y_{p+\ell}\right).
$$
By the strong law of large numbers for uniformly ergodic Markov chains \cite[Theorem~17.1.7]{Meyn-Tweedie-2009},
for any initial distribution of the particles, they converge almost surely to $\Pi^N_\ell(\mathcal U_F)$ and $\Pi^N_\ell(\mathcal U_{\one})$.

When $\xi_0\sim\Pi^N$, the state $Y_\ell$ has the law $\Pi^N_\ell$.
By (\ref{eq:window-functional}) with $p=0$, this implies that
$$
\Pi^N_\ell(\mathcal U_F)=\EE_{\Pi^N}\left(\Gamma^N_{0,\ell}(F)\right),
$$
where $\EE_{\Pi^N}$ refers to the particle model started from $\xi_0\sim\Pi^N$.
The proof of the unbiasedness property (\ref{eq:unbiased}) only uses the property (\ref{eq:CI}).
Applied to the particle model started from the configuration $\xi_0$, it gives
$$
\EE\left(\Gamma^N_{0,\ell}(F)\,|\,\xi_0\right)=\eta^N_0\,\Qa_{0,\ell}(F).
$$
Since $\nu\mapsto\nu\,\Qa_{0,\ell}(F)$ is linear, by exchangeability we have
$$
\Pi^N_\ell(\mathcal U_F)=\EE_{\Pi^N}\left(\eta^N_0\,\Qa_{0,\ell}(F)\right)=\pi^N\Qa_{0,\ell}(F)
\andd
\Pi^N_\ell(\mathcal U_{\one})=\pi^N\Qa_{0,\ell}(\one)=\pi^NQ^\ell(\one)>0.
$$
By (\ref{eq:Phi-0n}), we conclude that, almost surely,
$$
\lim_{n\rightarrow\infty}\WW^{(\ell,N)}_{n}(F)=\frac{\pi^N\Qa_{0,\ell}(F)}{\pi^N\Qa_{0,\ell}(\one)}=\Phi_{0,\ell}(\pi^N)(F).
$$

(iii) By (ii), almost surely, we have
$$
\lim_{n\rightarrow\infty}L^{(N,n)}_{k,k+\tau}(f,g)=\Cov_{\Phi_{0,\ell}(\pi^N)}\left(f_{[k]},g_{[k+\tau]}\right).
$$
The estimate follows from Theorem~\ref{theo:two-time}~(iii) with $\nu=\pi^N$ and from (i).

\subsection{Proof of Theorem~\ref{theo:lagged-fluct}}\label{app:lagged-fluct}
We use the notation of the proof of Theorem~\ref{theo:lagged}, and we set
$$
a:=\Phi_{0,\ell}(\pi^N)(F),\qquad \overline{\mathcal U}:=\mathcal U_F-a\,\mathcal U_{\one}\andd
S_n:=\frac1n\sum_{0\leq p<n}\overline{\mathcal U}(Y_{p+\ell}).
$$
Since $\mathcal U_{\one}\geq(\inf G)^\ell$, we have
$$
\WW^{(\ell,N)}_{n}(F)-a=\frac{S_n}{\frac1n\sum_{0\leq p<n}\mathcal U_{\one}(Y_{p+\ell})}
\imp
\left|\WW^{(\ell,N)}_{n}(F)-a\right|\leq(\inf G)^{-\ell}\,|S_n|.
$$
By the proof of Theorem~\ref{theo:lagged}~(ii), we have
$$
\Pi^N_\ell(\overline{\mathcal U})=0\imp\inf\overline{\mathcal U}\leq0\leq\sup\overline{\mathcal U}
\imp
\Vert\overline{\mathcal U}\Vert_\infty\leq{\rm osc}(\overline{\mathcal U})\leq3\Vert F\Vert_\infty~\Vert G\Vert_{\infty}^\ell.
$$

By (\ref{eq:Doeblin-walkers}), for all $x,y\in E^N$ and $t\geq0$ we have
$$
\Vert\delta_x\mathbf P_N^t-\delta_y\mathbf P_N^t\Vert_{\rm tv}\leq(1-q_\star^{-N})^t.
$$
By (\ref{eq:renewal}), we also have
$$
\EE\left(\overline{\mathcal U}(Y_{p'+\ell})\,\middle|\,\Aa_{p'}\right)=\varphi(\xi_{p'})
\with \varphi:=\mathcal R_{N,\ell}(\overline{\mathcal U}).
$$
We have ${\rm osc}(\varphi)\leq{\rm osc}(\overline{\mathcal U})$ and $\Pi^N(\varphi)=\Pi^N_\ell(\overline{\mathcal U})=0$. This implies that
$$
\Vert\mathbf P_N^t(\varphi)\Vert_\infty\leq{\rm osc}(\overline{\mathcal U})\,(1-q_\star^{-N})^t.
$$
For $p'\geq p+\ell$, the variable $\overline{\mathcal U}(Y_{p+\ell})$ is $\Aa_{p+\ell}$-measurable.
By the Markov property, we have
$$
\begin{array}{rcl}
\left|\EE\left(\overline{\mathcal U}(Y_{p+\ell})\,\overline{\mathcal U}(Y_{p'+\ell})\right)\right|
&=&\left|\EE\left(\overline{\mathcal U}(Y_{p+\ell})\,\mathbf P_N^{p'-p-\ell}(\varphi)(\xi_{p+\ell})\right)\right|\\[0.3em]
&\leq&{\rm osc}(\overline{\mathcal U})^2\,(1-q_\star^{-N})^{p'-p-\ell}.
\end{array}
$$
For $p\leq p'<p+\ell$, this expectation is bounded by ${\rm osc}(\overline{\mathcal U})^2$.
Summing over $p'\geq p$, for any initial distribution we obtain
$$
\EE\left(S_n^2\right)\leq\frac{2}{n}\,{\rm osc}(\overline{\mathcal U})^2\left(\ell+q_\star^N\right).
$$
Since $\sup G/\inf G=g_\star$, this proves the first estimate of the theorem.

By Theorem~\ref{theo:lagged}~(iii), we have
$$
\left|\Cov_{\Phi_{0,\ell}(\pi^N)}\left(f_{[k]},g_{[k+\tau]}\right)-\Ch_\tau(f,g)\right|\leq c\left(\frac{\lambda_{2|1}^{\,k-1}}{N}+\lambda_{2|1}^{\,d-1}\right).
$$
All the means involved belong to $[-1,1]$.
Thus the difference between $L^{(N,n)}_{k,k+\tau}(f,g)$ and this covariance is bounded by the sum of the errors of the lagged means of
$$
f_{[k]}\,g_{[k+\tau]},\qquad f_{[k]}\andd g_{[k+\tau]}.
$$
We conclude with the first estimate and Minkowski's inequality.

{\em Proof of Proposition~\ref{prop:lagged-concentration}.} We use the notation above, with $F\in B_1(E_\ell)$, so that
$$
\Vert\overline{\mathcal U}\Vert_\infty\leq3\Vert G\Vert_\infty^\ell\andd|\WW^{(\ell,N)}_{n}(F)-a|\leq(\inf G)^{-\ell}|S_n|.
$$
By (\ref{eq:Doeblin-windows}), the transition of the window process $(Y_n)_{n\geq\ell}$ over $\ell+1$ steps is bounded below by
$\beta:=q_\star^{-N}$ times a probability measure which does not depend on the initial state.
In addition, we have $\Pi^N_\ell(\overline{\mathcal U})=0$ under its invariant measure. We set
$$
\gamma:=(\ell+1)\,\Vert\overline{\mathcal U}\Vert_\infty/\beta .
$$
We apply the Hoeffding inequality for uniformly ergodic Markov chains \cite[Theorem~2]{Glynn-Ormoneit-2002}
to $\overline{\mathcal U}$ and to $-\overline{\mathcal U}$ along the chain $(Y_{p+\ell})_{p\geq0}$.
For any initial state and $\varepsilon>0$ with $n\varepsilon\geq2\gamma$, we have
$$
\PP\left(|S_n|\geq\varepsilon\right)\leq2\exp\left(-\frac{(n\varepsilon-2\gamma)^2}{2n\gamma^2}\right).
$$
We choose
$$
\varepsilon:=\gamma\left(\frac2n+\sqrt{\frac{2(\alpha+\log2)}{n}}\right).
$$
Then, for any initial distribution of the particles, we have $|S_n|\leq\varepsilon$ with probability at least $1-e^{-\alpha}$.
Since $n\geq1$, we also have
$$
\varepsilon\leq\gamma\left(\frac{2}{\sqrt n}+\sqrt{\frac{2(\alpha+\log2)}{n}}\right)\leq2\gamma\sqrt{\frac{2+\alpha+\log2}{n}}\leq2\sqrt3\,\gamma\,\sqrt{\frac{1+\alpha}{n}}.
$$
We conclude using the estimate
$$
(\inf G)^{-\ell}\,\gamma\leq3\,g_\star^{\ell}\,(\ell+1)\,q_\star^{N}.
$$

\subsection{Proof of Proposition~\ref{prop:ground-state}}\label{app:ground-state}
For nonzero functions $a,b$, we have
$$
\sin\angle_{\mu_G}(a,b)=\min_{t\in\RR}\frac{\Vert b-t\,a\Vert_{2,\mu_G}}{\Vert b\Vert_{2,\mu_G}}\leq\frac{\Vert b-a\Vert_{2,\mu_G}}{\Vert b\Vert_{2,\mu_G}}.
$$
The angles do not depend on the normalizations, and $\Vert u\Vert_{2,\mu_G}=\lambda_1\,\mu_G(h_1)$. Thus
$$
\sin\angle_{\mu_G}(\widetilde h^{({\rm gen})}_1,h_1)=\sin\angle_{\mu_G}(\widetilde u^{({\rm gen})},u)\leq\varepsilon^{({\rm gen})}_1
\andd
\sin\angle_{\mu_G}(\widetilde h^{({\rm lag})}_1,h_1)\leq\varepsilon^{({\rm lag})}_1.
$$
For $x\in E$, we set
$$
\varphi_x:=p(x,\cdot)\,G=G(x)^{-1/2}q_s(x,\cdot)\,G^{1/2}.
$$
We have $\Vert\varphi_x\Vert_\infty\leq q_+\,g_\star^{1/2}$ and $k_G(x,\cdot)=G(x)\,\varphi_x$.
We use the $\LL_p$-estimates of \cite[Theorem~14.3.1 and Proposition~12.2.4]{DM-book-2013}
and the estimate (\ref{eq:lagged-marginal}) of Theorem~\ref{theo:two-time}. We obtain
$$
\begin{array}{rcl}
\EE\left(\left|\widetilde u^{({\rm gen})}(x)-u(x)\right|^2\right)&=&G(x)^2\,\EE\left(\left|[\eta^N_n-\eta_\infty](\varphi_x)\right|^2\right)\\[0.3em]
&\leq& c\,G(x)^2\left(\frac{1}{\sqrt N}+\lambda_{2|1}^{\,n-1}\right)^2.
\end{array}
$$
We integrate with respect to $\mu_G$, with $G^2\mu_G=G\,\mu$, and we use Fubini's theorem.
This proves the first estimate of (i), with a constant proportional to $\mu(G)^{1/2}/(\lambda_1\,\mu_G(h_1))$.

To prove the second estimate of (i), for $x\in E$ we set $\bar\varphi_x:=\varphi_x/(q_+g_\star^{1/2})\in B_1(E)$. We have
$$
\eta^{(\ell,N)}_n(\bar\varphi_x)-\eta_\infty(\bar\varphi_x)=\left[\WW^{(\ell,N)}_{n}-\Phi_{0,\ell}(\pi^N)\right](\bar\varphi_{x,[\ell]})+\left[\phi^\ell(\pi^N)-\eta_\infty\right](\bar\varphi_x).
$$
By Theorem~\ref{theo:lagged-fluct}, by (\ref{eq:lagged-marginal}) and by Theorem~\ref{theo:lagged}~(i), uniformly in $x$ we have
$$
\EE\left(\left|\left[\WW^{(\ell,N)}_{n}-\Phi_{0,\ell}(\pi^N)\right](\bar\varphi_{x,[\ell]})\right|^2\right)\leq\frac{c_{\ell,N}^2}{n}
\andd
\left|\left[\phi^\ell(\pi^N)-\eta_\infty\right](\bar\varphi_x)\right|\leq c\,\frac{\lambda_{2|1}^{\,\ell-1}}{N}.
$$
We integrate with respect to $G^2\mu_G=G\,\mu$.
By Fubini's theorem and Minkowski's inequality, we obtain the mean square estimate.

To prove (ii), we use Theorem~\ref{theo:lagged}~(ii).
For any $x\in E$, the first term tends to $0$ almost surely.
By Fubini's theorem, almost surely, this holds for $\mu$-almost every $x$.
We also have
$$
|\widetilde u^{({\rm lag})}(x)-u(x)|\leq2\,q_+g_\star^{1/2}\Vert G\Vert_\infty.
$$
The dominated convergence theorem gives the almost sure estimate.

\subsection{Proof of Theorem~\ref{theo:second}}\label{app:second}

In this proof and in the one of Proposition~\ref{prop:eigenfunctions-particles}, the parameters $N$ and $n$ are fixed.
We write $\widetilde\Lambda_{j+1|1}$ instead of $\widetilde\Lambda^{({\rm gen})}_{j+1|1}$, and we set
$$
\kappa_\tau:=\Vert\widetilde\Ch_\tau-\Ch_\tau\Vert,\qquad
\kappa_0:=\Vert\widetilde\Ch_0-\Ch_0\Vert,\qquad
t:=\frac{\varepsilon_{N,d}(\delta)}{3\varrho}\andd
s:=\sqrt{\frac{\alpha_{r,\delta}\,(1+\tau+d)}{N}}.
$$

We apply Theorem~\ref{theo:two-time}~(iii) with $\nu=\eta_0$ and $\ell=n$, at the times $(k,k+\tau)$ and $(k+\tau,k+\tau)$.
These times are at distances at least $d$ from $0$, and at the depth $d$ below the second time.
We also apply Theorem~\ref{theo:two-time}~(i) and~(ii) with the lag $0$ to the pair $(f_i,\one)$ at the time $k+\tau$,
as in the proof of Theorem~\ref{theo:two-time}~(iii).
Thus there exists a constant $c_1$ such that, for any $1\leq i,j\leq r$,
$$
\left|C^{(n)}_{k,k+\tau}(i,j)-\Ch_\tau(i,j)\right|\vee\left|C^{(n)}_{k+\tau,k+\tau}(i,j)-\Ch_0(i,j)\right|\vee\left|\QQ_n(f_{i,[k+\tau]})-\pi(f_i)\right|\leq c_1\,\lambda_{2|1}^{\,d-1}.
$$
By Theorem~\ref{theo:two-time}, there also exists a constant $c_2$ such that
$$
|\eta_n(G)-\lambda_1|\leq c_2\,\lambda_{2|1}^{\,n-1}.
$$
With the constants $a_\star,b_\star$ of Lemma~\ref{lem:concentration-explicit}, we set $a:=2a_\star+\sqrt2\,b_\star$ and
$$
c:=\max\left(1,\;3\max(6a,c_1),\;\frac{2}{\lambda_1}\max\left(2\Vert G\Vert_\infty\,a,\,c_2\right)\right).
$$
Since $c\geq1$ and $r\varrho\geq1$, the condition $\varepsilon_{N,d}(\delta)\leq1/2$ implies that $s\leq1/2$.

For $1\leq i,j\leq r$, we consider the following functions on $E_n$, all with oscillation at most $1$:
$$
\frac12\,f_{i,[k]}\,f_{j,[k+\tau]},\qquad\frac12\,f_{i,[k+\tau]}\,f_{j,[k+\tau]},\qquad \frac12\,f_{i,[k]},\qquad\frac12\,f_{i,[k+\tau]}\andd\frac{G_{[n]}}{2\Vert G\Vert_\infty}.
$$
There are $2r^2+2r+1\leq5r^2$ such functions.
We let $\Omega$ be the event on which, for all of them, we have
$$
\left|[\QQ^N_n-\QQ_n](F)\right|\leq e_N:=a_\star\,\frac{(n+1)(1+\alpha_{r,\delta})}{N}+b_\star\sqrt{\frac{(n+1)\,\alpha_{r,\delta}}{N}}.
$$
Since $e^{-\alpha_{r,\delta}}=\delta/(16r^2)$, Lemma~\ref{lem:concentration-explicit} and the union bound give
$$
\PP(\Omega^c)\leq5r^2\times2e^{-\alpha_{r,\delta}}=\frac{5\delta}{8}\leq\delta .
$$
Since $\alpha_{r,\delta}\geq\log16\geq1$ and $s\leq1/2$, we have
$$
n+1=2d+\tau+1\leq2(1+\tau+d),\qquad1+\alpha_{r,\delta}\leq2\alpha_{r,\delta}
\andd
e_N\leq4a_\star s^2+\sqrt2\,b_\star s\leq a\,s.
$$
We set
$$
A_1:=[\QQ^N_n-\QQ_n]\left(f_{i,[k]}\,f_{j,[k+\tau]}\right),\qquad
A_2:=[\QQ^N_n-\QQ_n]\left(f_{i,[k]}\right)\andd
A_3:=[\QQ^N_n-\QQ_n]\left(f_{j,[k+\tau]}\right).
$$
We have
$$
\QQ^N_n(f_{i,[k]})\QQ^N_n(f_{j,[k+\tau]})-\QQ_n(f_{i,[k]})\QQ_n(f_{j,[k+\tau]})=\QQ^N_n(f_{i,[k]})\,A_3+\QQ_n(f_{j,[k+\tau]})\,A_2.
$$
This implies that
$$
C^{(N,n)}_{k,k+\tau}(i,j)-C^{(n)}_{k,k+\tau}(i,j)=A_1-\QQ^N_n\left(f_{i,[k]}\right)A_3-\QQ_n\left(f_{j,[k+\tau]}\right)A_2.
$$
Thus, on $\Omega$, we have
$$
\left|C^{(N,n)}_{k,k+\tau}(i,j)-C^{(n)}_{k,k+\tau}(i,j)\right|\leq|A_1|+|A_2|+|A_3|\leq6\,e_N\leq6a\,s.
$$
The same holds for the entries of the symmetrized matrix $\widetilde C^{(N,n)}_{k,k+\tau}$,
and for the entries of $C^{(N,n)}_{k+\tau,k+\tau}$, computed at the times $(k+\tau,k+\tau)$.
We add the bias, and we bound the operator norm by the Frobenius norm.
On $\Omega$, for $l\in\{0,\tau\}$, we obtain
$$
\kappa_l\leq r\left(6a\,s+c_1\,\lambda_{2|1}^{\,d-1}\right)\leq\frac{c\,r}{3}\left(s+\lambda_{2|1}^{\,d-1}\right)\leq\frac{c\,r\varrho}{3\varrho}\left(s+\lambda_{2|1}^{\,d-1}\right)=t .
$$
In the same way, since $n-1\geq d-1$ and $r\varrho\geq1$, we have
$$
|\widetilde\lambda^{({\rm gen})}_1-\lambda_1|\leq2\Vert G\Vert_\infty\,e_N+c_2\,\lambda_{2|1}^{\,n-1}\leq\frac{c\,\lambda_1}{2}\left(s+\lambda_{2|1}^{\,d-1}\right)\leq\frac{\lambda_1}{2}\,\varepsilon_{N,d}(\delta).
$$
On $\Omega$, since $\varepsilon_{N,d}(\delta)\leq1/2$, we have
$$
\varrho\,\kappa_0\leq\varepsilon_{N,d}(\delta)/3\leq1/6\imp\Vert\widetilde\Ch_0-\Ch_0\Vert\leq\kappa_0<\varrho^{-1}.
$$
Since $\varrho^{-1}$ is the smallest eigenvalue of $\Ch_0$, the matrix $\widetilde\Ch_0$ is positive definite.
By Proposition~\ref{prop:galerkin}, we have $\widehat\Lambda_{2|1}\leq\lambda_{2|1}^\tau\leq1$.
By Proposition~\ref{prop:stability-eigenvalues}, this implies that
$$
\left|\widetilde\Lambda_{j+1|1}-\widehat\Lambda_{j+1|1}\right|
\leq\frac{\varrho\,(\kappa_\tau+\kappa_0)}{1-\kappa_0\varrho}
\leq\frac65\,\varrho\,(\kappa_\tau+\kappa_0)
\leq\frac45\,\varepsilon_{N,d}(\delta)\leq\varepsilon_{N,d}(\delta).
$$
Finally, on $\Omega$ we have
$$
|\widetilde\lambda^{({\rm gen})}_1-\lambda_1|\leq\lambda_1\varepsilon_{N,d}(\delta)/2\leq\lambda_1/4
\imp
\widetilde\lambda^{({\rm gen})}_1\wedge\lambda_1\geq 3\lambda_1/4.
$$
Using the estimate $|\log a-\log b|\leq|a-b|/(a\wedge b)$, we conclude that
$$
\left|\log\widetilde\lambda^{({\rm gen})}_1-\log\lambda_1\right|\leq\frac{\lambda_1\varepsilon_{N,d}(\delta)/2}{3\lambda_1/4}=\frac23\,\varepsilon_{N,d}(\delta)\leq\varepsilon_{N,d}(\delta).
$$

\subsection{Proof of Proposition~\ref{prop:lagged-ratios}}\label{app:lagged-ratios}
We apply Theorem~\ref{theo:lagged}~(ii) and~(iii) to the pairs $(f_i,f_j)$ at the positions $(k,k+\tau)$ and $(k+\tau,k+\tau)$.
These positions are at distances at least $k$ and $d$ from the ends of the window.
Thus the lagged matrices $\widetilde L^{(N,n)}_{k,k+\tau}$ and $L^{(N,n)}_{k+\tau,k+\tau}$ converge almost surely to limits
whose entries differ from those of $\Ch_\tau$ and $\Ch_0$ by at most
$$
c\left(\frac{\lambda_{2|1}^{\,k-1}}{N}+\lambda_{2|1}^{\,d-1}\right).
$$
We bound the operator norm by the Frobenius norm.
For a suitable constant $c$ in (\ref{eq:precision-lag}), the distances of these limits to $\Ch_\tau$ and $\Ch_0$ are at most $\varepsilon^{({\rm lag})}_{N,k,d}/(3\varrho)$.
Since $\varepsilon^{({\rm lag})}_{N,k,d}\leq1/2$, the limit of the lag-$0$ matrix is positive definite, as in the proof of Theorem~\ref{theo:second}.
The convergence of the generalized eigenvalues follows from their continuity for symmetric definite pencils.
The two estimates follow from Proposition~\ref{prop:stability-eigenvalues}, applied to the limiting matrices, and from Proposition~\ref{prop:galerkin},
as in the proofs of Theorem~\ref{theo:second} and Corollary~\ref{cor:ratios-particles}~(i).
For the last estimate, we use Corollary~\ref{cor:lagged-lambda1} and Proposition~\ref{cor:lagged-lambda1-fluct}.
Since $\ell\geq k$ and $r\varrho\geq1$, for a suitable constant $c$ in (\ref{eq:precision-lag}), we have
$$
\limsup_{n\rightarrow\infty}\left|\log\widetilde\lambda^{({\rm lag})}_1-\log\lambda_1\right|\leq\frac{c\,\lambda_{2|1}^{\,\ell-1}}{N\inf G}\leq\varepsilon^{({\rm lag})}_{N,k,d}\qquad\mbox{\rm a.s.}
$$
We conclude as in the proof of Corollary~\ref{cor:ratios-particles}~(ii).

\subsection{Proof of Propositions~\ref{prop:eigenfunctions-particles} and~\ref{prop:lagged-ratio-functions}}\label{app:eigenfunctions}
{\em Proof of Proposition~\ref{prop:eigenfunctions-particles}.}
We apply Proposition~\ref{prop:stability-eigenvectors}.
On the event $\Omega$ of the proof of Theorem~\ref{theo:second},
$$
\kappa_0\vee\kappa_\tau\leq\frac{\varepsilon_{N,d}(\delta)}{3\varrho}\andd\kappa_0\varrho\leq\frac16.
$$
Let $\bar\kappa$ be the right-hand side of (\ref{eq:stability-all}). Since $\widehat\Lambda_{2|1}\leq1$, we have
$$
\bar\kappa=\frac{\varrho\left(\kappa_\tau+\widehat\Lambda_{2|1}\,\kappa_0\right)}{1-\kappa_0\varrho}\leq\frac65\,\varrho\,(\kappa_\tau+\kappa_0)\leq\varepsilon_{N,d}(\delta)\leq\min\left(\frac12,\frac{\gamma_j}{2}\right).
$$
This implies that
$$
\bar\kappa<\gamma_j,\qquad\gamma_j-\bar\kappa\geq\gamma_j/2\andd|\widetilde\Lambda_{j+1|1}|\leq\widehat\Lambda_{2|1}+\bar\kappa\leq3/2.
$$
Thus we have
$$
\varrho\left(\kappa_\tau+|\widetilde\Lambda_{j+1|1}|\,\kappa_0\right)\leq\frac52\,\varrho\,\frac{\varepsilon_{N,d}(\delta)}{3\varrho}\leq\varepsilon_{N,d}(\delta).
$$
Let $\widetilde h_{j+1|1}=\sum_i\widetilde v_j(i)\,\overline f_i$ be the function of Section~\ref{sec:stability}, built with the exact means.
Proposition~\ref{prop:stability-eigenvectors} gives
$$
\sin\angle_\pi(\widetilde h_{j+1|1},\widehat h_{j+1|1})\leq2\,\varepsilon_{N,d}(\delta)/\gamma_j.
$$
We then apply Lemma~\ref{lem:estimated-means} with the empirical means $\widetilde m_i=\QQ^N_n(f_{i,[k+\tau]})$.
The functions $\frac12 f_{i,[k+\tau]}$ belong to the list of the proof of Theorem~\ref{theo:second}.
By the choice of $c_1$ in that proof, on $\Omega$ and for any $1\leq i\leq r$, we have
$$
\left|\QQ^N_n(f_{i,[k+\tau]})-\pi(f_i)\right|\leq2e_N+c_1\,\lambda_{2|1}^{\,d-1}\leq2a\,s+c_1\,\lambda_{2|1}^{\,d-1}\leq\frac c3\left(s+\lambda_{2|1}^{\,d-1}\right).
$$
Since $r\varrho\geq1$, we have $\varrho^{1/2}r^{1/2}\leq r\varrho$.
Since $\gamma_j\leq\widehat\Lambda_{2|1}\leq1$, this implies that
$$
\varrho^{1/2}\left|\widetilde m-\pi(f)\right|\leq\varrho^{1/2}r^{1/2}\,\frac c3\left(s+\lambda_{2|1}^{\,d-1}\right)\leq\frac{\varepsilon_{N,d}(\delta)}{3}\leq\frac{\varepsilon_{N,d}(\delta)}{\gamma_j}.
$$
Lemma~\ref{lem:estimated-means} and this estimate give the result.
Since $\Omega$ does not depend on $j$, these bounds hold simultaneously for all the indices $j$ satisfying the assumptions of the proposition.

{\em Proof of Proposition~\ref{prop:lagged-ratio-functions}.}
Let $f\in B_1(E)$, $k,d\geq1$ and $\ell=k+d$.
We apply Theorem~\ref{theo:two-time}~(i) and~(ii), with the lag $0$, the pair $(f,\one)$ and $\nu=\pi^N$, and Theorem~\ref{theo:lagged}~(i).
We obtain
\begin{align}\label{eq:use}
\left|\Phi_{0,\ell}(\pi^N)(f_{[k]})-\pi(f)\right|\leq c\left(\lambda_{2|1}^{\,k-1}\,\Vert\pi^N-\eta_\infty\Vert_{\rm tv}+\lambda_{2|1}^{\,d-1}\right)\leq c\left(\frac{\lambda_{2|1}^{\,k-1}}{N}+\lambda_{2|1}^{\,d-1}\right).
\end{align}
By the proof of Proposition~\ref{prop:lagged-ratios}, almost surely, the lagged matrices converge to limits
whose distances to $\Ch_\tau$ and $\Ch_0$ are at most $\varepsilon^{({\rm lag})}_{N,k,d}/(3\varrho)$.
We apply \eqref{eq:use} at the position $k+\tau$, whose distance to the end of the window is $d$.
Thus the lagged means converge to limits within
$$
c\left(\frac{\lambda_{2|1}^{\,k+\tau-1}}{N}+\lambda_{2|1}^{\,d-1}\right)\leq c\left(\frac{\lambda_{2|1}^{\,k-1}}{N}+\lambda_{2|1}^{\,d-1}\right)
$$
of the means $\pi(f_i)$.
For a suitable constant $c$ in (\ref{eq:precision-lag}), the estimates of the proof of Proposition~\ref{prop:eigenfunctions-particles}
apply to these limits, with $\varepsilon^{({\rm lag})}_{N,k,d}$ in place of $\varepsilon_{N,d}(\delta)$.
Since $\widehat\Lambda_{j+1|1}$ is simple and $\varepsilon^{({\rm lag})}_{N,k,d}<\gamma_j/2$, the corresponding generalized eigenvalue of the limiting matrices is simple.
Thus the lines spanned by the generalized eigenvectors $\widetilde v_j$ converge.
The conclusion follows from the continuity of the bounds of Proposition~\ref{prop:stability-eigenvectors} and of Lemma~\ref{lem:estimated-means}
with respect to the perturbations.

\subsection{Proof of Proposition~\ref{prop:higher-functions}}\label{app:higher-functions}
(i) We set $h^\star:=\widetilde h^{({\rm gen})}_{j+1|1}$, with $\widetilde v_j$ normalized by $\widetilde v_j'\Ch_0\widetilde v_j=1$
as in the proof of Lemma~\ref{lem:estimated-means}.
The angles do not depend on this normalization, and we have
$$
|\widetilde v_j|\leq\varrho^{1/2}\andd\Vert h^\star\Vert_{2,\pi}\geq1.
$$
Since $f_i\in B_1(E)$ and $|\QQ^N_n(f_{i,[k+\tau]})|\leq1$, the Cauchy--Schwarz inequality gives
$$
\Vert h^\star\Vert_\infty\leq2\,r^{1/2}|\widetilde v_j|\leq2\,(r\varrho)^{1/2}.
$$
We set
$$
w:=\frac{\widetilde u^{({\rm gen})}}{\lambda_1\mu_G(h_1)}\imp\Vert w-h_1\Vert_{2,\mu_G}=\varepsilon^{({\rm gen})}_1.
$$
We have $\Vert h_1h^\star\Vert_{2,\mu_G}=\Vert h^\star\Vert_{2,\pi}$ and $\sin\angle_{\mu_G}(a,b)\leq\Vert a-b\Vert_{2,\mu_G}/\Vert b\Vert_{2,\mu_G}$.
This implies that
$$
\begin{array}{rcl}
\sin\angle_{\mu_G}\left(\widetilde h^{({\rm gen})}_1h^\star,h_1h^\star\right)&=&\sin\angle_{\mu_G}\left(w\,h^\star,h_1h^\star\right)\leq\displaystyle\frac{\Vert(w-h_1)\,h^\star\Vert_{2,\mu_G}}{\Vert h^\star\Vert_{2,\pi}}\\[1em]
&\leq&\Vert h^\star\Vert_\infty\,\varepsilon^{({\rm gen})}_1\leq2\,(r\varrho)^{1/2}\,\varepsilon^{({\rm gen})}_1 .
\end{array}
$$
By Proposition~\ref{prop:hprocess}~(ii), we have
$$
\angle_{\mu_G}(h_1h^\star,h_1\widehat h_{j+1|1})=\angle_\pi(h^\star,\widehat h_{j+1|1}).
$$
This angle is bounded by Proposition~\ref{prop:eigenfunctions-particles}.
We conclude with the triangle inequality for the sines of the angles.
The bound on $\varepsilon^{({\rm gen})}_1$ is given by Proposition~\ref{prop:ground-state}~(i).

(ii) In the same way, we set $h^\star:=\widetilde h^{({\rm lag})}_{j+1|1}$, whose estimated means also belong to $[-1,1]$. We have
$$
\sin\angle_{\mu_G}(\widetilde h^{({\rm lag})}_1h^\star,h_1h^\star)\leq2\,(r\varrho)^{1/2}\,\varepsilon^{({\rm lag})}_1.
$$
We conclude with Proposition~\ref{prop:lagged-ratio-functions}, Proposition~\ref{prop:ground-state}~(ii),
the unitarity of the map $U$ of Proposition~\ref{prop:hprocess}~(ii) and the triangle inequality for the sines of the angles.

\end{document}